\documentclass[11pt,reqno]{amsart}
\usepackage[T1]{fontenc}
\usepackage{microtype}
\usepackage{amsmath}
\usepackage{amssymb}
\usepackage{amsfonts}
\usepackage{amsthm}
\usepackage{needspace}
\usepackage{mathrsfs}
\usepackage{comment}
\usepackage[normalem]{ulem}
\usepackage{enumerate}
\usepackage{geometry}
\usepackage{mathtools}
\mathtoolsset{showonlyrefs}
\usepackage{hyperref}
\hypersetup{colorlinks=true,
linktoc=all,linkcolor=black,
citecolor=black}
\usepackage{tikz}
\usepackage{bbm}
\usepackage{mathptmx}

\newcommand{\C}{\mathbb{C}}
\newcommand{\D}{\mathbb{D}}
\newcommand{\T}{\mathbb{T}}
\newcommand{\Te}{\mathbb{T}}

\newcommand{\Z}{\mathbb{Z}}
\newcommand{\R}{\mathbb{R}}

\newcommand{\calS}{\mathscr{S}}

\newcommand{\calD}{\mathscr{D}}

\newcommand{\Jop}{\mathrm{J}}
\newcommand{\Strans}{\mathrm{S}}
\newcommand{\Ttrans}{\mathrm{T}}

\newcommand{\e}{\mathrm{e}}
\newcommand{\Ordo}{\mathrm{O}}
\newcommand{\ordo}{\mathrm{o}}
\newcommand{\imag}{\mathrm{i}}
\renewcommand{\Re}{\mathrm{Re}\,}

\newcommand{\re}{\mathrm{Re}}
\newcommand{\im}{\mathrm{Im}}
\newcommand{\Hyp}{\mathbb{H}}

\DeclareFontFamily{U}{rcjhbltx}{}
\DeclareFontShape{U}{rcjhbltx}{m}{n}{<->rcjhbltx}{}
\DeclareSymbolFont{hebrewletters}{U}{rcjhbltx}{m}{n}
\DeclareMathSymbol{\shin}{\mathord}{hebrewletters}{152}

\input pdf-trans
\newbox\qbox
\def\usecolor#1{\csname\string\color@#1\endcsname\space}
\newcommand\bordercolor[1]{\colsplit{1}{#1}}
\newcommand\fillcolor[1]{\colsplit{0}{#1}}
\newcommand\outline[1]{\leavevmode%
  \def\maltext{#1}%
  \setbox\qbox=\hbox{\maltext}%
  \boxgs{Q q 2 Tr \thickness\space w \fillcol\space \bordercol\space}{}%
  \copy\qbox%
}
\makeatother
\newcommand\colsplit[2]{\colorlet{tmpcolor}{#2}\edef\tmp{\usecolor{tmpcolor}}%
  \def\tmpB{}\expandafter\colsplithelp\tmp\relax%
  \ifnum0=#1\relax\edef\fillcol{\tmpB}\else\edef\bordercol{\tmpC}\fi}
\def\colsplithelp#1#2 #3\relax{%
  \edef\tmpB{\tmpB#1#2 }%
  \ifnum `#1>`9\relax\def\tmpC{#3}\else\colsplithelp#3\relax\fi
}
\bordercolor{black}
\fillcolor{white}
\def\thickness{.3}

\newtheorem{thm}{Theorem}[subsection]
\newtheorem{cor}[thm]{Corollary}
\newtheorem{lem}[thm]{Lemma}

\newtheorem{prop}[thm]{Proposition}

\theoremstyle{definition}
\newtheorem{defn}[thm]{Definition}

\theoremstyle{remark}
\newtheorem{rem}[thm]{Remark}

\usepackage{graphicx}
\usepackage{placeins}

\numberwithin{equation}{subsection}
\numberwithin{figure}{subsection}

\title[Skewed hyperbolic Fourier series]
{Skewed hyperbolic Fourier series}

\begin{document}

\author[Haakan Hedenmalm]{Haakan Hedenmalm}

\address{Department of Mathematics and Computer Sciences
\\
St. Petersburg State University
\\
St. Petersburg, Russia
\\
$\&$ Beijing Institute for Mathematical Sciences and Applications
\\
Huairou District, Beijing 101408, China
\\
$\&$ Department of Mathematics and Statistics
\\
University of Reading
\\
Reading, U.K.
\\
$\&$ Department of Mathematics
\\
University of Aveiro
\\
Aveiro, Portugal}
\email{haakan00@gmail.com}




\date{\today}


\begin{abstract}
We develop power-skewed and exponentially skewed hyperbolic Fourier
series in the upper half-plane, with emphasis on existence, uniqueness,
and coefficient growth. For power skewing, the homogeneous
representations and the period obstructions give rise to an algebraic index
formula, which holds for polynomially bounded coefficients as well as
in the larger zero-type class with coefficient growth bound
$\Ordo(\exp(\ordo(\sqrt n)))$. The formula admits a Riemann-Roch formulation 
on the compactified Riemann surface defined by the modular lambda function.
For exponential skewing, we consider the fundamental square in the skewing
parameter  space and show that the holomorphic range is unrestricted on and
below the middle diagonal, and has instead codimension one above it. The
complementary antiholomorphic  frequencies complete the harmonic lattice
cross, giving existence throughout the square and a one-dimensional ambiguity
precisely on the diagonal. 
We apply these results to the interpolation theory for solutions to the
Klein-Gordon equation on the standard lattice-cross. In a different vein,
we observe that Jacobi's triple product formula leads to explicit hyperbolic
Fourier series expansions of specific distributions on the extended real line. 
\end{abstract}

\maketitle

\setcounter{tocdepth}{1}
\tableofcontents

\section{Overview}

The starting point is the discretized Goursat problem for a natural class of
bounded solutions to the Klein-Gordon equation $u''_{xy}+u=0$. Hyperbolic
Fourier series arise as the sum of two ordinary Fourier series where the
variables $t$ and $-1/t$ are inserted in the two summands, respectively.
The study of such hyperbolic Fourier series connects in a canonical fashion
with the natural solution class for the Klein-Gordon equation, and gives a
representation of cardinal interpolation solutions on the standard
characteristic lattice cross \cite{BHM}. Two modifications of the sampling
data motivate the present study.
Replacing values on one axis by transverse derivatives leads to power skewing,
whereas displacing the two sampling lattices leads instead to exponential
skewing. Power skewing also emerges in the radial Fourier interpolation theory
through the Gaussian transformation law under the Fourier transform.
The following table explains the range of the phenomena we will investigate.

\smallskip
\begin{center}
\renewcommand{\arraystretch}{1.0}
\begin{tabular}{@{}p{0.29\textwidth}@{\hspace{1.5em}}p{0.66\textwidth}@{}}
\hline
Jacobi theta identities & {\raggedright Explicit expansions of
boundary distributions obtained from logarithmic triple
products.}\\
Power skewing, $\beta\ge0$ & {\raggedright Polynomial-coefficient
existence and finite-dimensional spaces of homogeneous
representations.}\\
Power skewing, $\beta<0$ & {\raggedright Range obstructions
given by $\lceil-\beta/2\rceil$ independent periods.}\\
Exponential skewing & {\raggedright A holomorphic range of
codimension one above $\omega_1+\omega_2=0$, unrestricted range
on and below the diagonal, and a complete harmonic
lattice cross.}\\
Klein-Gordon interpolation & {\raggedright Algebraic duality
between representation defects and interpolation functionals
for derivative and displaced lattice sampling.}\\
\hline
\end{tabular}
\end{center}
\medskip

The power-skewed classification is summarized by the index formula
$\operatorname{ind}_{\mathrm{alg}}\Jop_\beta=\lfloor\beta/2\rfloor$,
where $\Jop_\beta$ stands for the map which sends the two given coefficient
sequences to the associated $\beta$-power skewed hyperbolic Fourier series.
This applies both in the case of polynomial growth coefficients,
as well as in the larger zero-type class with coefficient growth
$\Ordo(\exp(\ordo(\sqrt{n})))$.
On the compactified modular lambda curve, this may be interpreted as a
Riemann-Roch principle. As for exponential skewing, which corresponds to
applying horizontal and vertical translations to the two axes of the
lattice-cross, there is a complementary configuration in the other spacelike
quarter-plane. It turns out that the corresponding antiholomorphic frequencies
restore harmonic existence throughout the standard parameter square, with a
one-dimensional ambiguity precisely on the diagonal.
The one-period holomorphic obstruction recalls a finite-mass
invariant-density defect in the earlier Klein-Gordon and Gauss-map theory
\cite{hed1}, although the underlying operators differ.
It is important to distinguish uniqueness of spectral
Klein-Gordon solutions from existence and uniqueness of
their hyperbolic Fourier series representations. The present algebraic
classification does not by itself construct regular cardinal
functions for every skewed system. The common analytic
method is a growth-controlled Cauchy splitting on the fundamental cell of
the theta group, followed by propagation through the so-called
fly-catcher algorithm of Section 8 of \cite{BHM}.

\section{Introduction}
\label{sec:introduction}

\subsection{From the Klein-Gordon equation to hyperbolic Fourier series}

The theory of hyperbolic Fourier series originates in a Fourier
uniqueness problem with two reciprocal families of oscillations. In its
holomorphic formulation, one seeks an expansion of a function on the
upper half-plane of the form
\begin{equation}\label{eq:intro-ordinary-hfs}
 f(\tau)=a_0+\sum_{n\ge1}a_n\e^{\imag\pi n\tau}
                  +\sum_{n\ge1}b_n\e^{-\imag\pi n/\tau},
 \qquad \tau\in\Hyp.
\end{equation}
The two series are ordinary Fourier series in the respective variables
$\tau$ and $-1/\tau$. Their simultaneous presence is what gives the
expansion its hyperbolic character. Unlike a periodic Fourier expansion,
it connects two different approaches to the real boundary. Moreover, the
questions of existence, uniqueness, and coefficient growth cannot be
separated from the geometry of the transformations
$\tau\mapsto\tau+2$ and $\tau\mapsto-1/\tau$.

This structure is related to the Klein-Gordon equation in characteristic
coordinates and to Heisenberg uniqueness pairs for the hyperbola. The
original HFS framework and its connections with the partial differential
equation are developed in \cite{hed,hed1,hed2,BHM}. In the Klein-Gordon
picture the two characteristic axes carry complementary kinds of data.
A transform of Hankel type connects the corresponding spectral
representations. This is one reason why the reciprocal Fourier variables
in \eqref{eq:intro-ordinary-hfs} arise so naturally.

The present paper considers two modifications of
\eqref{eq:intro-ordinary-hfs}. One introduces a power factor into the
reciprocal Fourier series. The other introduces two real shifts into
the frequencies. Both modifications retain the basic inversion geometry,
but they lead to substantially different existence and uniqueness
questions. Before turning to the general theory, we begin with a source
of explicit hyperbolic Fourier expansions that is unusually elementary.

\subsection{Jacobi's triple products and explicit expansions}

The Jacobi theta functions supply identities which, viewed from the
perspective of hyperbolic Fourier series, are unexpectedly concrete.
The observation is that one can combine their modular transformation
formulas with Jacobi's classical triple product identities and then
simply \emph{take logarithms}. The logarithms of the infinite products
become absolutely convergent ordinary Fourier expansions in the upper
half-plane. The modular transformation relates these expansions to
series in the reciprocal variable. Hence identities between the two
sorts of Fourier series appear without invoking a general interpolation
construction.

One of the striking consequences is that the distributions
\[
 \delta_0,\qquad \mathrm{pv}\frac1t,\qquad
 \log|t|,\qquad \operatorname{sgn}(t)
\]
possess explicit hyperbolic Fourier expansions derived from this
procedure. The identities are understood in the appropriate
boundary-distribution sense. Their coefficients are given by elementary
divisor sums and, in the fourth-power identities, by counts of
representations as sums of four squares. Differentiation produces
further examples involving power skewing. A representative identity is
\begin{equation}\label{eq:intro-theta-log-hfs}
 \frac12\log\frac{\tau}{\imag}
  =\sum_{n\ge1}c_n\bigl(\e^{\imag\pi n\tau}
                          -\e^{-\imag\pi n/\tau}\bigr),
 \qquad \tau\in\Hyp,
\end{equation}
where the coefficients $c_n$ are explicit divisor sums.
The identity follows from the logarithm of the theta triple product,
and its boundary values yield the distributional expansions just
mentioned. The derivations and the precise coefficient formulas
are given in Section~\ref{int}.

This has a pleasant relation to earlier joint work with Bakan
\cite{bh2}, where logarithms of theta functions were studied by
exponential integral methods. Here it is their elementary product
structure, together with inversion, which makes the HFS formulas
visible. These explicit examples are of independent interest. They
also suggest that theta functions are not merely devices for reducing
skewed problems to ordinary HFS, but can themselves generate
interpolation identities.

\subsection{Radial Fourier interpolation and the origin of power skewing}

The motivating model for power-skewed series comes from the Fourier
interpolation work of Radchenko and Viazovska \cite{rad}. In the radial
setting the skewing factor is already present in the transformation law
for Gaussian functions. With the conventional Fourier normalization,
\begin{equation}\label{eq:intro-gaussian-hankel}
 \mathcal F\big[\e^{\pi\imag\tau|x|^2}\big](\xi)
  =\left(\frac{\tau}{\imag}\right)^{-d/2}
        \e^{-\pi\imag|\xi|^2/\tau},
 \qquad \tau\in\Hyp.
\end{equation}
For radial functions, the Fourier transform is a Hankel transform
of order $d/2-1$. Consequently the factor in
\eqref{eq:intro-gaussian-hankel} identifies the skewing parameter
$\beta=d/2$. It is not an artificial weight added to the HFS
formalism. It is the factor supplied by the Fourier transform itself.

This also makes the link with the Klein-Gordon equation more
transparent. In both settings the relevant transform connects two
natural axes, and the same reciprocal substitution underlies the
interaction between the two associated Fourier families. The work of
Radchenko and Viazovska uses this structure as a tool for Fourier
interpolation. Related modular and interpolation-theoretic dimension
phenomena already have precedents for positive skew powers arising from
$\beta=d/2$. We do not claim that the precise index of the representation
operator studied here was previously established. Our purpose is to
develop power-skewed representations for arbitrary real parameters,
particularly the negative regime, where intrinsic period conditions
characterize the range completely and no positive Euclidean dimension
underlies the skewing.

The broader role of Fourier interpolation in packing problems provides
additional context. The Fourier-analytic linear-programming method
was introduced by Cohn and Elkies \cite{CohnElkies}. The sharp
interpolation constructions of Cohn, Kumar, Miller, Radchenko, and
Viazovska \cite{CKMRVuniversal}, together with the account in
\cite{cohn}, illustrate its importance in high-dimensional packing.
Recent planar developments include
\cite{OAIsharp,OAIatomic,OAIuniversal,OAIcoulomb}. Their approaches are
not identical, but they underscore the effectiveness of sharp Fourier
bounds and interpolation constructions.

\subsection{Power-skewed representations and their algebraic index}

For a real parameter $\beta$, the central power-skewed problem is to
represent a holomorphic function by
\begin{equation}\label{eq:intro-power-skewed}
 f(\tau)=a_0+\sum_{n\ge1}a_n\e^{\imag\pi n\tau}
 +\left(\frac{\tau}{\imag}\right)^{-\beta}
        \sum_{n\ge1}b_n\e^{-\imag\pi n/\tau}.
\end{equation}
Write
\[
 \mathrm{M}(\tau)=\frac{\max\{1,|\tau|^2\}}{\im\tau}.
\]
For the general algebraic classification, the natural class consists
of coefficients satisfying
\[
 |a_n|+|b_n|=\Ordo\bigl(\exp(\ordo(\sqrt n))\bigr),\qquad n\to+\infty,
\]
meaning that for every $\varepsilon>0$ there is a constant
$C_\varepsilon$ such that
$|a_n|+|b_n|\le C_\varepsilon\exp(\varepsilon\sqrt n)$.
The corresponding target space consists of holomorphic functions of zero exponential type relative to
$\mathrm M$, meaning that
\[
 |g(\tau)|\le C_\varepsilon\exp(\varepsilon\mathrm M(\tau))
 \quad\text{for every }\varepsilon>0.
\]
We denote these spaces by $\mathscr S_{\sqrt{\ },0}$ and
$\mathcal H_{\mathrm M,0}$, respectively. The representation
map $\Jop_\beta:\mathscr S_{\sqrt{\ },0}\to\mathcal H_{\mathrm M,0}$
sends a coefficient triple $(a_0,a,b)$ to the right-hand side of
\eqref{eq:intro-power-skewed}. Its kernel consists of the
homogeneous representations.

For the stronger quantitative statements, write
$\mathscr S_{\mathrm{pol}}\subset\mathscr S_{\sqrt{\ },0}$
for polynomially bounded coefficient triples and
$\mathcal H_{\mathrm{pol}}\subset\mathcal H_{\mathrm M,0}$
for holomorphic functions of polynomial $\mathrm M$-growth.
We use the same symbol $\Jop_\beta$ for its restriction
$\mathscr S_{\mathrm{pol}}\to\mathcal H_{\mathrm{pol}}$.
The existence question is whether one can represent the given
function in the prescribed class, while the uniqueness question
concerns homogeneous representations. The quantitative existence
theorems below produce polynomially growing coefficients whenever
the given function has polynomial $\mathrm M$-growth.

For positive powers we obtain existence with polynomial coefficient
bounds, including the even-integer resonance cases. At the
positive-dimensional parameters $\beta=d/2$, related dimension
phenomena are familiar from radial Fourier interpolation and modular
forms. The positive-skew kernel count is therefore not presented as
an isolated claim of novelty.

The new range phenomenon is clearest for negative powers. Put
$\beta=-2s<0$ and $m=\lceil s\rceil$. There are $m$ independent,
intrinsically defined period functionals $\mathcal P_{s,j}$,
$1\le j\le m$, for which the following necessary and sufficient
condition holds in the polynomial-growth classes:
\[
 g\in\operatorname{ran}\Jop_\beta
 \quad\Longleftrightarrow\quad
 \mathcal P_{s,1}(g)=\cdots=\mathcal P_{s,m}(g)=0.
\]
The representation, when it exists, is unique. Thus
\[
 \ker \Jop_\beta=\{0\},\qquad
 \operatorname{codim}\operatorname{ran}\Jop_\beta
   =\left\lceil-\frac{\beta}{2}\right\rceil,
 \qquad \beta<0.
\]
The periods are intrinsic to the representation problem, although
they can be calculated explicitly as Cauchy moments in the modular
lambda coordinate. In particular, the codimension equals $m$ at
$\beta=-2m$ and increases to $m+1$ immediately below that exponent.
This is a complete finite-codimensional interpolation theorem, not
merely a continuation of a positive-dimensional kernel count.
The precise statement and proof are in
Theorem~\ref{thm:negative-general-range}.

We summarize the algebraic classification in the zero-type class.
The polynomial-growth theorems provide a stronger quantitative
version of each corresponding existence assertion.

\begin{thm}\label{thm:intro-power-classification}
Let $\beta\in\R$ and consider power-skewed expansions
\eqref{eq:intro-power-skewed} with coefficients of growth
$\Ordo(\exp(\ordo(\sqrt n)))$. If $\beta\ge0$, every function in
$\mathcal H_{\mathrm M,0}$ is representable. If $\beta<0$,
representability in this class is equivalent to the vanishing of
$\lceil-\beta/2\rceil$ independent periods. The kernel dimension is
\[
 \dim\ker \Jop_\beta=\max\{0,\lfloor\beta/2\rfloor\},
\]
and the range codimension is zero for $\beta\ge0$ and
$\lceil-\beta/2\rceil$ for $\beta<0$. Consequently,
\begin{equation}\label{eq:intro-power-index}
 \operatorname{ind}_{\mathrm{alg}}\Jop_\beta
 =\left\lfloor\frac{\beta}{2}\right\rfloor,
 \qquad\beta\in\R.
\end{equation}
For a given function of polynomial $\mathrm M$-growth,
representability can always be realized with polynomially
bounded coefficients under the same range conditions.
\end{thm}

The little-$\ordo$ in the coefficient condition is significant.
Already at $\beta=0$ the modular identity
$\lambda(\tau)+\lambda(-1/\tau)=1$ gives a nontrivial
homogeneous expansion when the Fourier coefficients of
$\lambda$ are admitted. Their coefficients have growth
$\exp(\Ordo(\sqrt n))$,
as follows from the Jacobi product bounds and the Fourier
coefficient formula, but do not have zero square-root type:
$\lambda$ has positive exponential growth at the odd cusp.
Thus replacing $\Ordo(\exp(\ordo(\sqrt n)))$ by an unrestricted
$\exp(\Ordo(\sqrt n))$ condition already changes
uniqueness at $\beta=0$.

The kernel is therefore trivial for $\beta<2$, while for
$\beta\ge2$ its dimension is $\lfloor\beta/2\rfloor$. More
precisely, the homogeneous representations are parametrized by
polynomials composed with the modular lambda function, with
coefficients modified by appropriate theta powers. The exact
range conditions appear in Theorem~\ref{thm:negative-general-range},
the kernel classification in Theorem~\ref{thm:power-skewed-kernel},
and the index identity in Corollary~\ref{cor:power-skewed-index}.

The power-skewed index theorem admits a Riemann-Roch principle
which is more than a numerical analogy. The modular lambda function
identifies the compactified modular curve $X(2)$ with $\mathbb P^1$.
For $\beta\in\R$, put
\[
 k_\beta=\left\lfloor\frac{\beta}{2}\right\rfloor,
 \qquad
 L_\beta=\mathcal O_{\mathbb P^1}(k_\beta[\infty]-[1]).
\]
Our kernel and range classifications yield an exact sequence of
complex vector spaces
\[
 0\longrightarrow H^0(\mathbb P^1,L_\beta)
 \longrightarrow\mathscr S_{\mathrm{pol}}
 \xrightarrow{\,\Jop_\beta\,}\mathcal H_{\mathrm{pol}}
 \xrightarrow{\,\delta_\beta\,}H^1(\mathbb P^1,L_\beta)
 \longrightarrow0.
\]
Thus the holomorphic sections encode the freedom in homogeneous
Fourier representations, while first cohomology measures the
obstructions to representability. For negative skew powers, the
obstruction map arises from a weighted Cousin problem. Its
Serre-dual pairings with the differentials
$z^{j-1}(1-z)^{-1}\,\mathrm dz$ are precisely the explicit
period conditions. The term $-[1]$ in the divisor records the
missing reciprocal constant mode, while the coefficient at
infinity reflects the permitted cusp growth.

The Riemann--Roch calculation itself is classical. The substantive
assertion here is the identification of these Fourier-analytic kernel
and obstruction spaces with the cohomology of $L_\beta$, especially
the identification of the intrinsic negative-skew periods with the
first-cohomology obstruction. Classical Riemann--Roch then gives
\[
 \operatorname{ind}_{\mathrm{alg}}\Jop_\beta
 =\chi(\mathbb P^1,L_\beta)
 =\deg L_\beta+1
 =\left\lfloor\frac{\beta}{2}\right\rfloor.
\]
This cohomological form of the index theorem is established in
Corollary~\ref{cor:power-riemann-roch}.

The zero-type algebraic classification is proved in
Corollary~\ref{cor:power-square-root-zero-type}, by applying a
uniform family of small exponent shifts to the Cauchy-splitting
and fly-catcher estimates. The underlying polynomial-growth
results provide sharper, explicit coefficient estimates. The
cohomological identifications persist in the zero-type class.
Transposing the representation map yields compatibility relations
and sampling-invisible spectral functionals for Klein-Gordon
interpolation, as explained in
Corollary~\ref{cor:dual-power-interpolation}.

The modular lambda function is useful because it expresses the
interplay of inversion and translation in a single complex coordinate.
The essential analytic work is to obtain the right growth bounds at its
cusps and propagate the corresponding estimates from the fundamental
cell. The index is algebraic, in both the zero-type and the
smaller polynomial-growth spaces, rather than a claim of
Fredholmness on a specified topological completion.

\subsection{Exponential skewing, Floquet multipliers, and the range}

A different form of skewing shifts the two frequency lattices.
We study expansions of the form
\begin{equation}\label{eq:intro-exp-skewed}
 f(\tau)=a_0\e^{\imag\pi \omega_1\tau}
   +\sum_{n\ge1}a_n\e^{\imag\pi(n+\omega_1)\tau}
   +\sum_{n\ge1}b_n\e^{-\imag\pi(n+\omega_2)/\tau},
\end{equation}
where the natural choice of representatives is
\[
 0\le \omega_1<1,\qquad -1<\omega_2\le0.
\]
This half-open square reflects the different indexing of the direct
and reciprocal frequency families, as explained at the beginning of
Section~\ref{sec:exp-skewed}.
The corresponding periodic components are replaced by Floquet
components. The multiplier
\[
 \Phi_{\omega_1,\omega_2}(\tau)=\lambda(\tau)^{\omega_1}
                    (1-\lambda(\tau))^{\omega_2}
\]
intertwines their transformation laws, since translation by two
multiplies the first component by $\e^{2\pi\imag \omega_1}$, and inversion
interchanges the two parameters. Thus this theory also grows out of
the modular lambda function, but the geometry of its range is no
longer governed by the integer part of a single power.

The following result describes the holomorphic range in the
half-open parameter square and explains the special role of its
diagonal.

\begin{thm}\label{thm:intro-exponential-classification}
Let $0\le\omega_1<1$ and $-1<\omega_2\le0$, and consider
expansions of the form \eqref{eq:intro-exp-skewed} with
polynomially bounded coefficients. If $\omega_1+\omega_2\le0$,
every holomorphic function of polynomial $\mathrm{M}$-growth
is representable. If $\omega_1+\omega_2>0$, the range is a
hyperplane characterized by the vanishing of one explicit,
nonzero period functional. Throughout this parameter square,
the homogeneous holomorphic representation is unique.
\end{thm}

The one-dimensional range obstruction recalls a critical
phenomenon in earlier joint work with Montes-Rodr\'{\i}guez on the
Klein-Gordon equation and Gauss-type dynamics \cite{hed1}. There,
the invariant density of finite mass for the classical Gauss map
gives rise to a one-dimensional sampling defect, in contrast with
the infinite-mass invariant density associated with the even Gauss
map. In the present setting, the condition $\omega_1+\omega_2>0$
ensures convergence of the period defining the holomorphic range
obstruction. The earlier defect is a kernel of the sampling map,
whereas the present one is a cokernel of the representation map.
The analogy suggests a role for integrability in finite-dimensional
defects, without asserting an identification of the underlying
operators.

The parameter square and the two holomorphic range regimes are depicted
in Figure~\ref{fig:exp-parameter-square}.
Figure~\ref{fig:exp-obstruction-numerics}
illustrates the one-period obstruction through finite Fourier approximations
of the constant function. The precise range characterization is proved in
Corollary~\ref{cor:exp-fundamental-square-range}, using the
corresponding existence and obstruction theorems.
Holomorphic uniqueness throughout the half-open square is
Theorem~\ref{thm:exp-holomorphic-kernel}. The boundary frequency
bookkeeping for the full harmonic cross is addressed in
Proposition~\ref{prop:exp-full-cross-boundary}.

The full harmonic lattice cross is obtained by adjoining the two
complementary semi-axes. The holomorphic and conjugate-holomorphic
parts then have complementary shifts, whose parameter sums are
opposite. The range obstructions can therefore be balanced by
moving a constant between the two harmonic summands.
This leads to a separate existence and uniqueness result.

\begin{cor}\label{cor:intro-harmonic-cross}
For every pair $(\omega_1,\omega_2)$ in the half-open square,
every harmonic function whose holomorphic and conjugate-holomorphic
components have polynomial $\mathrm{M}$-growth admits a
full-cross expansion with polynomially bounded coefficients.
The dimension of the space of homogeneous full-cross expansions
is $1$ on the diagonal $\omega_1+\omega_2=0$ and $0$ elsewhere.
On the diagonal a single normalization removes this freedom.
\end{cor}

The diagonal has a complementary feature. At
$(\omega_1,\omega_2)=(a,-a)$ with $0<a<1$, the constant function
has a unique holomorphic representation involving only nonzero
shifted frequencies. Its complementary antiholomorphic
representation produces a one-dimensional ambiguity in the full
harmonic cross. At $a=0$, the same phenomenon reduces to the
usual ambiguity between constant modes. The origin is therefore
distinguished by the simplicity of its representation, not by the
dimension of the homogeneous full-cross space.

See Corollary~\ref{cor:exp-harmonic-full-cross} and
Proposition~\ref{prop:exp-full-cross-boundary} for the precise
full-cross statements and proofs.

\subsection{The Klein-Gordon equation and discretized interpolation}
\label{subsec:intro-kg-interpolation}

The ordinary and skewed HFS systems arise from several versions of
the discretized Goursat problem for the Klein-Gordon equation
\[
 u''_{xy}+u=0.
\]
For an integrable spectral density $\varphi$, the representation
\[
 u(x,y)=\int_\R \e^{\imag xt+\imag y/t}\varphi(t)\,\mathrm{d}t
\]
produces a bounded continuous solution. The ordinary lattice-cross
samples are $u(\pi m,0)$ and $u(0,-\pi n)$ for $m,n\in\Z$.
The cardinal functions $A_n,B_n$ of
\cite[Subsections~3.3 and~4.2]{BHM} yield solutions that take the
value $1$ at one prescribed lattice point and vanish at the
others. In particular, \cite[Theorems~4.2.6 and~4.2.8]{BHM}
gives interpolation formulas for suitable data sequences.

A first variation replaces values on one axis by transverse
derivatives. For a positive integer $k$, consider
\[
 u(\pi m,0),\qquad
 (\partial_x^k u)(0,-\pi n),\qquad m,n\in\Z.
\]
Assuming also $t^k\varphi\in L^1(\R)$, the second family is
given by
\[
 (\partial_x^k u)(0,-\pi n)
   =\imag^k\int_\R t^k\e^{-\imag\pi n/t}
                   \varphi(t)\,\mathrm{d}t.
\]
Thus the spectral system involves power skewing with
$\beta=-k$, as observed in \cite[Subsection~4.3]{BHM}.
The earlier result is a uniqueness theorem for the indicated
spectral class. Our range theorem supplies complementary
information about the holomorphic HFS representation: its
kernel is trivial, and its range has codimension
$\lceil k/2\rceil$ in the polynomial-growth class,
characterized by explicit periods.

A second variation displaces the two sampling lattices:
\[
 u\bigl(\pi(m+\omega_1),0\bigr),\qquad
 u\bigl(0,-\pi(n+\omega_2)\bigr),\qquad m,n\in\Z.
\]
This is the exponentially skewed problem from
\cite[Subsection~4.4]{BHM}, with the sign convention
adapted to our reciprocal Fourier exponentials.
The earlier paper proves uniqueness for integrable spectral
densities on the full shifted lattice cross. In the present
holomorphic problem with polynomially bounded coefficients,
we obtain unrestricted range on and below
$\omega_1+\omega_2=0$ and one period obstruction above
that diagonal. Adjoining the complementary antiholomorphic
frequencies gives unrestricted harmonic existence, with
one-dimensional nonuniqueness precisely on the diagonal.

Power skewing has a second motivation, distinct from
derivative sampling: for radial Fourier transforms in
dimension $d$, the Gaussian transformation law contributes
the exponent $\beta=d/2$, as discussed above and in
\cite[Section~11]{BHM}. Thus radial Fourier interpolation,
derivative sampling, and displaced characteristic lattices
are different problems linked by the same reciprocal
Fourier geometry.

The distinction between uniqueness of a spectral solution
from its samples and existence or uniqueness of an HFS
representation is essential. Our kernel and range
classifications give algebraic information about the
transposed interpolation problem, as explained in
Subsection~\ref{subsec:dual-interpolation-kg}. They do
not by themselves construct regular cardinal functions
for all skewed sampling systems. Figure~\ref{fig:exp-kg-finite}
illustrates a finite-window displaced interpolation problem,
rather than an infinite-lattice cardinal formula.

\subsection{Fourier interpolation and uniqueness beyond radial symmetry}

The connection with radial Fourier interpolation invites the question
of how much of this structure survives without radial symmetry.
Stoller \cite{StollerTAMS} develops Fourier interpolation for
nonradial Schwartz functions from data on spheres. Ramos and Stoller
\cite{RamosStoller} establish higher-dimensional uniqueness and
interpolation results under perturbations. These papers place the
radial constructions into a wider Fourier-analytic setting.

A second direction concerns uniqueness sets rather than direct
interpolation formulas. Gon\c{c}alves and Ramos
\cite{GoncalvesRamos} consider discrete Heisenberg uniqueness
for the parabola. Ramos and Sousa \cite{RamosSousa} investigate
Fourier uniqueness pairs associated with powers of integers.
The perturbation theory of lattice crosses on the hyperbola,
developed by Radchenko and Ramos \cite{RadchenkoRamos}, is
particularly close to the original HFS and Klein-Gordon picture.
The Liouville phenomenon and related growth-dependent uniqueness
questions appear in \cite{HedCorrigendum,HedLiouville}.

These developments suggest a useful distinction. Interpolation
identities depend on the way a transform connects geometric data,
while uniqueness also depends on the permissible growth class.
Power and exponential skewing make both aspects visible, by turning
the transformation laws into explicit weights and by bringing their
range obstructions into a common analytic framework.

\subsection{Analytic method and organization of the paper}

The main analytic mechanism is the inversion of the Schwarz transform
for harmonic functions, followed by separate control of the
holomorphic and conjugate-holomorphic components. The construction
starts with boundary data in a fundamental domain. The fly-catcher
algorithm of \cite[Section~8]{BHM}, recalled in
Subsection~\ref{subsec:fly-catcher}, then propagates the resulting
estimates through the translation and inversion cells. For power skewing,
theta multipliers and the lambda coordinate control the changing weights. For
exponential skewing, the corresponding bookkeeping is expressed by
Floquet multipliers and the associated periods.

Section~\ref{int} derives the explicit theta-function expansions and
their distributional boundary values. The Dirichlet splitting and its
growth estimate are introduced next. Section~\ref{sec:Schwarz}
recalls the Schwarz transform and the iterative algorithm. The
power-skewed results occupy Section~\ref{sec:power-skewed}, while
Section~\ref{sec:exp-skewed} treats exponential skewing and the
full harmonic cross. The appendix, which was initially intended as a
collaborative effort with Aron Wennman, collects the slit-plane continuation,
cutoff Cauchy transforms, and growth-controlled splitting tools used in
the proofs. These analytic ingredients are presented together because
the continuation geometry and the growth estimates form a single
construction. 

\section{Some notation}
We write $\Z$, $\R$, and $\C$ for the integers, the real line, and
the complex plane, respectively, and $\Hyp$ for the upper half-plane.
The notation $\R_{>0}$ denotes the strictly positive real numbers.
When working on the extended real line, we distinguish $-\infty$
from $+\infty$. In the complex plane, $\infty$ denotes the single
point at infinity. We write $+\imag\infty$ for $\imag(+\infty)$.

\section{Hyperbolic Fourier series hiding in plain sight}
\label{int}

\subsection{Theta functions and modular transformations}

We use the three Jacobi theta constants
\[
\vartheta_{00}(\tau):=\sum_{n\in\Z}\e^{\imag\pi n^2\tau},
\qquad
\vartheta_{01}(\tau):=\sum_{n\in\Z}(-1)^n\e^{\imag\pi n^2\tau},
\]
and
\[
\vartheta_{10}(\tau):=
\sum_{n\in\Z}\e^{\imag\pi(n+\tfrac12)^2\tau},
\qquad \tau\in\Hyp.
\]
The modular inversion formulas take the compact form
\begin{equation}
\left(\frac{\tau}{\imag}\right)^{-1/2}
\vartheta_{jk}(-1/\tau)=\vartheta_{kj}(\tau),
\qquad (j,k)\in\{(0,0),(0,1),(1,0)\}.
\label{eq:theta1.1''''}
\end{equation}
Here \(\tau/\imag\) has positive real part, and the power is
understood using the principal branch of the logarithm.
These identities follow from the classical transformation laws of
Jacobi's theta functions, or directly from Poisson summation.
They are all that we need from the transformation theory in the
present section.

\subsection{Fourth powers and hyperbolic Fourier identities}

Taking fourth powers in \eqref{eq:theta1.1''''} produces the factor
$(\tau/\imag)^{-2}$ and Fourier series with integer frequencies.
This leads to
\begin{equation}
-\tau^{-2}\vartheta_{jk}(-1/\tau)^4
=\vartheta_{kj}(\tau)^4
,\qquad (j,k)\ne(1,1).
\label{eq:theta1.1-1}
\end{equation}
By multiplying Fourier expansions, we may establish that
\begin{equation}
\vartheta_{00}(\tau)^4=\sum_{n=0}^{+\infty}\mathrm{r}_4(n,\Z)\,\e^{\imag\pi n\tau}, 
\end{equation}
whereas
\begin{equation}
\vartheta_{10}(\tau)^4=\sum_{n=1}^{+\infty}\mathrm{r}_4\big(n,\Z+\tfrac12\big)\,\,
\e^{\imag\pi n\tau}, 
\end{equation}
where more generally $\mathrm{r}_4(x,A)$ expresses the number of ways the
number $x\in\R_{\ge0}$ may be written as a sum of four squares from the set 
$A\subset\R$.
Moreover, in accordance with the Jacobi identity,
\begin{equation}
\vartheta_{01}(\tau)^4=\vartheta_{00}(\tau)^4-\vartheta_{10}(\tau)^4=
1+\sum_{n=1}^{+\infty}\big(\mathrm{r}_4(n,\Z)-
\mathrm{r}_4\big(n,\Z+\tfrac12\big)\big)
\,\,\e^{\imag\pi n\tau}.
\end{equation}
The two instances $(j,k)=(1,0)$ and $(j,k)=(0,1)$ in \eqref{eq:theta1.1-1} are 
the same after a change-of-variables, so we really only have two separate
versions of \eqref{eq:theta1.1-1}, the instance $(j,k)=(0,0)$, which reads
\begin{multline}
-\tau^{-2}\vartheta_{00}(-1/\tau)^4=
-\tau^{-2}\sum_{n=0}^{+\infty}\mathrm{r}_4(n,\Z)\,\e^{-\imag\pi n/\tau}
\\
=-\tau^{-2}-\sum_{n=1}^{+\infty}\mathrm{r}_4(n,\Z)\,\tau^{-2}\,\e^{-\imag\pi n/\tau}
=1+\sum_{n=1}^{+\infty}\mathrm{r}_4(n,\Z)\,\e^{\imag\pi n\tau}
=\vartheta_{00}(\tau)^4,
\label{eq:theta1.1-2}
\end{multline}
and the instance $(j,k)=(1,0)$, which reads
\begin{multline}
-\tau^{-2}\vartheta_{10}(-1/\tau)^4=
-\sum_{n=1}^{+\infty}\mathrm{r}_4\big(n,\Z+\tfrac12\big)\,\tau^{-2}\,
\e^{-\imag\pi n/\tau}
\\
=1+\sum_{n=1}^{+\infty}\big(\mathrm{r}_4(n,\Z)-
\mathrm{r}_4\big(n,\Z+\tfrac12\big)\big)
\,\e^{\imag\pi n\tau}
=\vartheta_{01}(\tau)^4.
\label{eq:theta1.1-3}
\end{multline}
Taking primitives with respect to $\tau$ in \eqref{eq:theta1.1-2} gives
the identity
\begin{equation}
\tau^{-1}-\tau=c_0+\sum_{n=1}^{+\infty}\frac{\mathrm{r}_4(n,\Z)}{\imag\pi n}
\,\big(\e^{\imag\pi n\tau}+\e^{-\imag\pi n/\tau}\big),
\label{eq:theta1.1-4}
\end{equation}
for some appropriate constant $c_0$. 
In a similar fashion, by taking primitives in \eqref{eq:theta1.1-3}, we
find that
\begin{equation}
\tau=c_1+\sum_{n=1}^{+\infty}\frac{\mathrm{r}_4(n,\Z+\frac12)}{\imag\pi n}
\,\big(\e^{\imag\pi n\tau}-\e^{-\imag\pi n/\tau}\big)-
\sum_{n=1}^{+\infty}\frac{\mathrm{r}_4(n,\Z)}{\imag\pi n}\,\e^{\imag\pi n\tau}.
\label{eq:theta1.1-5}
\end{equation}
Moreover, changing variables in \eqref{eq:theta1.1-5}, it follows that
\begin{equation}
-\tau^{-1}=c_1+\sum_{n=1}^{+\infty}\frac{\mathrm{r}_4(n,\Z+\frac12)}{\imag\pi n}
\,\big(\e^{-\imag\pi n/\tau}-\e^{\imag\pi n\tau}\big)-
\sum_{n=1}^{+\infty}\frac{\mathrm{r}_4(n,\Z)}{\imag\pi n}\,\e^{-\imag\pi n/\tau}.
\label{eq:theta1.1-6}
\end{equation}
As we add up the relations \eqref{eq:theta1.1-5} and \eqref{eq:theta1.1-6} and
compare the resulting formula with \eqref{eq:theta1.1-4}, we derive the
relation of the integration constants $c_0,c_1$:
\begin{equation}  
c_0+2c_1=0.
\end{equation}
The formula \eqref{eq:theta1.1-5} allows us to obtain the value of the
constants $c_0,c_1$ by insertion of the value $\tau=\imag$:
\begin{equation}
\frac{\imag}{2\pi}\,c_0=\frac{c_1}{\imag\pi}=\frac{1}{\pi}-\sum_{n=1}^{+\infty}
\frac{\mathrm{r}_4(n,\Z)}{\pi^2n}\,\e^{-\pi n}.
\end{equation}
The identities \eqref{eq:theta1.1-5} and \eqref{eq:theta1.1-6}
are hyperbolic Fourier series expansions of $\tau$ and $-\tau^{-1}$.
We next evaluate $c_0$ and $c_1$.

\subsection{Triple products and logarithmic hyperbolic expansions}

We use the following three Jacobi product representations:
\begin{equation}
\vartheta_{00}(\tau)=\prod_{m=1}^{+\infty}
(1-\e^{\imag2m\pi\tau})(1+\e^{\imag(2m-1)\pi\tau})^2
\end{equation}
while
\begin{equation}
\vartheta_{01}(\tau)=\prod_{m=1}^{+\infty}
(1-\e^{\imag2m\pi\tau})(1-\e^{\imag(2m-1)\pi\tau})^2
\end{equation}
and
\begin{equation}
\vartheta_{10}(\tau)=2\,\e^{\imag\pi\tau/4}
\prod_{m=1}^{+\infty}(1-\e^{\imag2m\pi\tau})(1+\e^{\imag2m\pi\tau})^2.
\end{equation}
We will use the functional equation \eqref{eq:theta1.1''''} with 
$(j,k)=(0,0)$,
\begin{multline}
(\tau/\imag)^{-1/2}\vartheta_{00}(-1/\tau)=
(\tau/\imag)^{-1/2}\prod_{m=1}^{+\infty}
(1-\e^{-\imag2m\pi/\tau})(1+\e^{-\imag(2m-1)\pi/\tau})^2
\\
=\prod_{m=1}^{+\infty}(1-\e^{\imag2m\pi\tau})(1+\e^{\imag(2m-1)\pi\tau})^2
=\vartheta_{00}(\tau).
\label{eq:theta1.1-9}
\end{multline}
as well as with $(j,k)=(0,1)$,
\begin{multline}
(\tau/\imag)^{-1/2}\vartheta_{01}(-1/\tau)=
(\tau/\imag)^{-1/2}\prod_{m=1}^{+\infty}
(1-\e^{-\imag2m\pi/\tau})(1-\e^{-\imag(2m-1)\pi/\tau})^2
\\
=2\,\e^{\imag\pi\tau/4}
\prod_{m=1}^{+\infty}(1-\e^{\imag2m\pi\tau})(1+\e^{\imag2m\pi\tau})^2
=\vartheta_{10}(\tau).
\label{eq:theta1.1-10}
\end{multline}
Taking logarithms in \eqref{eq:theta1.1-9} and \eqref{eq:theta1.1-10}, 
we find that
\begin{multline}
\frac12\log\frac{\tau}{\imag}
=\sum_{m=1}^{+\infty}\Big(\log(1-\e^{-\imag2m\pi/\tau})
+2\log(1+\e^{-\imag(2m-1)\pi/\tau})
\\
-\log(1-\e^{\imag2m\pi\tau})
-2\log(1+\e^{\imag(2m-1)\pi\tau})\Big)
\label{eq:theta1.1-9.1}
\end{multline}
and
\begin{multline}
\frac12\log\frac{\tau}{\imag}+\frac{\imag\pi\tau}{4}
=-\log2+\sum_{m=1}^{+\infty}\Big(\log(1-\e^{-\imag2m\pi/\tau})
\\
+2\log(1-\e^{-\imag(2m-1)\pi/\tau})
-\log(1-\e^{\imag2m\pi\tau})
-2\log(1+\e^{\imag2m\pi\tau})\Big).
\label{eq:theta1.1-10.1}
\end{multline}
From \eqref{eq:theta1.1-9.1} and \eqref{eq:theta1.1-10.1} we deduce that
\begin{equation}
\frac{\imag\pi\tau}{4}
=-\log 2-2\sum_{m=1}^{+\infty}\bigg(
\log\frac{1+\e^{-\imag(2m-1)\pi/\tau}}{1-\e^{-\imag(2m-1)\pi/\tau}}
-\log\frac{1+\e^{\imag(2m-1)\pi\tau}}{1+\e^{\imag2m\pi\tau}}\bigg),
\label{eq:theta1.1-11.2}
\end{equation}
so that consequently,
\begin{multline}
\frac{\imag}{2\pi\tau}
=\frac{2}{\pi^2}\log 2+\frac{4}{\pi^2}\sum_{m=1}^{+\infty}
\bigg(
\log\frac{1+\e^{\imag(2m-1)\pi\tau}}{1-\e^{\imag(2m-1)\pi\tau}}
-\log\frac{1+\e^{-\imag(2m-1)\pi/\tau}}{1+\e^{-\imag2m\pi/\tau}}\bigg)
\\
=
\frac{2}{\pi^2}\log 2+\frac{8}{\pi^2}\sum_{m=1}^{+\infty}
\sum_{k=0}^{+\infty}
\frac{1}{2k+1}\e^{\imag(2m-1)(2k+1)\pi\tau}
\\
+\frac{4}{\pi^2}\sum_{m=1}^{+\infty}
\sum_{k=1}^{+\infty}
\frac{(-1)^{k-1}}{k}\big(\e^{-\imag2mk\pi/\tau}-
\e^{-\imag(2m-1)k\pi/\tau}\big).
\label{eq:theta1.1-11.3}
\end{multline}
We compare this with \eqref{eq:theta1.1-6}:
\begin{equation}
\frac{\imag}{2\pi \tau}=\frac{c_1}{\imag2\pi}
+\sum_{n=1}^{+\infty}\frac{\mathrm{r}_4(n,\Z+\frac12)}{2\pi^2 n}
\,\big(\e^{\imag\pi n\tau}-\e^{-\imag\pi n/\tau}\big)+
\sum_{n=1}^{+\infty}\frac{\mathrm{r}_4(n,\Z)}{2\pi^2 n}\,\e^{-\imag\pi n/\tau}.
\label{eq:theta1.1-6.01}
\end{equation}
The expansions \eqref{eq:theta1.1-11.3} and \eqref{eq:theta1.1-6.01}
are both holomorphic hyperbolic series expansions of the same function 
with coefficients of at most polynomial growth, so they must 
coincide. The constant parts being the same, we must have
\begin{equation}
c_1=\imag\,4\pi^{-1}\log2,
\end{equation}
so that \eqref{eq:theta1.1-6.01} now reads
\begin{equation}
\frac{\imag}{2\pi \tau}=\frac{2}{\pi^2}\log2
+\sum_{n=1}^{+\infty}\frac{\mathrm{r}_4(n,\Z+\frac12)}{2\pi^2 n}
\,\e^{\imag\pi n\tau}+
\sum_{n=1}^{+\infty}\frac{\mathrm{r}_4(n,\Z)-\mathrm{r}_4(n,\Z+\frac12)}{2\pi^2 n}
\,\e^{-\imag\pi n/\tau}.
\label{eq:theta1.1-6.02}
\end{equation}
\subsection{Boundary distributions and differentiated expansions}

The identification of the remaining coefficients amounts to some variant of
Jacobi's four-square theorem, and is omitted. We may understand
\eqref{eq:theta1.1-6.02} in terms of hyperbolic Fourier series of the
real and imaginary parts, as the distributional limit value on the real
line of the left-hand side in \eqref{eq:theta1.1-6.02} 
equals
\[
\frac12\,\delta_0(t)+\imag\,\mathrm{pv}\frac{1}{2\pi t}.
\]
Taking real and imaginary parts in \eqref{eq:theta1.1-6.02} and
restriction to the real lines gives the two hyperbolic Fourier series
representations
\begin{equation}
\delta_0(t)=\frac{4}{\pi^2}\log2
+\sum_{n=1}^{+\infty}\frac{\mathrm{r}_4(n,\Z+\frac12)}{\pi^2 n}
\,\cos(\pi nt)+
\sum_{n=1}^{+\infty}\frac{\mathrm{r}_4(n,\Z)-\mathrm{r}_4(n,\Z+\frac12)}{\pi^2 n}
\,\cos(\pi n/t).
\label{eq:theta1.1-6.03}
\end{equation}
and
\begin{equation}
\mathrm{pv}\frac{1}{\pi t}=
\sum_{n=1}^{+\infty}\frac{\mathrm{r}_4(n,\Z+\frac12)}{\pi^2 n}
\,\sin(\pi nt)-
\sum_{n=1}^{+\infty}\frac{\mathrm{r}_4(n,\Z)-\mathrm{r}_4(n,\Z+\frac12)}{\pi^2 n}
\,\sin(\pi n/t).
\label{eq:theta1.1-6.04}
\end{equation}
However, there is one more function whose
hyperbolic Fourier series pops up in the above calculations. 
Indeed, from \eqref{eq:theta1.1-9.1}, we find that
\begin{multline}
\frac12\log\frac{\tau}{\imag}
=\sum_{m=1}^{+\infty}\sum_{k=1}^{+\infty}
\frac{1}{k}\Big(\e^{\imag2mk\pi\tau}
-\e^{-\imag2mk\pi/\tau}
+2(-1)^{k-1}\e^{-\imag(2m-1)k\pi/\tau}
\\
-2(-1)^{k-1}\e^{\imag(2m-1)k\pi\tau})\Big)
=\sum_{n=1}^{+\infty}c_n\,\big(\e^{\imag n\pi\tau}-\e^{-\imag n\pi/\tau}\big),
\label{eq:theta1.1-9.1.1}
\end{multline}
where the coefficients $c_n$ are given by
\begin{equation}
\qquad c_n:=\sum_{m,k\in\Z_{>0}:\,2mk=n}\frac{1}{k}+
2\sum_{m,k\in\Z_{>0}:\,(2m-1)k=n}\frac{(-1)^k}{k}.
\end{equation}

\Needspace{11\baselineskip}
For comparison with classical arithmetic identities, we record the relation
to Jacobi's formula and Lagrange's four-square theorem.

\begin{rem}
\label{rem:jacobi-lagrange-four-squares}
Write $n=2^a m$, where $m$ is odd. Comparing the divisor-sum
formula for $c_n$ with Jacobi's four-square formula gives
\[
\mathrm{r}_4(n,\Z)=
\begin{cases}
-4n c_n,&a=0,\\
12m c_n,&a\ge1.
\end{cases}
\]
Indeed, these numbers equal $8\sigma_1(m)$ and $24\sigma_1(m)$,
respectively, where $\sigma_1(m)=\sum_{d\mid m}d$. Their strict
positivity for every $n\ge1$ recovers Lagrange's four-square theorem.
\end{rem}

Taking real and imaginary parts, we obtain the hyperbolic Fourier series 
expansions 
\begin{equation}
\log|t|
=2\sum_{n=1}^{+\infty}c_n\big(\cos(n\pi t)
-\cos(n\pi/t)\big)
\label{eq:theta1.1-9.1.2}
\end{equation}
and
\begin{equation}
\mathrm{sgn}(t)
=-\frac{4}{\pi}\sum_{n=1}^{+\infty}
c_n\big(\sin(n\pi t)
+\sin(n\pi/t)\big)
\label{eq:theta1.1-9.1.3}
\end{equation}
both of which converge in the sense of distribution theory. Moreover, taking
derivatives in \eqref{eq:theta1.1-9.1.2} and \eqref{eq:theta1.1-9.1.3}, we 
obtain the power skewed hyperbolic Fourier series expansions
\begin{equation}
\textrm{pv}\frac{1}{\pi t}
=-2\sum_{n=1}^{+\infty}n\,c_n\big(\sin(n\pi t)
+t^{-2}\sin(n\pi/t)\big)
\label{eq:theta1.1-9.1.4}
\end{equation}
and
\begin{equation}
\delta_0(t)
=-{2}\sum_{n=1}^{+\infty}
n\,c_n\big(\cos(n\pi t)
- t^{-2}\cos(n\pi/t)\big),
\label{eq:theta1.1-9.1.5}
\end{equation}
with convergence in the sense of distribution theory (on the extended
real line).
 
\section{The Dirichlet problem in a half-plane}
\subsection{The strip and its boundary geometry}

Fix a parameter $\epsilon>0$, and let $\calS_\epsilon$ denote
the strip 
\[
\calS_\epsilon:=\big\{\zeta\in\C:\,\,|\im\,\zeta|<\epsilon\big\},
\]
while $\Hyp_{-\epsilon}$ denotes the half-plane
$\Hyp_{-\epsilon}:=\Hyp\cup\calS_\epsilon$.

\subsection{The Dirichlet problem with smooth growing data}

The growth-controlled splitting below is proved in
Subsection~\ref{app:modified-Cauchy}. Its logarithmic loss does not
affect the polynomial coefficient-growth conclusions used in the
skewed HFS constructions.

\begin{thm}\label{thm:growthcontrol}
Suppose $F$ is holomorphic on $\calS_\epsilon=\{z:|\im z|<\epsilon\}$,
and, uniformly on this strip,
\[
 |F(z)|\le C(1+|z|)^\alpha\log^\gamma(2+|z|),
 \qquad \alpha,\gamma\ge0.
\]
For each $0<\delta<\epsilon$, there exist $F_+$ holomorphic and
$F_-$ conjugate-holomorphic on $\{\im z> -\delta\}$ such that
\[
 F(x)=F_+(x)+F_-(x),\qquad x\in\R,
\]
and, for $\im z\ge0$,
\[
 |F_+(z)|+|F_-(z)|\le C_\delta
 (1+|z|)^\alpha\log^{\gamma+1}(2+|z|).
\]
In particular the power exponent may be taken to be $\alpha+\eta$
for each $\eta>0$.
\end{thm}

Some qualifications on the range of the preceding splitting theorem are useful.

\begin{rem}
The preceding theorem is stated for a horizontal strip and
$\gamma\ge0$. Rotation and translation give the corresponding
vertical-line formulation. The theorem alone does not establish an
estimate retaining a \emph{negative} logarithmic exponent, nor does it
assert uniform bounds in both singly slit continuation domains.
Those stronger claims require additional arguments. In the
power-skewed application below, we state the precise local input
as an explicit hypothesis rather than infer it from this theorem.
\end{rem}

\section{The Schwarz transform and its consequences}
\label{sec:Schwarz}

\subsection{The Schwarz transform based on reflection
in the circle}
We first recall the Schwarz transform introduced in 
\cite{BHM}, which is based on reflection in the semi-circle
\[
\Te_+:=\{\tau\in\Hyp:\,|\tau|=1\}. 
\]

\begin{defn}
Suppose $h:\,\Hyp\to\C$ is harmonic, so that the function can be split
uniquely as
\[
h(\tau)=h(\imag)+h_+(\tau)+h_-(\tau),
\]
where $h_+:\,\Hyp\to\C$ is holomorphic with $h_+(\imag)=0$ and
$h_-:\,\Hyp\to\C$ is conjugate-holomorphic with $h_-(\imag)=0$.
The \emph{Schwarz transform} of $h$, written $\shin h$, is the
holomorphic function
\[
\shin\, h(\tau):=h(\imag)+h_+(\tau)+h_-\Big(\frac{1}{\bar\tau}\Big),
\qquad\tau\in\Hyp.
\]  
\label{def:shin}
\end{defn}

It is natural to ask when we can recover the harmonic function $h$ from
knowing its Schwarz transform. We will only consider harmonic functions
$h$ that are $2$-periodic: $h(\tau+2)=h(\tau)$.

\subsection{Solution scheme for the inverse Schwarz
transform problem}
\label{subsec:Solutionscheme-gen}
The solution scheme for the inverse Schwarz transform problem was
outlined in \cite{BHM}. The construction begins with a solution $h_0$ of the
Dirichlet problem on $\calD_\Theta$ satisfying the conditions below:
(i) $h_0$
is harmonic in $\calD_\theta$, 

(ii) $h_0$ extends continuously to the
semicircle $\Te_+$ with boundary values $h_0=f$ on $\Te_+$, and 

(iii)
along the linear boundaries of $\calD_\theta$ we have periodic
conditions 
\[
\forall y>0:\,\,\,h_0(-1+\imag y)=h_0(1+\imag y)\quad\text{and}\quad
\partial_x h_0(-1+\imag y)=\partial_x h_0(1+\imag y).  
\]  
In addition, 

(iv) in $\calD_\Theta$, we require that $h_0(\tau)=\Ordo(1)$ 
as $\im\,\tau\to+\infty$. 

Here, it is given that the boundary data function 
$f:\T_+\to\C$ extends to a holomorphic function in $\Hyp$. While it is not
immediately clear that such a solution $h_0$ exists and is unique, it can
nevertheless be established that for a given $f$, such a solution $h_0$ 
does indeed exist. However, at this level of generality it is not unique.
The nonuniqueness is associated with the cusp points at $\pm1$. 
Next, by Schwarz reflection and periodicity, the function $h_0$ extends
uniquely to a harmonic function $h_\infty:\Hyp\to\C$, and then $h_\infty$
is $2$-periodic, with $\shin\, h_\infty=f$. So, the choice of the nonunique
function $h_0$ determines its extension $h_\infty$. By the way, it is the
the fact that the data  $f$ extends holomorphically to $\Hyp$ that leads to 
the harmonic extension of the solution $h_0$ to all of $\Hyp$, so this may 
be viewed as a particular instance of elliptic regularity. 

The main properties of $h_\infty$ are:

(a) $h_\infty:\Hyp\to\C$ is harmonic and $h_\infty(\tau)=\Ordo(1)$ holds as
$\im\,\tau\to+\infty$, 

(b) $h_\infty$ is $2$-periodic, that is, $h_\infty(\tau+2)=h_\infty(\tau)$ holds,

(c) $\shin\,h_\infty=f$. 

From the property (c) we may derive also the reflection property

(d) $h_\infty+h_\infty\circ\Strans^\ast=f+f\circ \Strans^\ast$, where 
$\Strans^\ast(\tau)=1/\bar\tau$.

\medskip

\begin{figure}[t!]
\centering  
\includegraphics[width=1\linewidth]{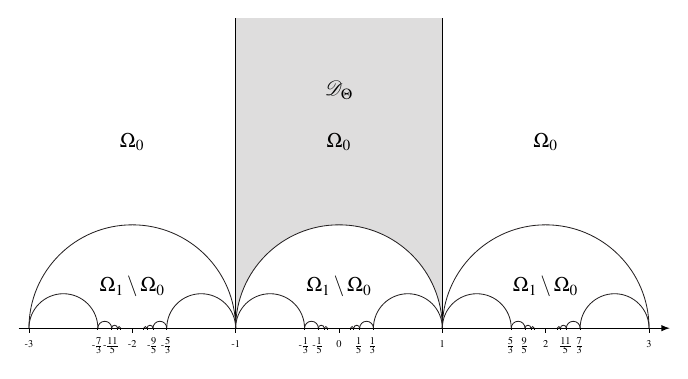}
\caption{The initial periodic domain $\Omega_0$ and the new region
$\Omega_1\setminus\Omega_0$ reached after one reflection and periodic extension.
The theta fundamental cell $\calD_\Theta$ is shaded in gray.}  
\label{fig-2.1}
\end{figure}

Using Definition~\ref{def:shin}, we decompose $h_\infty$ as follows:
\[
h_\infty(\tau)=h_\infty(\imag)+h^+_\infty(\tau)+h^-_\infty(\tau),
\]
where $h_+^\infty:\Hyp\to\C$ is holomorphic and $h_-^\infty:\Hyp\to\C$ is 
conjugate-holomorphic, both with $h_\infty^+(\imag)=h_\infty^-(\imag)=0$.
As we write out the above property (d) in terms of the splitting, we find
that
\begin{equation}
2h_\infty(\imag)+(h_\infty^+ +h_\infty^-\circ \Strans^\ast)+
(h_\infty^- +h_\infty^+\circ \Strans^\ast)=2f(\imag) +(f-f(\imag))+
(f\circ\Strans^\ast-f(\imag)),
\end{equation}  
and then, up an additive constant, the holomorphic and conjugate-holomorphic 
parts on both sides must coincide. This results in the relations 
$h_\infty(\imag)=f(\imag)$,
\begin{equation}
h_\infty^+ +h_\infty^-\circ \Strans^\ast=f-f(\imag)
\end{equation}
and
\begin{equation}
h_\infty^+\circ\Strans^\ast +h_\infty^-=f\circ\Strans^\ast-f(\imag).
\end{equation}
The latter two are clearly equivalent after composition by $\Strans^\ast$. 
The periodicity of $h_\infty$ implies that
$h_\infty^+(\tau+2)-h_\infty^+(\tau)$ is holomorphic and the
opposite of a conjugate-holomorphic function. Hence this
difference is a constant $c$, and the corresponding difference
for $h_\infty^-$ is $-c$. To determine $c$, consider the mean
\[
 H(y)=\tfrac12\int_{-1}^1h_\infty(x+\imag y)\,\mathrm dx.
\]
Harmonicity and periodicity imply $H''(y)=0$, while boundedness
of $h_\infty$ as $y\to+\infty$ makes $H$ constant. The
Cauchy-Riemann equations for the two components give
$H'(y)=\imag c$. Thus $c=0$, proving that the components are
separately $2$-periodic:
\begin{equation}
h_\infty^+\circ\Ttrans^2=h_\infty^+,\quad
h_\infty^-\circ\Ttrans^2=h_\infty^-.
\label{eq:period2}
\end{equation}
To simplify the notation, we write $f_0:=f-f(\imag)$.
By applying a suitable integral formula which solves the Dirichlet problem,
we obtain $h_0$ from $f$, that is, $h_\infty$ on $\calD_\theta$. This gives
us direct control on $h_\infty$ and hence $h_\infty^+,h_\infty^-$ there. We 
need to extend the control to the remainder of $\Hyp$, which by periodicity 
amounts to control on $\D_+:=\D\cap\Hyp$. To achieve this control, we have 
at our disposal the equations
\begin{equation}
\begin{cases}
h_\infty^+= -h_\infty^-\circ \Strans^\ast+f_0,\\
h_\infty^-=-h_\infty^+\circ\Strans^\ast+f_0\circ\Strans^\ast,
\end{cases}
\end{equation}
which we may combine with periodicity \eqref{eq:period2}.
We obtain as a first step
\begin{equation}
\begin{cases}
h_\infty^+= -h_\infty^-\circ\Ttrans^{2k}\circ \Strans^\ast+f_0,\\
h_\infty^-=-h_\infty^+\circ\Ttrans^{2k}\circ\Strans^\ast+f_0\circ\Strans^\ast,
\end{cases}
\label{eq:iteration1}
\end{equation}
for any integer $k\in\Z$. 
We now connect with the 
\emph{hyperbolically lifted conjugate Gauss-type map}
$\mathbbm{g}^\ast_2:\D_+\to\Hyp$ given by
\begin{equation}
\mathbbm{g}^\ast_2(\tau)=
\Ttrans^{2k(\tau)}\circ\Strans^\ast
(\tau),\qquad\tau\in\D_+,
\label{eq:g2map1*}
\end{equation}
where $k(\tau)\in\Z$ is chosen so that 
\[
-1\le\re\,\mathbbm{g}^\ast_2(\tau)<1
\]
holds. As we insert the choice $k=k(\tau)$ into \eqref{eq:iteration1},
we find that for $\tau\in\D_+$,
\begin{equation}
\begin{cases}
h_\infty^+(\tau)= -h_\infty^-\circ\mathbbm{g}_2^\ast(\tau)+f_0(\tau),\\
h_\infty^-(\tau)=-h_\infty^+\circ\mathbbm{g}_2^\ast(\tau)+
f_0\circ\Strans^\ast(\tau).
\end{cases}
\label{eq:iteration2}
\end{equation}
By Remark 8.3.2 in \cite{BHM}, 
\[
\im\,\mathbbm{g}_2^\ast(\tau)=\frac{\im\tau}{|\tau|^2}>\im\,\tau,\qquad
\tau\in\D_+,
\]
so $\mathbbm{g}_2^\ast(\tau)$ is further away from the real line than $\tau$
itself.
Now, it is either true that $\mathbbm{g}_2^\ast(\tau)\in\D_+$ or 
$|\mathbbm{g}_2^\ast(\tau)|\ge1$. In the latter instance,
$\mathbbm{g}_2^\ast(\tau)
\in\bar\calD_\Theta$, the closure of the fundamental domain $\calD_\Theta$, and
the iteration stops, since \eqref{eq:iteration2} controls $h_\infty^+(\tau)$
and $h_\infty^-(\tau)$ in terms of values of $h_\infty^+,h_\infty^-$ on 
$\bar\calD_\Theta$ and the known function $f_0$ at various points. If instead
$\mathbbm{g}_2^\ast(\tau)\in\D_+$, we repeat the same two identities.
Their iteration up to the first point in $\bar\calD_\Theta$ is described next.
Figure~\ref{fig-2.1} shows the initial periodic domain and its first
enlargement under reflection.

\subsection{The fly-catcher algorithm and its height parameter}
\label{subsec:fly-catcher}

We recall the \emph{fly-catcher algorithm} of \cite[Section~8]{BHM}, which
associates an algorithmic height number
$\mathbbm{n}^\ast_{\mathrm{alg}}(\tau)\in\Z_{\ge0}$ with each point $\tau\in\Hyp$.
It is $2$-periodic in $\tau$, and $\mathbbm{n}^\ast_{\mathrm{alg}}(\tau)=0$ holds
if $\tau-2k\in\bar \calD_\Theta$ holds for some $k\in\Z$. Otherwise, 
$\tau-2k\in\D_+$ for some $k\in\Z$, and we may without loss of generality
assume that $k=0$. So, we declare, for $\tau\in\D_+$, that 
$\mathbbm{n}^\ast_{\mathrm{alg}}(\tau)=N$ holds if
\[
(\mathbbm{g}_2^\ast)^j(\tau)\in\D_+,\qquad j=0,\ldots,N-1,
\]
while $(\mathbbm{g}_2^\ast)^N(\tau)\in\bar\calD_\Theta$.
In case $N=\mathbbm{n}^\ast_{\mathrm{alg}}(\tau)$ is even, that is, $N=2n$ holds 
for some  $n\in\Z_{\ge0}$, we find that
\begin{equation}
h_\infty^+(\tau)= h_\infty^+\circ(\mathbbm{g}_2^\ast)^{2n}(\tau)
+\sum_{j=0}^{n-1}
\Big(-f_0\circ\Strans^\ast\circ(\mathbbm{g}_2^\ast)^{2j+1}(\tau)
+f_0\circ(\mathbbm{g}_2^\ast)^{2j}(\tau) \Big)
\label{eq:iteration4}
\end{equation}
and
\begin{equation}
h_\infty^-(\tau)= h_\infty^-\circ(\mathbbm{g}_2^\ast)^{2n}(\tau)
+\sum_{j=0}^{n-1}
\Big(-f_0\circ(\mathbbm{g}_2^\ast)^{2j+1}(\tau)
+f_0\circ\Strans^\ast\circ(\mathbbm{g}_2^\ast)^{2j}(\tau) \Big).
\label{eq:iteration5}
\end{equation}
In the remaining case that $N=\mathbbm{n}^\ast_{\mathrm{alg}}(\tau)$ is odd, 
that is, $N=2n+1$ holds,  the corresponding formul\ae{} are
\begin{equation}
h_\infty^+(\tau)= -h_\infty^-\circ(\mathbbm{g}_2^\ast)^{2n+1}(\tau)
-\sum_{j=0}^{n-1}
f_0\circ\Strans^\ast\circ(\mathbbm{g}_2^\ast)^{2j+1}(\tau)
+\sum_{j=0}^{n}f_0\circ(\mathbbm{g}_2^\ast)^{2j}(\tau) 
\label{eq:iteration6}
\end{equation}
and
\begin{equation}
h_\infty^-(\tau)= -h_\infty^+\circ(\mathbbm{g}_2^\ast)^{2n+1}(\tau)
-\sum_{j=0}^{n-1}
f_0\circ(\mathbbm{g}_2^\ast)^{2j+1}(\tau)
+\sum_{j=0}^{n}f_0\circ\Strans^\ast\circ(\mathbbm{g}_2^\ast)^{2j}(\tau),
\label{eq:iteration7}
\end{equation}
where it is tacitly assumed that $\tau\in\D_+$.

\section{Power-skewed hyperbolic Fourier series}
\label{sec:power-skewed}
\subsection{Reduction by Jacobi theta multipliers}
We assume $g:\Hyp\to\C$ is holomorphic with $g(\imag)=0$, and put
\[
f=\vartheta_{00}^{-2\beta}g,
\]
so that $f:\Hyp\to\C$ is holomorphic as well, with $f(\imag)=0$, where 
$\beta\in\R_{\ge0}$ is a fixed parameter.
We expand $f$ in a hyperbolic Fourier series, which in turn leads to a power 
skewed hyperbolic Fourier series expansion of $g$. The solution algorithm for
hyperbolic Fourier series then supplies two $2$-periodic functions 
$h_\infty^+$ and $h_\infty^-$, holomorphic and conjugate-holomorphic in 
$\Hyp$, respectively, with $h_\infty^+(\imag)=h_\infty^-(\imag)=0$ and
$h_\infty^+(\tau)=\Ordo(1)$ and $h_\infty^-(\tau)=\Ordo(1)$ as 
$\im\,\tau\to+\infty$, such that 
\[
f=h_\infty^+ +h_\infty^-\circ\Strans^\ast.
\]
In terms of representing the function $g$, this means that
\[
g(\tau)=\vartheta_{00}(\tau)^{2\beta} h_\infty^+(\tau) +(\tau/\imag)^{-\beta}
(\bar\vartheta_{00}^{2\beta}h_\infty^-)\circ\Strans^\ast(\tau),
\]
if we take into account the functional equation for $\vartheta_{00}$. If
we write
\begin{equation}
g_\beta^+:=\vartheta_{00}^{2\beta}h_\infty^+,\quad
g_\beta^-:=\bar\vartheta_{00}^{2\beta}h_\infty^-,
\label{eq:gbetadef}
\end{equation}
then $g_\beta^+:\Hyp\to\C$ is holomorphic and $2$-periodic while
$g_\beta^-:\Hyp\to\C$ is instead conjugate-holomorphic and $2$-periodic,  
with $g_{\beta}^+(\tau)=\Ordo(1)$ and  $g_{\beta}^-(\tau)=\Ordo(1)$ as 
$\im\,\tau\to+\infty$ and $g_\beta^+(\imag)=g_\beta^-(\imag)=0$, and $g$ has 
the decomposition
\[
g(\tau)=g_\beta^+(\tau) +(\tau/\imag)^{-\beta}
g_\beta^-\circ\Strans^\ast(\tau).
\]  
We intend to study the behavior of the $2$-periodic functions $g_\beta^+$ and 
$g_\beta^-$ in the semi-disk $\D_+$. Our starting point is the collection of 
identities expressed by \eqref{eq:iteration4},  \eqref{eq:iteration5}, 
\eqref{eq:iteration6},  and
\eqref{eq:iteration7}, all valid in $\D_+$. 
Since $f(\imag)=0$ is assumed, we have $f=f_0$ in terms of those formul\ae{}.
The height parameter $\mathbbm{n}^\ast_{\mathrm{alg}}(\tau)$ determines
which of the pairs \eqref{eq:iteration4}-\eqref{eq:iteration5}
and \eqref{eq:iteration6}-\eqref{eq:iteration7} applies. If 
$\mathbbm{n}^\ast_{\mathrm{alg}}(\tau)=N$ is even, we write $N=2n$, and use
\eqref{eq:iteration4} to determine that
\begin{multline}
g_\beta^+(\tau)=\vartheta_{00}(\tau)^{2\beta}h_\infty^+(\tau)
= \vartheta_{00}(\tau)^{2\beta}
h_\infty^+\circ(\mathbbm{g}_2^\ast)^{2n}(\tau)
\\
+\sum_{j=0}^{n-1}
\Big(-\vartheta_{00}(\tau)^{2\beta}\,
f\circ\Strans^\ast\circ(\mathbbm{g}_2^\ast)^{2j+1}(\tau)
+\vartheta_{00}(\tau)^{2\beta}\,
f\circ(\mathbbm{g}_2^\ast)^{2j}(\tau) \Big)
\\
= \big[\vartheta_{00}(\tau)^{2\beta}\vartheta_{00}^{-2\beta}
\circ(\mathbbm{g}_2^\ast)^{2n}(\tau)\big]
\,g_\beta^+\circ(\mathbbm{g}_2^\ast)^{2n}(\tau)
\\
+\sum_{j=0}^{n-1}
\Big(-\big[\vartheta_{00}(\tau)^{2\beta}\,\vartheta_{00}^{-2\beta}
\circ\Strans^\ast\circ(\mathbbm{g}_2^\ast)^{2j+1}(\tau)\big]
\,g\circ\Strans^\ast\circ(\mathbbm{g}_2^\ast)^{2j+1}(\tau)
\\
+\big[\vartheta_{00}(\tau)^{2\beta}\,\vartheta_{00}^{-2\beta}
\circ(\mathbbm{g}_2^\ast)^{2j}(\tau)\big] 
g\circ(\mathbbm{g}_2^\ast)^{2j}(\tau) \Big).
\label{eq:iteration4.1}
\end{multline}
We see the need to analyze the expressions
\[
\vartheta_{00}(\tau)^{2\beta}\,\vartheta_{00}^{-2\beta}
\circ(\mathbbm{g}_2^\ast)^{2j}(\tau),
\quad
\vartheta_{00}(\tau)^{2\beta}\,\vartheta_{00}^{-2\beta}
\circ\Strans^\ast\circ(\mathbbm{g}_2^\ast)^{2j+1}(\tau).
\]
The functional equation for $\vartheta_{00}$ can be written in the form
\[
\vartheta_{00}\circ \Strans=\mathrm{j}\,\vartheta_{00},\quad
\vartheta_{00}\circ \Strans^\ast=\mathrm{j}_\ast\,\bar\vartheta_{00},
\]
where the Jacobians $\mathrm{j},\mathrm{j}_\ast$ are given by
\[
\mathrm{j}(\tau):=(\tau/\imag)^{1/2},\quad
\mathrm{j}_\ast(\tau):=(\imag\bar\tau)^{1/2}.
\]
To define the Jacobian cocycles uniformly for both parities, put
$\tau_j=(\mathbbm{g}_2^\ast)^j(\tau)$ and, for $k\ge0$, set
\[
\begin{aligned}
J_k^{-2\beta}(\tau)
&:=\prod_{\substack{0\le j<k\\ j\text{ even}}}
\mathrm{j}(\tau_j)^{-2\beta}
\prod_{\substack{0\le j<k\\ j\text{ odd}}}
\mathrm{j}_\ast(\tau_j)^{-2\beta},\\
J_{\ast,k}^{-2\beta}(\tau)
&:=\overline{J_k^{-2\beta}(\tau)}.
\end{aligned}
\]
Empty products are equal to $1$. Since $\beta$ is real and
$\mathrm{j}_\ast=\overline{\mathrm{j}}$, the second formula interchanges
$\mathrm{j}$ and $\mathrm{j}_\ast$ in the first product. These
conventions agree with the explicit even and odd factors below.
The first form of the functional equation is traditional, while the second uses 
also the well-known symmetry property 
\[
\vartheta_{00}(-\bar\tau)=\bar\vartheta_{00}(\tau).
\]

In terms of the automorphic property coming from the functional equation and
the $2$-periodicity of $\vartheta_{00}$, we find that
\[
\vartheta_{00}^{-2\beta}\circ\mathbbm{g}_2^\ast=\vartheta_{00}^{-2\beta}
\circ\Ttrans^{2k(\tau)}\circ\Strans^\ast=\vartheta_{00}^{-2\beta}\circ
\Strans^\ast=\mathrm{j}_\ast^{-2\beta}\bar\vartheta_{00}^{-2\beta},
\]
and, consequently, that
\[
\vartheta_{00}^{-2\beta}\circ(\mathbbm{g}_2^\ast)^2=
[\mathrm{j}_\ast^{-2\beta}\circ\mathbbm{g}_2^\ast]
\,[\bar\vartheta_{00}^{-2\beta}\circ
\mathbbm{g}_2^\ast]=[\mathrm{j}_\ast^{-2\beta}\circ\mathbbm{g}_2^\ast
\,\,\mathrm{j}^{-2\beta}]\,\,\vartheta_{00}^{-2\beta}.
\]
A more general formula is given by
\[
\vartheta_{00}^{-2\beta}\circ(\mathbbm{g}_2^\ast)^{2k}
=\vartheta_{00}^{-2\beta}\circ\Strans^\ast\circ(\mathbbm{g}_2^\ast)^{2k-1}
=J_{2k}^{-2\beta}
\vartheta_{00}^{-2\beta},
\]
where
\[
J_{2k}^{-2\beta}:=\mathrm{j}_\ast^{-2\beta}\circ(\mathbbm{g}_2^\ast)^{2k-1}
\,\,\mathrm{j}^{-2\beta}\circ(\mathbbm{g}_2^\ast)^{2k-2}\cdots
\mathrm{j}_\ast^{-2\beta}\circ\mathbbm{g}_2^\ast
\,\,\mathrm{j}^{-2\beta}
\]
is the induced power of the Jacobian factor. For $k=0$, we have
$J_0^{-2\beta}=1$. In terms of the above, the formula \eqref{eq:iteration4.1} 
simplifies pleasantly:
\begin{multline}
g_\beta^+(\tau)=
J_{2n}^{-2\beta}(\tau)
\,\,g_\beta^+\circ(\mathbbm{g}_2^\ast)^{2n}(\tau)
\\
-\sum_{j=1}^{n}
J_{2j}^{-2\beta}(\tau)
\,\,g\circ\Strans^\ast\circ(\mathbbm{g}_2^\ast)^{2j-1}(\tau)
+\sum_{j=0}^{n-1}J_{2j}^{-2\beta}(\tau)\,\, 
g\circ(\mathbbm{g}_2^\ast)^{2j}(\tau),
\label{eq:iteration4.2}
\end{multline}
valid for $\tau\in\D_+$ with 
$\mathbbm{n}^\ast_{\mathrm{alg}}(\tau)=2n$ even.
If we put
\[
J_{\ast,2k+1}^{-2\beta}:=\mathrm{j}_\ast^{-2\beta}\circ(\mathbbm{g}_2^\ast)^{2k}
\,\,\mathrm{j}^{-2\beta}\circ(\mathbbm{g}_2^\ast)^{2k-1}\cdots
\mathrm{j}^{-2\beta}\circ\mathbbm{g}_2^\ast
\,\,\mathrm{j}_\ast^{-2\beta}
\]
to express the conjugate-holomorphic Jacobian factor, the formula for 
$g_\beta^-$ based on \eqref{eq:iteration5} becomes
\begin{multline}
g_\beta^-(\tau)=\bar\vartheta_{00}(\tau)^{2\beta}h_\infty^-(\tau)
= \bar\vartheta_{00}(\tau)^{2\beta}
h_\infty^-\circ(\mathbbm{g}_2^\ast)^{2n}(\tau)
\\
+\sum_{j=0}^{n-1}
\Big(-\bar\vartheta_{00}(\tau)^{2\beta}\,
f\circ(\mathbbm{g}_2^\ast)^{2j+1}(\tau)
+\bar\vartheta_{00}(\tau)^{2\beta}\,
f\circ\Strans^\ast\circ(\mathbbm{g}_2^\ast)^{2j}(\tau) \Big)
\\
= \big[\bar\vartheta_{00}(\tau)^{2\beta}\bar\vartheta_{00}^{-2\beta}
\circ(\mathbbm{g}_2^\ast)^{2n}
(\tau)\big]
\,g_\beta^-\circ(\mathbbm{g}_2^\ast)^{2n}(\tau)
\\
+\sum_{j=0}^{n-1}
\Big(-\big[\bar\vartheta_{00}(\tau)^{2\beta}\,\vartheta_{00}^{-2\beta}
\circ(\mathbbm{g}_2^\ast)^{2j+1}(\tau)\big]
\,g\circ(\mathbbm{g}_2^\ast)^{2j+1}(\tau)
\\
+\big[\bar\vartheta_{00}(\tau)^{2\beta}\,\vartheta_{00}^{-2\beta}
\circ\Strans^\ast\circ(\mathbbm{g}_2^\ast)^{2j}(\tau)\big] 
g\circ\Strans^\ast\circ(\mathbbm{g}_2^\ast)^{2j}(\tau) \Big),
\label{eq:iteration5.1}
\end{multline}
so that 
\begin{multline}
g_\beta^-(\tau)
=
J^{-2\beta}_{\ast,2n}(\tau)\,
\,g_\beta^-\circ(\mathbbm{g}_2^\ast)^{2n}(\tau)
\\
+\sum_{j=0}^{n-1}J_{\ast,2j+1}^{-2\beta}(\tau)
\Big(-
\,g\circ(\mathbbm{g}_2^\ast)^{2j+1}(\tau)
+g\circ\Strans^\ast\circ(\mathbbm{g}_2^\ast)^{2j}(\tau) \Big),
\label{eq:iteration5.2}
\end{multline}
again valid for $\tau\in\D_+$ with 
$\mathbbm{n}^\ast_{\mathrm{alg}}(\tau)=2n$ even.
We need to resolve what happens when $\tau\in\D_+$ while
$\mathbbm{n}^\ast_{\mathrm{alg}}(\tau)=2n+1$ is odd.
If we do the same manipulations based on \eqref{eq:iteration6}
and \eqref{eq:iteration7},
we arrive at
\begin{multline}
g_\beta^+(\tau)=
-J_{2n+1}^{-2\beta}(\tau)
\,\,g_\beta^-\circ(\mathbbm{g}_2^\ast)^{2n+1}(\tau)
\\
-\sum_{j=1}^{n}
J_{2j}^{-2\beta}(\tau)
\,\,g\circ\Strans^\ast\circ(\mathbbm{g}_2^\ast)^{2j-1}(\tau)
+\sum_{j=0}^{n}J_{2j}^{-2\beta}(\tau)\,\, 
g\circ(\mathbbm{g}_2^\ast)^{2j}(\tau),
\label{eq:iteration6.2}
\end{multline}
and
\begin{multline}
g_\beta^-(\tau)=
-J_{\ast,2n+1}^{-2\beta}(\tau)
\,\,g_\beta^+\circ(\mathbbm{g}_2^\ast)^{2n+1}(\tau)
\\
-\sum_{j=0}^{n-1}
J_{\ast,2j+1}^{-2\beta}(\tau)
\,\,g\circ(\mathbbm{g}_2^\ast)^{2j+1}(\tau)
+\sum_{j=0}^{n}J_{\ast,2j+1}^{-2\beta}(\tau)\,\, 
g\circ\Strans^\ast\circ(\mathbbm{g}_2^\ast)^{2j}(\tau),
\label{eq:iteration7.2}
\end{multline}
respectively, provided that $\tau\in\D_+$ is such that 
$\mathbbm{n}^\ast_{\mathrm{alg}}(\tau)=2n+1$.

The following lemma encodes part of the M\"obius invariance of the
hyperbolic metric which we need.

\begin{lem}
Suppose $\tau\in\D_+$ is such that the conjugate
Gauss map iterates have $(\mathbbm{g}_2^\ast)^j(\tau)\in\D_+$
for $j=0,\ldots,k-1$, where $k\in\Z_{>0}$. Then the imaginary parts 
$\im(\mathbbm{g}_2^\ast)^j(\tau)$ increase with $j$, so that
\[
\im\,\tau<\im\,(\mathbbm{g}_2^\ast)^k(\tau),
\]
and, moreover,
\[
\big|\tau\,\mathbbm{g}_2^\ast(\tau)\cdots(\mathbbm{g}_2^\ast)^{k-1}(\tau)
\big|^2\,\im\,(\mathbbm{g}_2^\ast)^k(\tau)=\im\,\tau,
\]
so that, as a consequence,
\begin{multline}
\big|\tau\,\mathbbm{g}_2^\ast(\tau)\cdots(\mathbbm{g}_2^\ast)^k(\tau)
\big|=(\im\,\tau)^{1/2}\,\frac{|(\mathbbm{g}_2^\ast)^k(\tau)|}{[\im\,
(\mathbbm{g}_2^\ast)^k(\tau)]^{1/2}}
\\
\ge
(\im\,\tau)^{1/2}\,|(\mathbbm{g}_2^\ast)^k(\tau)|^{1/2}\ge
(\im\,\tau)^{1/2}\,(\im\,(\mathbbm{g}_2^\ast)^k(\tau))^{1/2}>\im\,\tau.
\end{multline}
If $k$ is maximal in the sense of the fly-catcher algorithm, so that
$k=\mathbbm{n}^\ast_{\mathrm{alg}}(\tau)$, and hence that 
\[
|(\mathbbm{g}_2^\ast)^k(\tau)|\ge1,
\]
we obtain the better estimate 
\begin{equation}
\big|\tau\,\mathbbm{g}_2^\ast(\tau)\cdots(\mathbbm{g}_2^\ast)^k(\tau)
\big|\ge(\im\,\tau)^{1/2}.
\end{equation}
\label{lem:Gaussest1}
\end{lem}

\begin{proof}
We check that for some integer $n$,
\begin{equation}
\im\,\mathbbm{g}_2^\ast(\tau)=\im\,\Big(\frac{1}{\bar\tau}-2n\Big)=\im\,
\frac{1}{\bar\tau}=\frac{\im\,\tau}{|\tau|^2}>\im\,\tau,
\label{eq:Gaussmap0}
\end{equation}
since $\tau\in\D_+$, so that by iteration, 
\[
\im\,(\mathbbm{g}_2^\ast)^k(\tau)>\im\,(\mathbbm{g}_2^\ast)^{k-1}(\tau)
>\cdots>\im\,\tau,
\]
which settles the first claim.
Next, we observe that by the above calculation,
\begin{equation}
|\tau|^2\,\im\,\mathbbm{g}_2^\ast(\tau)
=\im\,\tau,
\label{eq:Gaussmapestimate}
\end{equation}
which is the second claim for $k=1$.
After composition with $\mathbbm{g}_2^\ast$ in 
\eqref{eq:Gaussmapestimate}, we find that
\begin{equation}
\big|\mathbbm{g}_2^\ast(\tau)|^2\,\im\,(\mathbbm{g}_2^\ast)^2(\tau)
=\im\,\mathbbm{g}_2^\ast(\tau)
=\frac{\im\,\tau}{|\tau|^2},
\label{eq:Gaussmapestimate2}
\end{equation}
where we used \eqref{eq:Gaussmapestimate} in the last step.
Consequently, it follows that
\begin{equation}
\big|\tau\,\mathbbm{g}_2^\ast(\tau)\big|^2\,\im\,
(\mathbbm{g}_2^\ast)^2(\tau)
=\im\,\tau,
\label{eq:Gaussmapestimate3}
\end{equation}
which is the second claim for $k=2$. By induction, the second claim follows
for general $k$.
For the third claim, write
$\tau_j=(\mathbbm{g}_2^\ast)^j(\tau)$ and $y_j=\im\tau_j$.
The preceding product identity gives
\[
 \left|\prod_{j=0}^{k}\tau_j\right|
 =y_0^{1/2}\frac{|\tau_k|}{y_k^{1/2}}
 \ge(y_0|\tau_k|)^{1/2}
 \ge(y_0y_k)^{1/2}>y_0.
\]
If $k$ is the stopping index, then $|\tau_k|\ge1$, giving
the stronger lower bound $y_0^{1/2}$.
\end{proof}

The theta cocycle admits a useful estimate in terms of the algorithmic height.

\begin{prop}
\label{prop:theta-cocycle-height}
Suppose $\beta\ge0$ and $\tau\in\D_+$, and put
$\tau_j=(\mathbbm{g}_2^\ast)^j(\tau)$ and $y_j=\im\tau_j$.
As long as $\tau_0,\ldots,\tau_{k-1}\in\D_+$, the theta cocycles
of the indicated parity satisfy
\[
 \big|J_k^{-2\beta}(\tau)\big|
 =\big|J_{\ast,k}^{-2\beta}(\tau)\big|
 =\prod_{j=0}^{k-1}|\tau_j|^{-\beta}
 =\left(\frac{y_k}{y_0}\right)^{\beta/2}
 \le y_0^{-\beta}.
\]
Here only the cocycle appropriate to the given parity is needed,
and the empty product for $k=0$ equals $1$.
\end{prop}

\begin{proof}
By the height identity $y_{j+1}=y_j/|\tau_j|^2$, the product
formula is exact.  Every active iterate lies in $\D_+$, hence
$y_j\ge y_0$ and $|\tau_j|\ge y_j$.  It follows that
\[
 y_{j+1}=\frac{y_j}{|\tau_j|^2}\le\frac1{y_j}
 \le\frac1{y_0}.
\]
This applies also to the final iterate.  Therefore
$(y_k/y_0)^{\beta/2}\le y_0^{-\beta}$, as claimed.
\end{proof}

\begin{cor}
Suppose $\tau\in\D_+$. Then if $\mathbbm{n}_{\mathrm{alg}}^\ast(\tau)=2n$
is even, we have the estimates
\[
|g_\beta^+(\tau)|\le (\im\,\tau)^{-\beta}\bigg(
\big|g_\beta^+\circ (\mathbbm{g}_2^\ast)^{2n}(\tau)\big|+n
\big(\|g\|_{(\im\,\tau)}+\|g\circ\Strans^\ast\|_{(\im\,\tau)}\big)\bigg)
\]
and
\[
|g_\beta^-(\tau)|\le (\im\,\tau)^{-\beta}\bigg(
\big|g_\beta^-\circ (\mathbbm{g}_2^\ast)^{2n}(\tau)\big|+n
\big(\|g\|_{(\im\,\tau)}+\|g\circ\Strans^\ast\|_{(\im\,\tau)}\big)\bigg).
\]
If, on the other hand, $\mathbbm{n}_{\mathrm{alg}}^\ast(\tau)=2n+1$ is odd,
we have instead  the estimates
\[
|g_\beta^+(\tau)|\le (\im\,\tau)^{-\beta}\bigg(
|g_\beta^-\circ (\mathbbm{g}_2^\ast)^{2n+1}(\tau)|+(n+1)
\|g\|_{(\im\,\tau)}+n\,\|g\circ\Strans^\ast\|_{(\im\,\tau)}\big)\bigg)
\]
and
\[
|g_\beta^-(\tau)|\le (\im\,\tau)^{-\beta}\bigg(
|g_\beta^+\circ (\mathbbm{g}_2^\ast)^{2n+1}(\tau)|+n
\,\|g\|_{(\im\,\tau)}+(n+1)\|g\circ\Strans^\ast\|_{(\im\,\tau)}\big)\bigg).
\]
\end{cor}


\subsection{Bounds of $g_\beta^+,g_\beta^-$ on $\calD_{2\Theta}$}
We assume that $g:\Hyp\to\C$ is holomorphic with the uniform bound
\begin{equation}
g(\tau)=\Ordo\Big(\frac{|\tau|^2+1}{\im\,\tau}\Big)^N,\qquad
\tau\in\Hyp,
\end{equation}
for a fixed $N\in\Z_{>0}$. Then the associated function 
$f=\vartheta_{00}^{-2\beta}g$ has the bound
\begin{equation}
f(\tau)=\vartheta_{00}^{-2\beta}(\tau)\,g(\tau)=
\Ordo\bigg(|\vartheta_{00}(\tau)|^{-2\beta}
\Big(\frac{|\tau|^2+1}{\im\,\tau}\Big)^N\bigg),
\qquad
\tau\in\Hyp.
\end{equation}
Next, we form the function
\[
F(\zeta):=f\circ\lambda^{-1}(\zeta),\qquad
\zeta\in\C\setminus(\R_{\le0}\cup[1,+\infty)),
\]
and would like to control its growth. 
To this end, we need to control the modulus
$|\vartheta_{00}|$ from below in the fundamental domain $\calD_{2\Theta}$.
The domain $\calD_{2\Theta}$ has four cusps, at the points $0$,
$+\imag\infty$, $1$, and $-1$. 
The function $\vartheta_{00}$ is zero-free throughout $\Hyp$, and has limit 
$\vartheta_{00}(\tau)\to1$ as $\im\,\tau\to+\infty$. Moreover, by the
functional equation
\[
(\tau/\imag)^{-1/2}\vartheta_{00}(-1/\tau)=\vartheta_{00}(\tau),
\]
we find that
\[
|\vartheta_{00}(\tau)|=(1+\ordo(1))\,|\tau|^{-1/2}\quad\text{as}\,\,\,
\frac{\im\,\tau}{|\tau|^2}\to+\infty,
\] 
so $|\vartheta_{00}(\tau)|$ remains bounded away from $0$ inside $\calD_{2\Theta}$
within some fixed neighborhood of each of the cusps at $0$ and $+\imag\infty$. 
It remains to analyze the cusps at $1$ and at $-1$. Here, we first observe that 
$\vartheta_{00}(\tau+2)=\vartheta_{00}(\tau)$ by periodicity, so the two cusps
are equivalent under translation. It therefore suffices to analyze the cusp
at $1$. We use
\[
\vartheta_{00}(\tau+1)=\sum_{n\in\Z}\e^{\imag\pi n^2(\tau+1)}
=\sum_{n\in\Z}(-1)^{n^2}\e^{\imag\pi n^2\tau}=\sum_{n\in\Z}(-1)^{n}\e^{\imag\pi n^2\tau}
=\vartheta_{01}(\tau),
\]
so we just need to analyze the possible decay of $\vartheta_{01}(\tau)$ as
$\tau\in\Hyp$ approaches $0$. By the functional equation for
$\vartheta_{01}$, we have that
\[
(\tau/\imag)^{-1/2}\vartheta_{10}(-1/\tau)=\vartheta_{01}(\tau),
\]
and an elementary estimate gives that
\[
\vartheta_{10}(\tau)=2\,\e^{\imag\pi\tau/4}+\Ordo(\e^{-\frac94\im\,\tau}),
\]
provided that, say, $\im\,\tau\ge1$. It then follows from the functional
equation that
\[
\vartheta_{01}(\tau)=(\tau/\imag)^{-1/2}\vartheta_{10}(-1/\tau)
=2(\tau/\imag)^{-1/2}\,\e^{-\imag\pi/(4\tau)}+\Ordo(\e^{-\frac94|\tau|^{-2}\im\,\tau}),
\]
provided that $\im\,\tau\ge |\tau|^2$, so that consequently,
\[
\vartheta_{00}(\tau+1)=\vartheta_{01}(\tau)=2(\tau/\imag)^{-1/2}
\,\e^{-\imag\pi/(4\tau)}+\Ordo(|\tau|^{-1/2}\e^{-\frac94|\tau|^{-2}\im\,\tau}),
\]
again if $\im\,\tau\ge|\tau|^2$.
It now follows that for $\tau\in\calD_{2\Theta}$,
\begin{equation}
|\vartheta_{00}(\tau)|=\begin{cases}
1+\ordo(1)\quad\text{as}\,\,\,\tau\to\infty,
\\
(1+\ordo(1))\,|\tau|^{-1/2}\quad\text{as}\,\,\,\tau\to0,
\\
(2+\ordo(1))\,|\tau-1|^{-1/2}\exp
\Big(-\frac{\pi}{4}\frac{\im\,\tau}{|\tau-1|^2}\Big)
\quad \text{as}\,\,\,\tau\to1,
\\
(2+\ordo(1))\,|\tau+1|^{-1/2}
\exp\Big(-\frac{\pi}{4}\frac{\im\,\tau}{|\tau+1|^2}\Big)
\quad \text{as}\,\,\,\tau\to-1,
\end{cases}
\end{equation}
so that
\begin{equation}
|\vartheta_{00}(\tau)|^{-2\beta}=\begin{cases}
1+\ordo(1)\quad\text{as}\,\,\,\tau\to\infty,
\\
(1+\ordo(1))\,|\tau|^{\beta}\quad\text{as}\,\,\,\tau\to0,
\\
(2^{-2\beta}+\ordo(1))\,|\tau-1|^{\beta}
\exp\Big(\frac{\pi\beta}{2}\frac{\im\,\tau}{|\tau-1|^2}\Big)
\quad \text{as}\,\,\,\tau\to1,
\\
(2^{-2\beta}+\ordo(1))\,|\tau+1|^{\beta}
\exp\Big(\frac{\pi\beta}{2}\frac{\im\,\tau}{|\tau+1|^2}\Big)
\quad \text{as}\,\,\,\tau\to-1.
\end{cases}
\label{eq:theta00.2}
\end{equation}
To get a general grasp of the growth rate of the function
$\vartheta_{00}$, we may use the Jacobi product formula to obtain the
identity (we use the nome notation $q=\e^{\imag\pi\tau}$)
\begin{multline}
\log\vartheta_{00}(\tau)=\sum_{m=1}^{+\infty}\log(1-q^{2m})
+2\sum_{m=1}^{+\infty}\log(1+q^{2m-1})
\\
=-\sum_{k,m=1}^{+\infty}\frac{1}{k}\,q^{2mk}+
2\sum_{k,m=1}^{+\infty}\frac{(-1)^{k-1}}{k}\,q^{(2m-1)k}
=-\sum_{k=1}^{+\infty}\frac{1}{k}\,\frac{q^{2k}}{1-q^{2k}}+
2\sum_{k=1}^{+\infty}\frac{(-1)^{k-1}}{k}\,\frac{q^k}{1-q^{2k}}
\end{multline}
for $\tau\in\Hyp$. Splitting the relevant sums according to odd and even 
indices gives
\begin{multline}
\sum_{k=1}^{+\infty}\frac{1}{k}\,\frac{q^{2k}}{1-q^{2k}}+
2\sum_{k=1}^{+\infty}\frac{(-1)^{k-1}}{k}\,\frac{q^k}{1-q^{2k}}
\\
=\sum_{k=1}^{+\infty}\frac{1}{k}\,\frac{q^{2k}(1+q^{2k})}{1-q^{4k}}+
2\sum_{l=1}^{+\infty}\frac{1}{2l-1}\,\frac{q^{2l-1}}{1-q^{4l-2}}
-2\sum_{l=1}^{+\infty}\frac{1}{2l}\,\frac{q^{2l}}{1-q^{4l}}
\\
=\sum_{k=1}^{+\infty}\frac{1}{k}\,\frac{q^{4k}}{1-q^{4k}}+
2\sum_{l=1}^{+\infty}\frac{1}{2l-1}\,\frac{q^{2l-1}}
{1-q^{4l-2}},
\end{multline}
so that
\begin{multline}
\log\vartheta_{00}(\tau)
=-2\sum_{k=1}^{+\infty}\frac{1}{k}\,\frac{q^{2k}}{1-q^{2k}}
+\sum_{k=1}^{+\infty}\frac{1}{k}\,\frac{q^{4k}}{1-q^{4k}}+
2\sum_{l=1}^{+\infty}\frac{1}{2l-1}\,\frac{q^{2l-1}}{1-q^{4l-2}}
\\
=-2\sum_{l=1}^{+\infty}\frac{1}{2l}\,\frac{q^{4l}}{1-q^{4l}}
-2\sum_{l=1}^{+\infty}\frac{1}{2l-1}\,\frac{q^{4l-2}}{1-q^{4l-2}}
+\sum_{k=1}^{+\infty}\frac{1}{k}\,\frac{q^{4k}}{1-q^{4k}}+
2\sum_{l=1}^{+\infty}\frac{1}{2l-1}\,\frac{q^{2l-1}}{1-q^{4l-2}}
\\
=
-2\sum_{l=1}^{+\infty}\frac{1}{2l-1}\,\frac{q^{4l-2}}{1-q^{4l-2}}
+2\sum_{l=1}^{+\infty}\frac{1}{2l-1}\,\frac{q^{2l-1}}{1-q^{4l-2}}
\\
=2\sum_{l=1}^{+\infty}\frac{1}{2l-1}\,\frac{q^{2l-1}(1-q^{2l-1})}
{1-q^{4l-2}}=2\sum_{l=1}^{+\infty}\frac{1}{2l-1}\,\frac{q^{2l-1}}
{1+q^{2l-1}}.
\label{eq:logtheta}
\end{multline}
It now follows that 
\begin{equation}
\log\vartheta_{00}(\tau+1)=\log\vartheta_{01}(\tau)=
-2\sum_{l=1}^{+\infty}\frac{1}{2l-1}\,\frac{q^{2l-1}}
{1-q^{2l-1}}.
\label{eq:logtheta+1}
\end{equation}

\begin{prop}
We have the estimates from above and below:
\[
\vartheta_{01}(\imag\,y)=|\vartheta_{00}(1+\imag\,y)|\le
|\vartheta_{00}(t+\imag\,y)|\le|\vartheta_{00}(\imag\,y)|=\vartheta_{00}
(\imag\,y),
\qquad t\in\R,\,\,y\in\R_{>0}.
\]
\label{prop:theta-estbelow}
\end{prop}

\begin{cor}
We have the estimates from above and below:
\[
\vartheta_{01}(\imag\,y)\le
|\vartheta_{01}(t+\imag\,y)|\le|\vartheta_{01}(1+\imag\,y)|=\vartheta_{00}
(\imag\,y),
\qquad t\in\R,\,\,y\in\R_{>0}.
\]
\label{cor:theta-estbelow}
\end{cor}

\begin{lem}
We have the estimates from above and below:
\[
-\frac{|w|}{1-|w|}\le\re\,\frac{w}{1+w}\le\frac{|w|}{1+|w|},\qquad
w\in\D.
\]
\end{lem}

\begin{proof}
The estimate is elementary and the details are left to the reader as an 
exercise.
\end{proof}

\begin{proof}[Proof of Proposition \ref{prop:theta-estbelow}]
According to the formula \eqref{eq:logtheta}, we have
\begin{equation}
\log|\vartheta_{00}(\tau)|=
2\sum_{l=1}^{+\infty}\frac{1}{2l-1}\,\re\,\frac{q^{2l-1}}
{1+q^{2l-1}},
\label{eq:logtheta2}
\end{equation}
so that in view of the lemma,
\begin{multline}
\log|\vartheta_{00}(\tau)|=
2\sum_{l=1}^{+\infty}\frac{1}{2l-1}\,\re\,\frac{q^{2l-1}}
{1+q^{2l-1}}
\\
\le2\sum_{l=1}^{+\infty}\frac{1}{2l-1}\,\frac{|q|^{2l-1}}
{1+|q|^{2l-1}}=\log|\vartheta_{00}(\imag\,\im\,\tau)|,
\label{eq:logtheta3}
\end{multline}
which gives the estimate from above. On the other hand, by
the estimate from below of the lemma,
\begin{multline}
\log|\vartheta_{00}(\tau)|=
2\sum_{l=1}^{+\infty}\frac{1}{2l-1}\,\re\,\frac{q^{2l-1}}
{1+q^{2l-1}}
\\
\ge-2\sum_{l=1}^{+\infty}\frac{1}{2l-1}\,\frac{|q|^{2l-1}}
{1-|q|^{2l-1}}=\log|\vartheta_{00}(1+\imag\,\im\,\tau)|,
\label{eq:logtheta4}
\end{multline}
if we compare with the formula
\eqref{eq:logtheta+1}. This completes the proof.
\end{proof}

If we take into account the product representation of $\vartheta_{10}(\tau)$,
we find that
\begin{multline}
\log\vartheta_{10}(\tau)=\log 2+\frac{\imag\,\pi\tau}{4}+\sum_{m=1}^{+\infty}
\log(1-q^{2m})+2\log(1+q^{2m})\\
=\log 2+\frac{\imag\,\pi\tau}{4}-\sum_{k,m=1}^{+\infty}\frac{1}{k}\,q^{2mk}
+2\sum_{k,m=1}^{+\infty}\frac{(-1)^{k-1}}{k}\,q^{2mk}
\\
=\log 2+\frac{\imag\,\pi\tau}{4}
-\sum_{k=1}^{+\infty}\frac{1}{k}\,\frac{q^{2k}}{1-q^{2k}}
+2\sum_{k=1}^{+\infty}\frac{(-1)^{k-1}}{k}\,\frac{q^{2k}}{1-q^{2k}}
\\
=\log 2+\frac{\imag\,\pi\tau}{4}
-3\sum_{l=1}^{+\infty}\frac{1}{2l}\,\frac{q^{4l}}{1-q^{4l}}
+\sum_{l=1}^{+\infty}\frac{1}{2l-1}\,\frac{q^{4l-2}}{1-q^{4l-2}}.
\end{multline}

\subsubsection*{Corrected cusp growth and the first-cell estimate}
By the modular asymptotics at the odd cusps, with
$Y=\im\tau/|\tau-1|^2$ near $1$ (and analogously near $-1$),
\[
 |\lambda(\tau)|\asymp \exp(\pi Y),\qquad
 |\vartheta_{00}(\tau)|\asymp
 |\tau-1|^{-1/2}\exp(-\pi Y/4).
\]
In the cusp of $\calD_\Theta$, one has
$|\tau-1|\asymp \im\tau\asymp Y^{-1}$.  If
$|g(\tau)|\le C((1+|\tau|^2)/\im\tau)^N$ and
$f=\vartheta_{00}^{-2\beta}g$, then the corresponding
lambda-coordinate boundary data have the weight
\begin{equation}
 |F(\zeta)|\le C|\zeta|^{\beta/2}
 (\log|\zeta|)^{N-\beta},\qquad |\zeta|\gg1,
 \label{eq:corrected-F-odd-cusp}
\end{equation}
provided the bound is taken in the appropriate uniform odd-cusp
sector. The exponential exponent here is $\beta/2$, and possible
Laurent resonance is at $\beta/2\in\Z_{\ge0}$.

The distinction between an estimate for $F$ and one for the two
analytic pieces is essential.  We record exactly what the subsequent
fly-catcher argument needs.

\begin{prop}
\label{prop:power-first-cell-input}
Suppose $\beta\ge0$ and the chosen generalized Poisson extension has components
$h_\infty^+$ and $h_\infty^-$ and that, on the fundamental cell
$\calD_\Theta$, the theta-weighted pieces
\[
 g_\beta^+=\vartheta_{00}^{2\beta}h_\infty^+,
 \qquad
 g_\beta^-=\bar\vartheta_{00}^{2\beta}h_\infty^-
\]
satisfy, for some $A\ge0$,
\begin{equation}
 |g_\beta^+(\tau)|+|g_\beta^-(\tau)|
 \le C\bigl(1+(\im\tau)^{-A}\bigr).
 \label{eq:corrected-first-cell}
\end{equation}
Then the weighted fly-catcher identities imply, for $0<y\le1$,
\begin{equation}
 |g_\beta^+(x+\imag y)|+|g_\beta^-(x+\imag y)|
 \le C'\bigl(1+y^{-B}\bigr),\qquad
 B=\beta+\max\{A,N+1\},
 \label{eq:corrected-global-power}
\end{equation}
where the estimate is understood for the $2$-periodic components.
In particular their Fourier coefficients grow at most polynomially,
with exponent $B$.
\end{prop}

\begin{proof}
Translate the initial point into the standard strip, then apply the
fly-catcher until it reaches $\overline{\calD_\Theta}$ at step $m$.
The even and odd identities \eqref{eq:iteration4.2},
\eqref{eq:iteration6.2}, and \eqref{eq:iteration7.2}, together with
the companion even formula, interchange the terminal components in
the odd case but have the same absolute-value estimate.
The exact height identity of Proposition~\ref{prop:theta-cocycle-height}
bounds every cocycle by $y^{-\beta}$, and the original growth
hypothesis bounds
every forcing term along an active orbit by $C y^{-N}$.
The pointwise stopping-time estimate gives $m\le C y^{-1}$.
Finally, the terminal height is at least $y$, so
\eqref{eq:corrected-first-cell} bounds the terminal component by
$C(1+y^{-A})$. The result follows by summing the at most $m+1$
forcing terms. The terminal-index correction in the odd case is
$2n+1$ for both components.
\end{proof}

It is useful to distinguish the desired first-cell estimate from what the
Cauchy theorem supplies.

\begin{rem}
\label{rem:power-cauchy-gap}
Equation \eqref{eq:corrected-F-odd-cusp} does not by itself prove
\eqref{eq:corrected-first-cell}. The general splitting theorem
\ref{thm:growthcontrol} supplies a deliberately nonsharp polynomial
logarithmic bound for nonnegative logarithmic powers. To deduce the
sharper candidate $A=N$ when $\beta/2$ is nonintegral, we still need
an estimate for the individual Cauchy components preserving the
signed logarithmic power $N-\beta$, uniformly on the requisite
singly slit domains. The adjacent-cell logarithmic-coordinate
argument below is designed to remove the transverse loss once its
preliminary two-sided estimate has been verified. At integral
$\beta/2$, the cutoff Laurent moment may require an additional
logarithmic factor. Consequently, neither $A=N$ nor a particular
improved coefficient exponent is asserted unconditionally here.
\end{rem}

\subsection{Polynomial coefficient bounds for positive skew powers}
\label{subsec:power-positive}

The generalized Cauchy construction allows us to treat all positive
power-skewing parameters.  We separate the resonant parameters
$\beta=2,4,6,\ldots$ from the nonresonant ones.  The difference is
visible in the cutoff Laurent moments, although it does not affect
polynomial coefficient growth.  We use the nonsharp Dirichlet splitting
of Theorem~\ref{thm:growthcontrol}, allowing one extra logarithm.

The required uniform first-cell estimate holds for all positive skew powers.

\begin{lem}
\label{lem:power-positive-first-cell}
Let $\beta>0$ and suppose that $g\in\operatorname{Hol}(\Hyp)$ obeys
\[
 |g(\tau)|\le C\mathrm{M}(\tau)^K,
 \qquad \mathrm{M}(\tau)=\frac{\max\{1,|\tau|^2\}}{\im\tau},
\]
where $K$ is an integer with $K\ge\max\{2,\beta\}$.
For the generalized Poisson extension of
$f=\vartheta_{00}^{-2\beta}g$ chosen by the cutoff Cauchy splitting,
let $h_+$ and $h_-$ denote its holomorphic and conjugate-holomorphic
components, with the additive constants normalized as below.
Then, on the theta fundamental cell,
\begin{equation}\label{eq:power-positive-first-cell}
 |\vartheta_{00}(\tau)|^{2\beta}
 (|h_+(\tau)|+|h_-(\tau)|)
 \le C_\beta\left(1+(\im\tau)^{-(K+1)}\right),
 \qquad \tau\in\calD_\Theta.
\end{equation}
\end{lem}

\begin{proof}
Write $\theta=\vartheta_{00}$ and put
$F=(\theta^{-2\beta}g)\circ\lambda^{-1}$.
We use the vertical integration line
$L=\{z:\re z=\tfrac12\}$.  The inverse lambda function is
holomorphic on
\[
 \Omega=\C\setminus\bigl(({-\infty},0]\cup[1,+\infty)\bigr).
\]
Fix $0<\delta<\tfrac12$.  For $|z|$ large with
$|\re z-\tfrac12|<\delta$, the inverse lambda cusp formulas
(cf.\ \cite[Subsection~7.2]{BHM}) give, with
$\epsilon\in\{-1,1\}$ chosen according to the end of the strip,
\[
 \sigma=-\frac1{\lambda^{-1}(z)-\epsilon},\qquad
 |\re\sigma|\le C_\delta,\qquad
 \im\sigma=\pi^{-1}\log|z|+\Ordo(1).
\]
The theta transformation formula and the original growth assumption
therefore give, uniformly on both ends of this strip,
\[
 |\theta(\lambda^{-1}(z))|
 \asymp |z|^{-1/4}(\log|z|)^{1/2},
 \qquad \mathrm{M}(\lambda^{-1}(z))\asymp\log|z|.
\]
In particular, with
$\alpha=\beta/2>0$ and $\gamma=K-\beta\ge0$,
\begin{equation}\label{eq:power-positive-F}
 |F(z)|\le C'(1+|z|)^\alpha
[\log(2+|z|)]^\gamma,
 \qquad |\re z-\tfrac12|<\delta.
\end{equation}
The estimate on bounded portions of the strip follows from
holomorphy.

Apply Theorem~\ref{thm:growthcontrol} after rotating and translating
its integration line.  Its cutoff Laurent construction, with
$m=\lfloor\alpha\rfloor$, yields holomorphic branches $C_\ell$
and $C_r$ in the left and right half-planes such that
\[
 C_\ell(t)-C_r(t)=F(t),\qquad t\in L,
\]
and
\begin{equation}\label{eq:power-positive-Cauchy}
 |C_\ell(z)|,\ |C_r(z)|
 \le C''(1+|z|)^\alpha
 [\log(2+|z|)]^{\gamma+1}
\end{equation}
for $z$ in their respective half-planes.  These estimates are
uniform up to the integration line.  Since $F$ is holomorphic in a
fixed neighborhood of $L$, the branches continue across compact
subarcs of $L$ as required for their boundary values.

On $\calD_\Theta$ define
\[
 h_0(\tau)=C_\ell(\lambda(\tau))
            -C_r(1-\overline{\lambda(\tau)}).
\]
The jump identity shows that $h_0=f$ on the upper unit semicircle.
The $2$-periodicity of $\lambda$ and the half-plane domains of the
Cauchy branches give the compatible side values and normal derivatives
required in the harmonic extension algorithm of
\cite[Subsection~8.2]{BHM}.  The function is bounded at
$\im\tau\to\infty$, since the arguments tend to $0$ and $1$.
The fly-catcher yields a globally $2$-periodic harmonic extension
$h=h_++h_-$ with Schwarz transform $f$.  On $\calD_\Theta$,
its two components are the displayed Cauchy pullbacks, up to
opposite constants.  Choose those constants so that the
conjugate-holomorphic component has zero Fourier constant at
$\im\tau=\infty$.

Near either odd cusp within $\calD_\Theta$, put
$Y=\im[-1/(\tau-\epsilon)]$.  In this cell,
$Y\asymp(\im\tau)^{-1}$, while
\[
 |\lambda(\tau)|\asymp e^{\pi Y},\qquad
 |\theta(\tau)|^{2\beta}\asymp
 |\lambda(\tau)|^{-\beta/2}
 (\log|\lambda(\tau)|)^\beta.
\]
The arguments of both Cauchy components have modulus comparable
to $|\lambda(\tau)|$.  Multiplying \eqref{eq:power-positive-Cauchy}
by $|\theta|^{2\beta}$ cancels the algebraic powers and yields
\[
 |\theta(\tau)|^{2\beta}(|h_+(\tau)|+|h_-(\tau)|)
 \le C(1+Y^{\beta+\gamma+1})=C(1+Y^{K+1}).
\]
Constant adjustments cause no additional growth because
$\theta^{2\beta}$ is bounded on $\calD_\Theta$.
At $\im\tau\to\infty$ the components remain bounded, and the
remaining compact part of the cell causes no difficulty.
This proves \eqref{eq:power-positive-first-cell}.
\end{proof}

We first obtain polynomial-coefficient representations for nonresonant
positive skew powers.

\begin{thm}
\label{thm:power-beta-small}
Suppose $\beta>0$ and $\beta/2\notin\Z_{>0}$.
Let $g\in\operatorname{Hol}(\Hyp)$ have polynomial growth in
$\mathrm{M}$.  For any integer $K\ge\max\{2,\beta\}$ such that
$|g(\tau)|\le C\mathrm{M}(\tau)^K$, there are coefficients
$a_0,a_n,b_n$ such that
\begin{equation}\label{eq:power-positive-expansion}
 g(\tau)=a_0+\sum_{n=1}^\infty\left[
 a_n\e^{\imag\pi n\tau}
 +b_n(\tau/\imag)^{-\beta}\e^{-\imag\pi n/\tau}
 \right],\qquad \tau\in\Hyp,
\end{equation}
with locally uniform convergence and
\[
 |a_n|+|b_n|=\Ordo((1+n)^{K+\beta+2}).
\]
The exponent is not intended to be optimal.
\end{thm}

\begin{proof}
First subtract the constant $g(\imag)$.  The remaining function
$g_0=g-g(\imag)$ has the same growth order and satisfies
$g_0(\imag)=0$, as assumed in the derivation of the weighted
fly-catcher identities.  Apply Lemma~\ref{lem:power-positive-first-cell}
to $g_0$, then Proposition~\ref{prop:power-first-cell-input}
with $A=K+1$.  The resulting periodic holomorphic and
conjugate-holomorphic components obey
\[
 |g_\beta^+(x+\imag y)|+|g_\beta^-(x+\imag y)|
 \le C(1+y^{-K-\beta-2}),\qquad0<y\le1.
\]
Their Fourier coefficient formulas at height $y=(1+n)^{-1}$
give the asserted polynomial bound.  The normalization chosen in
the first-cell construction removes the reciprocal zeroth
Fourier coefficient.  The Schwarz transform gives the desired
identity for $g_0$.  Finally, add $g(\imag)$ to the allowed
constant coefficient $a_0$, obtaining \eqref{eq:power-positive-expansion}
for the original function $g$.
\end{proof}

At resonant positive skew powers, a corresponding representation remains
available.

\begin{thm}
\label{thm:power-beta-resonant}
Let $\beta=2m$ with $m\in\Z_{>0}$, and suppose
$g\in\operatorname{Hol}(\Hyp)$ has polynomial growth in $\mathrm{M}$.
Choose any integer $K\ge\max\{2,\beta\}$ for which
$|g(\tau)|\le C\mathrm{M}(\tau)^K$.
Then $g$ has a power-skewed expansion of the form
\eqref{eq:power-positive-expansion}, with locally uniform convergence
and
\[
 |a_n|+|b_n|=\Ordo((1+n)^{K+\beta+2}).
\]
No uniqueness normalization beyond the reciprocal constant-term
convention is imposed during the construction.
\end{thm}

\begin{proof}
As in the nonresonant case, first replace $g$ by $g-g(\imag)$
to match the normalization used in the weighted recurrence.
Apply the same first-cell lemma and fly-catcher proposition.
The distinctive feature is that the cutoff Laurent kernel now
subtracts through degree $m=\alpha$.  The top-degree moment is
borderline, with the estimate
\[
 |z|^m\int_2^{|z|}\frac{(\log t)^\gamma}{t}\,\mathrm dt
 =\Ordo\bigl(|z|^m(\log|z|)^{\gamma+1}\bigr),
 \qquad\gamma=K-\beta\ge0.
\]
Multiplication by $\vartheta_{00}^{2\beta}$ cancels the factor
$|z|^m$, leaving at most $(\log|z|)^{K+1}$ near the odd
cusps.  The global propagation and coefficient estimate are then
identical to those in the nonresonant theorem.  Add the original
value $g(\imag)$ to the constant Fourier coefficient at the end.
\end{proof}

The exceptional values of the skew power affect the sharper estimates but
not polynomial coefficient growth.

\begin{rem}
The nonresonant and resonant theorems use the same nonsharp
coefficient estimate.  For nonintegral $\beta/2$, sharper Cauchy
estimates may remove a logarithm.  At $\beta=2m$, a borderline
Laurent moment naturally creates one.  Both losses are harmless for
polynomial coefficient growth.  The exceptional polynomial
nonuniqueness at $\beta\ge2$ is a separate issue and may be
normalized after the fly-catcher construction, as discussed below.
\end{rem}

The reciprocal constant may be normalized after the fly-catcher construction.

\begin{rem}
\label{rem:normalize-power-reciprocal}
The choice of normalization should be guided by the convenience of
constructing the harmonic extension and applying the fly-catcher.
We therefore retain during the construction the usual convention:
the first Fourier component has a constant term and the reciprocal
component starts at index $1$.  Any further normalization can be
imposed \emph{afterwards}, by using the exceptional polynomial family.

For example, if $\beta\ge2$ and $k=\lfloor\beta/2\rfloor$,
one possible choice is
\[
 b_1=b_2=\cdots=b_k=0.
\]
Indeed, with $q=\e^{\imag\pi\tau}$ and $P(0)=0$, $\deg P\le k$,
the reciprocal component of a weighted exceptional polynomial is
\[
 B_P(\tau)=\vartheta_{00}(\tau)^{2\beta}
       \big[P(1)-P(1-\lambda(\tau))\big].
\]
Because $\lambda(\tau)=16q+\Ordo(q^2)$ and
$\vartheta_{00}(\tau)^{2\beta}=1+\Ordo(q)$,
the coefficient of $q^j$ in $B_P$ depends triangularly on
$P'(1),\ldots,P^{(j)}(1)$, with nonzero diagonal coefficient
$(-1)^{j+1}16^j/j!$.  Thus $b_1,\ldots,b_k$ form a system of
coordinates on this $k$-dimensional exceptional family.
For $\beta\ge2k$, the corresponding weighted exceptional components
have polynomially bounded Fourier coefficients, as can be checked
using $\lambda=\vartheta_{10}^4/\vartheta_{00}^4$ and
$1-\lambda=\vartheta_{01}^4/\vartheta_{00}^4$.

This particular selection of coefficients is \emph{not canonical}.
One may instead impose any $k$ linear normalization conditions whose
restriction to the exceptional family is nonsingular.  The choice
may depend on the desired symmetry or on the convenience of the
Fourier representation.  In particular, there is no reason to build
such a choice into the fly-catcher itself.  These normalizations
remove the displayed exceptional family.
Theorem~\ref{thm:power-skewed-kernel} shows that they remove
all possible ambiguities within the polynomial-growth class.
\end{rem}

\subsection{Uniform lambda-coordinate cusp estimates and branch
conventions}
\label{subsec:negative-cusp-branches}

We make explicit two ingredients used in the negative-power range
argument: the uniform estimates at the ends of the lambda integration
line and the choice of holomorphic powers in the theta transformation.

\begin{lem}
\label{lem:negative-canonical-branches}
Let $\theta=\vartheta_{00}$. There is a unique holomorphic
logarithm $\ell_\theta$ on $\Hyp$ such that
$\exp\ell_\theta=\theta$ and $\ell_\theta(\imag y)$ is real
for $y>0$. It satisfies
\begin{equation}\label{eq:negative-logtheta-laws}
 \begin{split}
 \ell_\theta(\tau+2)&=\ell_\theta(\tau),\\
 \ell_\theta(-\bar\tau)&=\overline{\ell_\theta(\tau)},\\
 \ell_\theta(-1/\tau)&=\ell_\theta(\tau)
           +\tfrac12\operatorname{Log}(\tau/\imag),\\
 \ell_\theta(1/\bar\tau)&=\overline{\ell_\theta(\tau)}
           +\tfrac12\operatorname{Log}(\imag\bar\tau).
 \end{split}
\end{equation}
Here $\operatorname{Log}$ is the principal logarithm on the right half-plane.
For real $s$ we use
$\theta^{4s}=\exp(4s\ell_\theta)$ and
$(\tau/\imag)^{2s}=\exp(2s\operatorname{Log}(\tau/\imag))$.
In particular, the following identities have no undetermined
phase factors:
\begin{equation}\label{eq:negative-power-branch-laws}
 \begin{split}
 \theta(-1/\tau)^{4s}
   &=(\tau/\imag)^{2s}\theta(\tau)^{4s},\\
 \theta(1/\bar\tau)^{4s}
   &=(\imag\bar\tau)^{2s}
 \overline{\theta(\tau)^{4s}},\\
 \overline{\theta(1/\bar\tau)^{4s}}
&=(\tau/\imag)^{2s}\theta(\tau)^{4s}.
 \end{split}
\end{equation}
\end{lem}

\begin{proof}
The theta function is zero-free on the simply connected half-plane
and is strictly positive on the positive imaginary axis. This gives
the normalized logarithm. Its $2$-periodicity follows from
$\theta(\tau+2)=\theta(\tau)$ and comparison at large imaginary
part, where $\ell_\theta(\tau)\to0$. Reflection in the imaginary
axis yields the second identity in \eqref{eq:negative-logtheta-laws}.
The theta inversion formula is
$\theta(-1/\tau)=(\tau/\imag)^{1/2}\theta(\tau)$,
with the square root in the right half-plane. The difference of the
two logarithms is constant in $2\pi\imag\Z$, and it vanishes at
$\tau=\imag$. This proves the third identity. Applying it to
$-\bar\tau$ and using reflection gives the fourth identity.
Exponentiation proves \eqref{eq:negative-power-branch-laws},
including when $s$ is not an integer.
\end{proof}

We next establish uniform estimates at the two odd cusps.

\begin{lem}
\label{lem:negative-uniform-cusps}
Let
\[
 \Omega=\C\setminus\bigl(({-\infty},0]\cup[1,+\infty)\bigr),
 \qquad L=\{z:\re z=\tfrac12\}.
\]
Fix $0<\delta<\tfrac12$. For $z\in\Omega$ satisfying
$|\re z-\tfrac12|<\delta$ and $|z|$ sufficiently large, put
$\tau=\lambda^{-1}(z)\in\calD_{2\Theta}$. At either end of
this strip, there are $\epsilon\in\{-1,1\}$ and
$\omega\in\Hyp$ such that $\tau=\epsilon-1/\omega$ and
\begin{equation}\label{eq:negative-inverse-cusp}
 \omega=\frac{\imag}{\pi}\left(\operatorname{Log}(8-16z)
                     +\Ordo(|z|^{-1})\right),
 \quad |\re\omega|\le C_\delta,
 \quad \im\omega=\pi^{-1}\log|z|+\Ordo(1).
\end{equation}
The error term is uniform in the indicated strip. With
$\theta=\vartheta_{00}$, we have uniformly there
\begin{equation}\label{eq:negative-uniform-cusp-moduli}
 \begin{split}
 |\theta(\tau)|&\asymp
             |z|^{-1/4}(\log|z|)^{1/2},\\
 \im\tau&\asymp(\log|z|)^{-1},\\
 \mathrm{M}(\tau)&\asymp\log|z|,\\
 |\theta(\tau)|^{4s}&\asymp
             |z|^{-s}(\log|z|)^{2s}\qquad (s>0).
 \end{split}
\end{equation}
In particular, if $g\in\operatorname{Hol}(\Hyp)$ satisfies
$|g(\tau)|\le C\mathrm{M}(\tau)^K$, then
\begin{equation}\label{eq:negative-uniform-line-data}
 \left|\bigl(\theta^{4s}g\bigr)(\lambda^{-1}(z))\right|
 \le C_{s,K,\delta}(1+|z|)^{-s}
                  \log^{K+2s}(2+|z|)
 \quad (|\re z-\tfrac12|<\delta).
\end{equation}
For $\tau$ approaching either odd cusp inside $\calD_\Theta$,
with $y=\im\tau$ and $z=\lambda(\tau)$, the same estimates give
\begin{equation}\label{eq:negative-uniform-first-cell-cusps}
 \im\left(-\frac1{\tau-\epsilon}\right)\asymp y^{-1},
 \qquad
 |\theta(\tau)|^{-4s}\asymp
              |z|^s(\log|z|)^{-2s}.
\end{equation}
\end{lem}

\begin{proof}
We derive the inverse-cusp estimate directly from the Fourier
expansion of the modular lambda function.  In terms of the nome
$q=\e^{\imag\pi\omega}$, we have
\[
 \lambda(\omega)=16q-128q^2+\Ordo(q^3),
 \qquad q\to0.
\]
The derivative at $q=0$ is nonzero, so the inverse is holomorphic
near the origin.  With $u=(1-z)^{-1}$, its Taylor expansion is
\[
 q=q(u)=\frac{u}{16}+\frac{u^2}{32}+\Ordo(u^3),
 \qquad
 q(u)^{-1}=\frac{16}{u}-8+\Ordo(u)
              =8-16z+\Ordo(|z|^{-1}).
\]
All the remainders are uniform for $|u|$ sufficiently small, in
particular at both unbounded ends of the fixed strip in the
statement.  Since $8-16z$ approaches the positive or negative
imaginary direction at these two ends, we may take the principal
logarithm and obtain
\[
 \omega=\frac{\imag}{\pi}\operatorname{Log}(q(u)^{-1})
 =\frac{\imag}{\pi}\bigl(
   \operatorname{Log}(8-16z)+\Ordo(|z|^{-2})\bigr).
\]
The real part of $\omega$ tends uniformly to $\tfrac12$ at the
upper end and to $-\tfrac12$ at the lower end.  By the modular
lambda transformations
\[
 \lambda(\epsilon-1/\omega)
       =1-\lambda(\omega)^{-1}=z,
 \qquad \epsilon\in\{-1,1\},
\]
with the plus sign at the upper end and the minus sign at the
lower end.  This is the inverse branch on the doubled theta cell
of \cite[Subsection~7.2]{BHM}.  We conclude that $|\re\omega|$
is uniformly bounded and
\[
 \im\omega=\pi^{-1}\log|z|+\Ordo(1),
 \qquad |\omega|\asymp\im\omega\asymp\log|z|.
\]
Since $\tau=\epsilon-1/\omega$, it follows that
\[
 \im\tau=\frac{\im\omega}{|\omega|^2}
                  \asymp(\log|z|)^{-1}.
\]

The modular transformations and the Fourier expansions at
$\imag\infty$ yield, for either $\epsilon=1$ or $-1$,
\begin{equation}\label{eq:negative-cusp-q-transform}
 \begin{split}
 \lambda(\epsilon-1/\omega)
  &=1-\lambda(\omega)^{-1}
    =-\frac1{16}\e^{-\imag\pi\omega}
               \bigl(1+\Ordo(\e^{-\pi\im\omega})\bigr),\\
 \theta(\epsilon-1/\omega)
  &=(\omega/\imag)^{1/2}\vartheta_{10}(\omega)
    =2(\omega/\imag)^{1/2}\e^{\imag\pi\omega/4}
               \bigl(1+\Ordo(\e^{-2\pi\im\omega})\bigr).
 \end{split}
\end{equation}
These estimates are uniform as $\im\omega\to\infty$ because
the underlying $q$-series converge uniformly in $\re\omega$.
Taking moduli and using $|z|\asymp\e^{\pi\im\omega}$ proves the
first and fourth assertions of \eqref{eq:negative-uniform-cusp-moduli}.
Since $\tau$ approaches $\epsilon$ and
$\mathrm{M}(\tau)=\max\{1,|\tau|^2\}/\im\tau$, the other
assertions follow.

For the first-cell statement, the geometry $|\re\tau|\le1$ and
$|\tau|\ge1$ implies
$|\re(\tau-\epsilon)|\le C y^2$ when $\tau$ is near
$\epsilon$. Consequently
$|\tau-\epsilon|\asymp y$ and
$\im[-1/(\tau-\epsilon)]\asymp y^{-1}$. The transformation
formulas above give \eqref{eq:negative-uniform-first-cell-cusps}.
The estimate \eqref{eq:negative-uniform-line-data} follows from
\eqref{eq:negative-uniform-cusp-moduli}, with bounded $z$ handled
by holomorphy of the fixed inverse branch.
\end{proof}

The scope of the uniform cusp estimate is worth recording.

\begin{rem}
The first estimate is on a fixed strip about the entire line $L$,
not merely on $L$ itself. It is therefore sufficient for the
strip-holomorphic Cauchy estimates used below. The formulas also
fix the fractional powers entering the period functional and the
weighted reflection equations. Their modulus estimates are independent
of the choice of orientation of the integration contour.
\end{rem}

\subsection{The first negative-power range theorem}
\label{subsec:power-negative-first}

We now take $\beta=-2s$, where $0<s<1$.  In contrast with
positive powers, the lambda-coordinate boundary data decay at the
ends of the integration line.  The ordinary Cauchy transform
therefore suffices.  A single normalization condition is needed
because the reciprocal Fourier series has no constant term.

Let $\mathcal C$ be the upper unit semicircle oriented from $-1$
to $1$, and define
\begin{equation}\label{eq:neg-period}
 \mathcal P_s(g):=\int_{\mathcal C}
     g(\tau)\vartheta_{00}(\tau)^{4s+4}
     \lambda(\tau)\,\mathrm d\tau.
\end{equation}
The powers of $\vartheta_{00}$ are taken with the canonical branch
of Lemma~\ref{lem:negative-canonical-branches}.

We first establish a Cauchy splitting for data of decaying power type.

\begin{lem}\label{lem:negative-Cauchy}
Let $0<s<1$ and $Q\ge0$.  Suppose $F$ is holomorphic in a
fixed open strip containing the real axis, and
\[
 |F(w)|\le C(1+|w|)^{-s}
          \log^Q(2+|w|)
\]
uniformly in that strip.  The Cauchy integral
\[
 C(w)=\frac1{2\pi\imag}\int_{\R}
              \frac{F(t)}{t-w}\,\mathrm dt,
 \qquad \im w\ne0,
\]
is absolutely convergent.  Its upper and lower branches obey
\begin{equation}\label{eq:negative-Cauchy-decay}
 |C^+(w)|+|C^-(\bar w)|
 \le C'(1+|w|)^{-s}\log^{Q+1}(2+|w|),
 \qquad\im w>0.
\end{equation}
They extend holomorphically across compact subintervals of the
integration line, with jump $C^+(t)-C^-(t)=F(t)$.
The same assertion holds for a vertical integration line after
rotation and translation.
\end{lem}

\begin{proof}
This is the case $m=1$, $\rho=0$ of
Lemma~\ref{lem:negative-general-Cauchy} below, after taking
$L=\R$. The Plemelj jump relation and the holomorphic continuation
across compact subintervals follow because $F$ extends
holomorphically to a fixed strip around $\R$. Rotation and
translation give the vertical-line formulation.
\end{proof}

The first period is precisely the obstruction associated with the missing
reciprocal constant.

\begin{lem}
\label{lem:negative-period-Cauchy}
Let $0<s<1$, let $g\in\operatorname{Hol}(\Hyp)$ satisfy
$|g(\tau)|\le C\mathrm{M}(\tau)^K$ for some $K\ge2$, and put
\[
 F(z)=\bigl(\vartheta_{00}^{4s}g\bigr)
                         (\lambda^{-1}(z)),
 \qquad L=\{z:\re z=\tfrac12\}.
\]
Write
\[
 C(z)=\frac{1}{2\pi\imag}\int_L\frac{F(t)}{t-z}\,\mathrm dt
\]
with $L$ oriented upwards, and denote by $C_\ell$ and $C_r$
its left and right branches.  Then
\begin{equation}\label{eq:negative-period-identity}
 \mathcal P_s(g)=-2C_r(1).
\end{equation}
Moreover, $\mathcal P_s$ vanishes on each permitted mode
$\e^{\imag\pi n\tau}$, $n\ge0$, and
$(\tau/\imag)^{2s}\e^{-\imag\pi n/\tau}$, $n\ge1$.
It does not vanish on the reciprocal constant mode
$(\tau/\imag)^{2s}$, for which $\mathcal P_s=2$.
\end{lem}

\begin{proof}
Lemma~\ref{lem:negative-uniform-cusps} and the $\mathrm{M}$-growth
assumption imply, uniformly in a fixed vertical strip about $L$,
\begin{equation}\label{eq:negative-line-bound}
 |F(z)|\le C'(1+|z|)^{-s}
        \log^{K+2s}(2+|z|).
\end{equation}
Thus the Cauchy integral converges.  The identity
$\lambda'(\tau)=\pi\imag\vartheta_{00}(\tau)^4
\lambda(\tau)(1-\lambda(\tau))$ and the chosen orientation
of $\mathcal C$ give
\[
 \mathcal P_s(g)=\frac1{\pi\imag}\int_L
                      \frac{F(t)}{1-t}\,\mathrm dt
 =-2C_r(1).
\]

For the mode $\e^{\imag\pi n\tau}$, $n\ge0$, its weighted
lambda-coordinate representative extends holomorphically to the
left half-plane, across the negative-axis slit by $2$-periodicity.
It decays at infinity there at least as
$\Ordo(|z|^{-s}\log^{2s}(2+|z|))$.
Closing the Cauchy contour to the left shows $C_r(1)=0$.
For the reciprocal mode, the theta transformation law gives
\[
 \vartheta_{00}(\tau)^{4s}
 (\tau/\imag)^{2s}\e^{-\imag\pi n/\tau}
 =\vartheta_{00}(-1/\tau)^{4s}
                        \e^{-\imag\pi n/\tau}.
\]
With the branches of Lemma~\ref{lem:negative-canonical-branches},
its lambda-coordinate representative is holomorphic on the right
half-plane and tends to zero at $z=1$ when $n\ge1$.
Closing the contour to the right therefore gives $C_r(1)=0$.
For $n=0$ the same right-hand function takes value $1$ at $z=1$.
The right-hand contour then gives $C_r(1)=-1$ and
$\mathcal P_s=2$.
\end{proof}

The first negative-power range theorem involves one period obstruction.

\begin{thm}
\label{thm:negative-first-range}
Let $0<s<1$ and $\beta=-2s$.  Suppose
$g\in\operatorname{Hol}(\Hyp)$ and, for an integer $K\ge2$,
\[
 |g(\tau)|\le C\mathrm{M}(\tau)^K,
 \qquad \mathrm{M}(\tau)=
                 \frac{\max\{1,|\tau|^2\}}{\im\tau}.
\]
Then the following statements are equivalent.
\begin{enumerate}
\item The period $\mathcal P_s(g)$ in \eqref{eq:neg-period}
      vanishes.
\item The function $g$ admits an expansion
\begin{equation}\label{eq:negative-first-expansion}
 g(\tau)=a_0+\sum_{n\ge1}a_n\e^{\imag\pi n\tau}
   +(\tau/\imag)^{2s}
                  \sum_{n\ge1}b_n\e^{-\imag\pi n/\tau},
 \qquad\tau\in\Hyp,
\end{equation}
with locally uniform convergence and polynomially bounded
coefficients.
\end{enumerate}
When these statements hold, the coefficients can be chosen with
\begin{equation}\label{eq:negative-first-coefficients}
 |a_n|+|b_n|=\Ordo((1+n)^{K+1}).
\end{equation}
Consequently, in the polynomial-growth class, the range of the
power-skewed representation operator has codimension exactly one.
\end{thm}

\begin{proof}
We first show necessity.  Lemma~\ref{lem:negative-period-Cauchy}
annihilates each permitted Fourier mode.
On the upper unit semicircle, let $y=\im\tau$.  As
$\tau\to\epsilon\in\{-1,1\}$ within the semicircle, the
odd-cusp asymptotics give
\[
 |\vartheta_{00}(\tau)^{4s+4}\lambda(\tau)|
 \le C y^{-2s-2}\exp(-c_s/y).
\]
For polynomial coefficient sequences, the two Fourier series are
bounded there by $C y^{-M}$ for some $M$.  Indeed, on this circle,
$\im(-1/\tau)=y$ and $|(\tau/\imag)^{2s}|=1$.
The exponential factor permits dominated convergence of the
period integrals of the partial sums.  The period of the complete
series therefore vanishes.

For sufficiency, put $f=\vartheta_{00}^{4s}g$ and use
$F=f\circ\lambda^{-1}$ on the line $L$.  By
\eqref{eq:negative-line-bound}, Lemma~\ref{lem:negative-Cauchy}
applies after rotation, with $Q=K+2s$.  Thus
\begin{equation}\label{eq:negative-Cauchy-components}
 |C_\ell(z)|+|C_r(1-\bar z)|
 \le C(1+|z|)^{-s}\log^{K+2s+1}(2+|z|),
 \qquad \re z<\tfrac12,
\end{equation}
for sufficiently large $|z|$, and both terms remain bounded on
bounded subsets of their respective half-planes.
The jump relation $C_\ell-C_r=F$ holds on $L$.

On the theta fundamental cell define the harmonic function
\[
 h_0(\tau)=C_\ell(\lambda(\tau))
                    -C_r(1-\overline{\lambda(\tau)}).
\]
Since $\lambda$ is $2$-periodic, $h_0$ has matching side data.
On the upper unit semicircle,
$1-\overline{\lambda(\tau)}=\lambda(\tau)$, so that
$h_0=f$ there.  Apply the harmonic reflection and periodic
extension construction of \cite[Subsection~8.2]{BHM}.
The result is a $2$-periodic harmonic function
$h=u+v$ on $\Hyp$, with $u$ holomorphic, $v$
conjugate-holomorphic, and
\begin{equation}\label{eq:negative-Schwarz}
 f(\tau)=u(\tau)+v(1/\bar\tau).
\end{equation}
The two analytic components can be taken $2$-periodic.  Indeed,
on the region $\im\tau>2$ and its translates, $h$ is given by
the explicitly $2$-periodic Cauchy pullbacks.  Their holomorphic
and conjugate-holomorphic continuations are therefore separately
$2$-periodic throughout $\Hyp$.

Define
\[
 U_+(\tau)=\vartheta_{00}(\tau)^{-4s}u(\tau),
 \qquad
 U_-(\tau)=\overline{\vartheta_{00}(\tau)}^{-4s}v(\tau).
\]
These are, respectively, holomorphic and conjugate-holomorphic
$2$-periodic functions.  At the odd cusps in the fundamental cell,
with $Y=\im[-1/(\tau-\epsilon)]\asymp(\im\tau)^{-1}$,
we have
\[
 |\vartheta_{00}(\tau)|^{-4s}
 \asymp |\lambda(\tau)|^s
             (\log|\lambda(\tau)|)^{-2s}.
\]
Combining this with \eqref{eq:negative-Cauchy-components} gives
\begin{equation}\label{eq:negative-first-cell}
 |U_+(\tau)|+|U_-(\tau)|
 \le C\left(1+(\im\tau)^{-K-1}\right),
 \qquad \tau\in\calD_\Theta.
\end{equation}
At $\im\tau\to\infty$, the Cauchy branches are regular at
$0$ and $1$, while $\vartheta_{00}(\tau)\to1$.
The compatibility condition and
\eqref{eq:negative-period-identity} yield
\[
 \lim_{y\to\infty}U_-(\imag y)=-C_r(1)=0.
\]

It remains to propagate \eqref{eq:negative-first-cell}.
The two identities obtained from \eqref{eq:negative-Schwarz} by
composition with $\Strans^\ast(\tau)=1/\bar\tau$, and the
branch-consistent theta identities \eqref{eq:negative-power-branch-laws}, give
\begin{equation}\label{eq:negative-one-step}
 \begin{split}
 U_+(\tau)
   &=g(\tau)-(\tau/\imag)^{2s}
                    U_-(\Strans^\ast\tau),\\
 U_-(\tau)
   &=(\imag\bar\tau)^{2s}
           \bigl[g(\Strans^\ast\tau)
                    -U_+(\Strans^\ast\tau)\bigr].
 \end{split}
\end{equation}
Inside the unit semicircle, write
$\tau_{j+1}=\mathrm{mod}_2(\Strans^\ast\tau_j)$ and
$y_j=\im\tau_j$.  The theta cocycle at step $j$ has
modulus $|\tau_j|^{2s}$, and hence, for any active orbit,
\begin{equation}\label{eq:negative-cocycle}
 \prod_{j=0}^{k-1}|\tau_j|^{2s}
  =\left(\frac{y_0}{y_k}\right)^s\le1,
 \qquad y_{j+1}=\frac{y_j}{|\tau_j|^2}>y_j.
\end{equation}
Both $\mathrm{M}(\tau_j)$ and
$\mathrm{M}(\Strans^\ast\tau_j)$ are bounded by $2/y_0$
while the orbit is active.
By Corollary~8.2.7 and Proposition~8.3.5 of \cite{BHM},
the stopping time is at most $\tfrac12+\tfrac1{2y_0}$.
Consequently, iteration of \eqref{eq:negative-one-step}, with
\eqref{eq:negative-first-cell} at the terminal point, yields
\begin{equation}\label{eq:negative-global}
 |U_+(x+\imag y)|+|U_-(x+\imag y)|
 \le C(1+y^{-K-1}),\qquad 0<y\le1.
\end{equation}
They are bounded when $y\ge1$.
The Fourier expansions of these two periodic analytic components
therefore have coefficients bounded by
$\Ordo((1+n)^{K+1})$, by integrating on the horizontal line
$y=(1+n)^{-1}$.
The vanishing of the Fourier constant of $U_-$ follows from
$U_-(\imag y)\to0$, and $U_+$ has an unrestricted constant term.
Finally, substituting their expansions into
\eqref{eq:negative-Schwarz}, using the theta inversion law,
gives exactly \eqref{eq:negative-first-expansion}.

To see that the codimension is exactly one, note that the
function $(\tau/\imag)^{2s}$ has polynomial $\mathrm{M}$-growth
and, by Lemma~\ref{lem:negative-period-Cauchy}, has
$\mathcal P_s=2$.  The period is therefore a nonzero linear
functional on the ambient polynomial-growth class.
\end{proof}

The negative-power argument differs from the positive-power case in several
useful respects.

\begin{rem}
The negative-power cocycle in \eqref{eq:negative-cocycle}
is contractive.  For $0<s<1$ the Cauchy kernel needs no Laurent
subtraction.  The only compatibility condition is the missing
reciprocal constant, and the resulting coefficient exponent
$K+1$ is not claimed to be sharp.
\end{rem}

\subsection{The second negative-power range}
\label{subsec:power-negative-second}

We continue with $\beta=-2s$, now in the range $1<s\le2$.
The extra obstruction is a Cauchy moment rather than a second Fourier
normalization.  In this range both of the following periods converge
absolutely for functions of polynomial $\mathrm{M}$-growth:
\begin{equation}\label{eq:neg-second-periods}
 \mathcal P_{s,j}(g):=
 \int_{\mathcal C}g(\tau)\vartheta_{00}(\tau)^{4s+4}
                \lambda(\tau)^j\,\mathrm d\tau,
 \qquad j=1,2.
\end{equation}
Here $\mathcal C$ is oriented from $-1$ to $1$, as before.
The first period coincides with \eqref{eq:neg-period}.
In the next negative-power range, the two periods correspond to a Cauchy
normalization and one moment condition.

\begin{lem}
\label{lem:neg-second-moments}
Let $1<s\le2$, and suppose
$|g(\tau)|\le C\mathrm{M}(\tau)^K$ for some $K\ge2$.
Put
\[
 F(z)=(\vartheta_{00}^{4s}g)(\lambda^{-1}(z)),
 \qquad L=\{\re z=\tfrac12\},
 \qquad C(z)=\frac1{2\pi\imag}\int_L\frac{F(t)}{t-z}\,\mathrm dt.
\]
The line $L$ is oriented upwards.  Its two Cauchy branches are denoted
by $C_\ell$ and $C_r$.  Then
\begin{equation}\label{eq:neg-second-moment-equivalence}
 \mathcal P_{s,1}(g)=-2C_r(1),\qquad
 \mathcal P_{s,2}(g)=\mathcal P_{s,1}(g)
                      -\frac1{\pi\imag}\int_LF(t)\,\mathrm dt.
\end{equation}
In particular, the two periods vanish if and only if
\[
 C_r(1)=0,\qquad \int_LF(t)\,\mathrm dt=0.
\]
\end{lem}

\begin{proof}
The odd-cusp asymptotics imply the uniform strip estimate
\begin{equation}\label{eq:neg-second-F-decay}
 |F(z)|\le C'(1+|z|)^{-s}\log^{K+2s}(2+|z|),
 \qquad |\re z-\tfrac12|<\delta,
\end{equation}
for some $\delta>0$.  Since $s>1$, both $F(t)$ and
$F(t)/(t-1)$ are absolutely integrable on $L$.
The identity
$\lambda'=\pi\imag\vartheta_{00}^4\lambda(1-\lambda)$
and the orientation of the semicircle yield
\[
 \mathcal P_{s,j}(g)
 =\frac1{\pi\imag}\int_L
 \frac{t^{j-1}F(t)}{1-t}\,\mathrm dt,
 \qquad j=1,2.
\]
The first expression is $-2C_r(1)$.  In the second one use
$t/(1-t)=(1-t)^{-1}-1$.
\end{proof}

The general Cauchy estimate, Lemma~\ref{lem:negative-general-Cauchy},
applies here with one vanishing moment. It gives the required
$\Ordo((1+|z|)^{-s}\log^{Q+1}(2+|z|))$ bound for each Cauchy branch,
including its boundary limits. At $s=1$ the same lemma applies without a
moment condition.

Both period conditions are necessary for a power-skewed representation
in this range.

\begin{lem}
\label{lem:neg-second-necessity}
For $1<s\le2$, each of the two functionals
$\mathcal P_{s,1}$ and $\mathcal P_{s,2}$ annihilates
all permitted power-skewed Fourier modes
\[
 \e^{\imag\pi n\tau}\quad(n\ge0),\qquad
 (\tau/\imag)^{2s}\e^{-\imag\pi n/\tau}\quad(n\ge1).
\]
Consequently, both periods vanish on any locally uniformly
convergent expansion with polynomially bounded coefficients.
Moreover, the two period functionals are linearly independent
on the space of holomorphic functions of polynomial
$\mathrm{M}$-growth.
\end{lem}

\begin{proof}
For the direct Fourier modes, the one-form
$\vartheta_{00}^{4s+4}\lambda^j\e^{\imag\pi n\tau}
\,\mathrm d\tau$ is $2$-periodic and holomorphic.
Deform the upper semicircle to a horizontal segment of height
$Y\to\infty$.  The vertical sides cancel, while the upper
integral tends to zero because $\lambda(\tau)\to0$.
For the reciprocal modes substitute $\sigma=-1/\tau$.
The theta and lambda transformation laws convert the integrand,
up to the orientation sign, into
\[
 \vartheta_{00}(\sigma)^{4s+4}
 (1-\lambda(\sigma))^j\e^{\imag\pi n\sigma}
 \,\mathrm d\sigma.
\]
The same contour deformation works for $n\ge1$.
At either endpoint of $\mathcal C$, the modulus of the weight
$\vartheta_{00}^{4s+4}\lambda^j$ is bounded by a power of the
cusp height times $\exp[-\pi(s+1-j)Y]$.
For $j\le2$ and $s>1$, this decays exponentially.
The partial Fourier sums grow at most polynomially in the inverse
height along $\mathcal C$, which justifies termwise integration.

For independence, observe that the weights
$\vartheta_{00}^{4s+4}\lambda$ and
$\vartheta_{00}^{4s+4}\lambda^2$ define finite measures
on the closed semicircle.  If a linear combination of the two
periods vanished on every polynomial in $\tau$, polynomial
approximation on the semicircular arc would force the associated
measure to vanish.  As $\lambda$ is nonconstant on the arc, this
is only possible when both coefficients vanish.  Polynomials in
$\tau$ have polynomial $\mathrm{M}$-growth.
\end{proof}

\Needspace{5\baselineskip}
For the next interval of negative skew powers, exactly two period
conditions arise.

\begin{thm}
\label{thm:neg-second-range}
Let $1<s\le2$ and $\beta=-2s$.  Suppose
$g\in\operatorname{Hol}(\Hyp)$ has polynomial $\mathrm{M}$-growth,
with $|g(\tau)|\le C\mathrm{M}(\tau)^K$ for some integer $K\ge2$.
Then the following are equivalent:
\begin{enumerate}
\item $\mathcal P_{s,1}(g)=\mathcal P_{s,2}(g)=0$.
\item The function $g$ admits a power-skewed expansion
\[
 g(\tau)=a_0+\sum_{n\ge1}a_n\e^{\imag\pi n\tau}
  +(\tau/\imag)^{2s}\sum_{n\ge1}b_n\e^{-\imag\pi n/\tau}
\]
with locally uniform convergence and polynomially bounded
coefficients.
\end{enumerate}
The coefficients may be chosen to satisfy
\[
 |a_n|+|b_n|=\Ordo((1+n)^{K+1}).
\]
In the polynomial-growth class, the representation range has
codimension two.
\end{thm}

\begin{proof}
Necessity is Lemma~\ref{lem:neg-second-necessity}.
For sufficiency, form $F=(\vartheta_{00}^{4s}g)\circ\lambda^{-1}$.
The first period removes the reciprocal Fourier constant
by Lemma~\ref{lem:neg-second-moments}.  The second period,
together with the first, cancels $\int_LF$.
By \eqref{eq:neg-second-F-decay} and
Lemma~\ref{lem:negative-general-Cauchy}, the left and right Cauchy
components obey, at the ends of the lambda line,
\[
 |C_\ell(z)|+|C_r(1-\bar z)|
 \le C|z|^{-s}\log^{K+2s+1}(2+|z|).
\]
Use the same harmonic initial cell and Schwarz reflection
construction as in the proof of
Theorem~\ref{thm:negative-first-range}.
At the odd cusps,
\[
 |\vartheta_{00}(\tau)|^{-4s}
 \asymp |\lambda(\tau)|^s
          (\log|\lambda(\tau)|)^{-2s}.
\]
The exponential factors therefore cancel and give the uniform
first-cell estimate
\[
 |U_+(\tau)|+|U_-(\tau)|
 \le C\bigl(1+(\im\tau)^{-K-1}\bigr).
\]
At the remaining cusp $\im\tau\to\infty$, the Cauchy branches
are regular at $0$ and $1$.  The condition $C_r(1)=0$ means
that the reciprocal periodic component has zero constant term.
The weighted fly-catcher identities
\eqref{eq:negative-one-step} have the cocycle modulus
$(y_0/y_k)^s\le1$ by \eqref{eq:negative-cocycle}.

The forcing terms contribute at most
$C y^{-K}$ each, and the stopping time is $\Ordo(y^{-1})$.
As in \eqref{eq:negative-global},
\[
 |U_+(x+\imag y)|+|U_-(x+\imag y)|
 \le C(1+y^{-K-1}),\qquad 0<y\le1.
\]
The periodic holomorphic and conjugate-holomorphic Fourier
coefficient formulas at $y=(1+n)^{-1}$ give the claimed bound,
and the Schwarz transform recovers $g$.
Finally, independence of the periods establishes the precise
codimension.
\end{proof}

The endpoint $\beta=-2$ retains the one-period classification.

\begin{cor}
\label{cor:neg-minus-two}
For $s=1$, the same existence and coefficient-growth conclusion
holds with the single condition
$\mathcal P_{1,1}(g)=0$.  The range has codimension one.
\end{cor}

\begin{proof}
At $s=1$ the Cauchy data have size
$|z|^{-1}\log^{K+2}(2+|z|)$ in the line strip.
The last assertion of Lemma~\ref{lem:negative-general-Cauchy}
gives Cauchy components of size
$|z|^{-1}\log^{K+3}(2+|z|)$ without moment cancellation.
Multiplication by $|\vartheta_{00}|^{-4}$ leaves at most
$\log^{K+1}(2+|z|)$ at the odd cusps.
The first period ensures $C_r(1)=0$.
The same fly-catcher argument completes the proof.
Necessity follows by the same Fourier-mode contour deformation
used in Lemma~\ref{lem:negative-period-Cauchy}.  For $s=1$ and
$j=1$, the period weight still decays exponentially at the
endpoints, so termwise integration is justified.  Evaluation
on the reciprocal constant mode gives $\mathcal P_{1,1}=2$,
which proves that the single condition has codimension one.
\end{proof}

At $\beta=-4$, the second period also has a classical expression involving
the Dedekind eta function.

\begin{rem}
At $s=2$, the theta identity
$\vartheta_{00}^{12}\lambda(1-\lambda)=16\eta^{12}$
gives
\[
 \mathcal P_{2,1}(g)-\mathcal P_{2,2}(g)
       =16\int_{\mathcal C}g(\tau)\eta(\tau)^{12}
          \,\mathrm d\tau.
\]
Thus the zeroth Cauchy moment is the eta-period obstruction.
It is accompanied by the independent condition
$\mathcal P_{2,1}(g)=0$.
\end{rem}

\subsection{The general negative-power range theorem}
\label{subsec:power-negative-general}

The first two negative-power intervals exhibit the general pattern.
The higher periods correspond to successive ordinary Cauchy moments,
and this observation permits a uniform argument. We keep the
integer values of $s$ explicit, since they are the borderline cases
in the Cauchy estimate.

For $s>0$ put $m=\lceil s\rceil$. For $1\le j\le m$ set
\begin{equation}\label{eq:negative-general-periods}
 \mathcal P_{s,j}(g)
 :=\int_{\mathcal C}g(\tau)\vartheta_{00}(\tau)^{4s+4}
                   \lambda(\tau)^j\,\mathrm d\tau.
\end{equation}
The endpoint weights decay exponentially on $\mathcal C$, because
$j\le m<s+1$. Thus these integrals are defined for every $g$
of polynomial $\mathrm{M}$-growth.
Higher negative powers require Cauchy decay after the cancellation of
several moments.

\begin{lem}
\label{lem:negative-general-Cauchy}
Let $s>0$, $m=\lceil s\rceil$, $\rho=m-1$, and $Q\ge0$.
Suppose $F$ is holomorphic in a fixed open strip containing an
oriented straight line $L$, and in a smaller closed strip obeys
\[
 |F(z)|\le C(1+|z|)^{-s}\log^Q(2+|z|).
\]
If $\rho\ge1$, assume that
\begin{equation}\label{eq:negative-general-moments}
 \int_L t^jF(t)\,\mathrm dt=0,
 \qquad j=0,\ldots,\rho-1.
\end{equation}
All the displayed moments converge absolutely. Then the ordinary
Cauchy integral
\[
 C(z)=\frac1{2\pi\imag}\int_L\frac{F(t)}{t-z}\,\mathrm dt
\]
converges absolutely off $L$, and its branches satisfy
\begin{equation}\label{eq:negative-general-Cauchy-bound}
 |C(z)|\le C'(1+|z|)^{-s}\log^{Q+1}(2+|z|)
\end{equation}
uniformly on the two open half-planes bounded by $L$, including
uniform boundary limits. The estimates also hold for the
continuations a fixed distance across $L$ on compact subarcs.
At the integer endpoints $s=m$ the extra logarithm includes the
borderline contribution of the moment of degree $m-1$, which need
not exist.
\end{lem}

\begin{proof}
For $\rho\ge1$ the cancellation of the moments gives, for
$z\ne0$, the exact algebraic identity
\begin{equation}\label{eq:negative-general-subtraction}
 C(z)=\frac1{2\pi\imag z^\rho}
        \int_L\frac{t^\rho F(t)}{t-z}\,\mathrm dt.
\end{equation}
Indeed, subtract from $(t-z)^{-1}$ the first $\rho$
terms of its expansion in $t/z$ and integrate. The lower moments
vanish, leaving the displayed remainder. The last integrand is
absolutely integrable at infinity because $s>\rho$. For $\rho=0$
we use the original Cauchy integral.

To prove the bound we may rotate $L$ onto $\R$, since an affine
change of variable preserves the vanishing of the first $\rho$
moments. Put $R=2+|z|$. It suffices to estimate the right-hand
side of \eqref{eq:negative-general-subtraction} for $|z|\ge8$,
since bounded values of $z$ are handled by the jump relation and
continuation across the fixed strip.
On $|t|<R/2$ we have $|t-z|\ge R/4$, so this contribution is bounded by
\[
 C R^{-\rho-1}\int_0^{R/2}
 (1+t)^{\rho-s}\log^Q(2+t)\,\mathrm dt.
\]
If $\rho<s<\rho+1$ this is
$\Ordo(R^{-s}\log^Q(2+R))$. If $s=\rho+1$, it is
$\Ordo(R^{-s}\log^{Q+1}(2+R))$. On $|t|>2R$ the
remainder is bounded by
\[
 C R^{-\rho}\int_{2R}^\infty
 t^{\rho-s-1}\log^Q(2+t)\,\mathrm dt
 =\Ordo(R^{-s}\log^Q(2+R)).
\]

On the intervening portion $R/2\le|t|\le2R$,
$|t^\rho F(t)|\le C R^{\rho-s}\log^Q(2+R)$.
Away from the projection of $z$ onto the line, integration of
$|t-z|^{-1}$ costs at most $\Ordo(\log(2+R))$.
When $z$ approaches the line, write locally
\[
 t^\rho F(t)=x^\rho F(x)
       +\bigl[t^\rho F(t)-x^\rho F(x)\bigr],
 \qquad x=\re z.
\]
Since the strip has a fixed width, Cauchy's estimate gives
$|(t^\rho F(t))'|\le C R^{\rho-s}\log^Q(2+R)$
on $|t-x|\le1$ in the intervening region. Hence the bracket
is bounded by $C R^{\rho-s}\log^Q(2+R)|t-x|$.
The symmetric Cauchy integral of the constant term is uniformly
bounded. After multiplication by the prefactor $|z|^{-\rho}$,
this local contribution is
$\Ordo(R^{-s}\log^Q(2+R))$.
The remaining intervening portion contributes at most
$C R^{-s}\log^{Q+1}(2+R)$, independently of the distance to $L$.
On bounded $z$ the local estimates, together with the
Sokhotski--Plemelj boundary-value formula, give uniform control
of the boundary limits from either side of $L$. The jump of
these limits is $F$, so the holomorphy of $F$ in the fixed
strip also gives continuation of each Cauchy branch across
compact subarcs of $L$. These arguments apply to both branches
and prove the result.
\end{proof}

The higher period functionals encode precisely those Cauchy moments.

\begin{lem}
\label{lem:negative-general-period-equivalence}
Let $s>0$, $m=\lceil s\rceil$, and $g\in\operatorname{Hol}(\Hyp)$
have polynomial $\mathrm{M}$-growth. Put
\[
 F(z)=\bigl(\vartheta_{00}^{4s}g\bigr)(\lambda^{-1}(z)),
 \qquad L=\{z:\re z=\tfrac12\},
\]
where $L$ is oriented upwards. Then
\begin{equation}\label{eq:negative-general-period-moment}
 \mathcal P_{s,j}(g)
 =\frac1{\pi\imag}\int_L\frac{t^{j-1}F(t)}{1-t}\,\mathrm dt,
 \qquad 1\le j\le m.
\end{equation}
Consequently, all $m$ periods vanish if and only if
\begin{equation}\label{eq:negative-general-equivalent}
 C_r(1)=0,
 \qquad \int_Lt^kF(t)\,\mathrm dt=0
 \quad(0\le k\le m-2).
\end{equation}
The moment conditions are empty when $m=1$.
\end{lem}

\begin{proof}
Lemma~\ref{lem:negative-uniform-cusps} gives, uniformly on a
fixed strip about $L$,
\[
 |F(z)|\le C(1+|z|)^{-s}\log^{K+2s}(2+|z|)
\]
for a sufficiently large integer $K$. Hence every integral
in the statement converges, since $j-1\le m-1<s$.
The formula for $\lambda'$ gives
\eqref{eq:negative-general-period-moment}. The first period equals
$-2C_r(1)$. For $j\ge2$ the identity
\[
 \frac{t^{j-1}}{1-t}
 =\frac1{1-t}-\sum_{k=0}^{j-2}t^k
\]
shows more precisely that
\[
 \mathcal P_{s,j}(g)-\mathcal P_{s,j-1}(g)
 =-\frac1{\pi\imag}\int_Lt^{j-2}F(t)\,\mathrm dt.
\]
This is the claimed triangular equivalence.
\end{proof}

We can now state the exact range theorem for all negative skew powers.

\begin{thm}
\label{thm:negative-general-range}
Let $s>0$, $\beta=-2s$, and $m=\lceil s\rceil$.
Suppose $g\in\operatorname{Hol}(\Hyp)$ satisfies
\[
 |g(\tau)|\le C\mathrm{M}(\tau)^K,
 \qquad \mathrm{M}(\tau)=\frac{\max\{1,|\tau|^2\}}{\im\tau},
\]
for an integer $K\ge2$. Then the following are equivalent.
\begin{enumerate}
\item $\mathcal P_{s,j}(g)=0$ for $j=1,\ldots,m$.
\item There are polynomially bounded coefficients $a_n,b_n$ such
that, with locally uniform convergence,
\begin{equation}\label{eq:negative-general-expansion}
 g(\tau)=a_0+\sum_{n\ge1}a_n\e^{\imag\pi n\tau}
  +(\tau/\imag)^{2s}\sum_{n\ge1}b_n\e^{-\imag\pi n/\tau}.
\end{equation}
\end{enumerate}
The coefficients may be chosen to satisfy
\begin{equation}\label{eq:negative-general-coefficients}
 |a_n|+|b_n|=\Ordo((1+n)^{K+1}).
\end{equation}
In the polynomial-growth class, the representation range has
codimension $m=\lceil s\rceil$. In particular, the range
codimension at $\beta=-2m$ is $m$, while it rises to $m+1$
immediately below this value.
\end{thm}

\begin{proof}
For necessity, each functional $\mathcal P_{s,j}$ annihilates the
direct Fourier modes and the reciprocal modes with index $n\ge1$.
For a direct mode $\e^{\imag\pi n\tau}$, the integrand is
holomorphic and $2$-periodic. Deform $\mathcal C$ to a horizontal
segment from $-1+\imag Y$ to $1+\imag Y$. The vertical sides
cancel, while $\lambda(\tau)^j\to0$ as $Y\to\infty$.
For a reciprocal mode, set $\sigma=-1/\tau$. The theta and lambda
transformation formulas give, with the orientation of $\mathcal C$,
\[
 \int_{\mathcal C}\vartheta_{00}(\tau)^{4s+4}\lambda(\tau)^j
 (\tau/\imag)^{2s}\e^{-\imag\pi n/\tau}\,\mathrm d\tau
 =\int_{\mathcal C}\vartheta_{00}(\sigma)^{4s+4}
 (1-\lambda(\sigma))^j\e^{\imag\pi n\sigma}\,\mathrm d\sigma.
\]
After deforming to height $Y$, the integral tends to zero when
$n\ge1$, and to $2$ when $n=0$. The latter is the value of
every period on the excluded reciprocal constant mode.
To pass from individual modes to a polynomial-coefficient series,
integrate partial sums along $\mathcal C$. If
$|a_n|+|b_n|\le C(1+n)^N$, then, on $|\tau|=1$ with
$y=\im\tau$, both Fourier factors have modulus $\e^{-\pi n y}$.
Thus, uniformly in the truncation and for $0<y\le1$,
\[
 \sum_{n\ge1}(1+n)^N\e^{-\pi n y}
 \le C_N y^{-N-1}.
\]
Near either endpoint the absolute value of the weight in
\eqref{eq:negative-general-periods} is bounded by
\[
 C y^{-2s-2}\exp\left[-\frac{c(s+1-j)}{y}\right],
 \qquad y=\im\tau.
\]
Since $s+1-j>0$ for $j\le m$, the exponential decay dominates
the polynomial bound uniformly in the truncation. Dominated
convergence therefore proves necessity.

For sufficiency let $f=\vartheta_{00}^{4s}g$ and
$F=f\circ\lambda^{-1}$. The uniform estimates of
Lemma~\ref{lem:negative-uniform-cusps}
give the strip bound with $Q=K+2s$. By
Lemma~\ref{lem:negative-general-period-equivalence}, the first
period yields $C_r(1)=0$ and the remaining periods cancel the
first $m-1$ Cauchy moments. Apply
Lemma~\ref{lem:negative-general-Cauchy} to obtain
\begin{equation}\label{eq:negative-general-Cauchy-components}
 |C_\ell(z)|+|C_r(1-\bar z)|
 \le C(1+|z|)^{-s}\log^{K+2s+1}(2+|z|),
 \qquad \re z<\tfrac12,
\end{equation}
with the right branch evaluated at its reflected point. For
bounded $z$ the two branches remain regular in their respective
half-planes.

On the theta cell define
\[
 h_0(\tau)=C_\ell(\lambda(\tau))
              -C_r(1-\overline{\lambda(\tau)}).
\]
Its two analytic pieces are $2$-periodic in the domain of their
definition because $\lambda(\tau+2)=\lambda(\tau)$.
The same equality gives matching values and normal derivatives
on the vertical sides of the cell. On the unit semicircle,
$1-\overline{\lambda(\tau)}=\lambda(\tau)$, and the Cauchy
jump therefore yields $h_0=f$. The Cauchy branches are regular
at $z=0$ and $z=1$, so $h_0$ is bounded at the cusp $\im\tau=+\infty$.
For clarity, the first reflection across the unit semicircle
has an explicit form. Put $R\tau=1/\bar\tau$. On the reflected
side, the continuation is
\[
 h(\tau)=f(\tau)+f(R\tau)-h_0(R\tau).
\]
Indeed, $h_0-f$ is harmonic and vanishes on the semicircle,
so its odd reflection provides the continuation with matching
first derivatives there. Thus Step I of the harmonic-extension
algorithm of \cite[Subsection~8.2]{BHM} applies. Its periodic
extension and successive Schwarz reflections give a global
$2$-periodic harmonic function $h=u+v$, whose Schwarz transform
is $f$.
The local analytic pieces agree with the Cauchy pullbacks up to
opposite constants. We choose this constant ambiguity so that the
holomorphic and conjugate-holomorphic pieces on the initial cell
are exactly $C_\ell\circ\lambda$ and
$-C_r(1-\overline\lambda)$. Let us verify their separate
periodicity. Since $h=u+v$ is $2$-periodic, the holomorphic
function $u(\tau+2)-u(\tau)$ is constant, say $c$, while
$v(\tau+2)-v(\tau)=-c$. For any $y>1$, the horizontal
segment from $-1+\imag y$ to $1+\imag y$ lies in the
closure of the initial theta cell. There
$u=C_\ell\circ\lambda$, and the two endpoint values
coincide by $\lambda(\tau+2)=\lambda(\tau)$.
Hence $c=0$, so $u$ and $v$ are individually $2$-periodic.
Furthermore, on the semicircle
$\mathcal C$ one has $u(\tau)+v(\tau)=f(\tau)$.
Since $\Strans^*(\tau)=1/\bar\tau$ is the identity there,
and $u+v\circ\Strans^*$ is holomorphic on $\Hyp$, the
identity theorem gives
\[
 f(\tau)=u(\tau)+v(\Strans^*\tau),
 \qquad \tau\in\Hyp.
\]
This verifies the Schwarz-transform identity used in the weighted
recurrence, independently of the additive normalization.

Put
\[
 U_+=\vartheta_{00}^{-4s}u,
 \qquad U_-=\bar\vartheta_{00}^{-4s}v.
\]
At either odd cusp of the initial cell,
Lemma~\ref{lem:negative-uniform-cusps} gives
\[
 |\vartheta_{00}(\tau)|^{-4s}
 \asymp |\lambda(\tau)|^s
          (\log|\lambda(\tau)|)^{-2s},
\]
so \eqref{eq:negative-general-Cauchy-components} yields
\[
 |U_+(\tau)|+|U_-(\tau)|
 \le C\left(1+(\im\tau)^{-K-1}\right),
 \qquad\tau\in\calD_\Theta.
\]
Because $C_r(1)=0$, the conjugate-holomorphic component $U_-$
has zero Fourier constant at $+\imag\infty$, without a
subsequent constant adjustment. This is essential for $s>0$, as
an arbitrary constant adjustment would spoil the odd-cusp bound.

For the fly-catcher recurrence, the two weighted equations are
\eqref{eq:negative-one-step}. Along an active orbit $\tau_j$,
the absolute value of each partial cocycle is
\[
 \prod_{j=0}^{k-1}|\tau_j|^{2s}
 =\left(\frac{\im\tau_0}{\im\tau_k}\right)^s\le1.
\]
The growth hypothesis bounds the forcing terms by
$C(\im\tau_0)^{-K}$. The stopping-time estimate
of \cite[Remark~8.4.2]{BHM} is $\Ordo((\im\tau_0)^{-1})$.
The terminal term is estimated by the first-cell bound, giving
\[
 |U_+(x+\imag y)|+|U_-(x+\imag y)|
 \le C(1+y^{-K-1}),\qquad0<y\le1.
\]
The $2$-periodic holomorphic and conjugate-holomorphic components
are bounded at $+\imag\infty$. Their Fourier coefficients are
bounded by $C(1+n)^{K+1}$ using the horizontal line
$y=(1+n)^{-1}$. Their Fourier expansions, together with the
Schwarz-transform identity and theta inversion, give
\eqref{eq:negative-general-expansion}.

Finally, the $m$ period functionals are linearly independent
on the polynomial-growth holomorphic functions. Suppose that
$\sum_{j=1}^m c_j\mathcal P_{s,j}$ vanishes on this space, hence
in particular on all polynomials in $\tau$. The complex measure
\[
 \mathrm d\mu(\tau)=\vartheta_{00}(\tau)^{4s+4}
       \biggl(\sum_{j=1}^m c_j\lambda(\tau)^j\biggr)
       \,\mathrm d\tau
\]
on the closed upper semicircle is finite. Indeed, its weight
decays exponentially at both endpoints, since $s+1-j>0$
for $j\le m$. The arc has empty interior and connected
complement, so Mergelyan's theorem gives uniform polynomial
approximation of every continuous function on the arc. Since
$\mu$ annihilates all polynomials, it must be the zero measure.
As $\vartheta_{00}$ is nonvanishing on the open arc and $\lambda$
is nonconstant, the polynomial $\sum_{j=1}^m c_j z^j$ vanishes
identically. Thus every $c_j=0$ and the range codimension is
exactly $m$.
\end{proof}

At integral values of the negative-power parameter, the last potentially
available moment is borderline.

\begin{rem}
If $s=m$ is a positive integer, the final unused moment
$\int_Lt^{m-1}F(t)\,\mathrm dt$ can fail to converge.
The preceding proof needs only moments through degree $m-2$.
Its Cauchy estimate allows one logarithmic loss, which cancels
against the theta factor up to polynomial growth in the cusp
height. Consequently, no additional compatibility condition is
introduced at the integer threshold.
\end{rem}

\subsection{Homogeneous uniqueness and the algebraic index}
\label{subsec:fredholm-skewed}

We now classify all polynomially bounded homogeneous power-skewed
hyperbolic Fourier series. The argument uses the modular lambda
function directly. In particular, it does not require applying the
ordinary HFS uniqueness theorem to the theta-divided function.

Let $\mathscr S_{\mathrm{pol}}$ consist of triples
$(a_0,(a_n)_{n\ge1},(b_n)_{n\ge1})$ with
$|a_n|+|b_n|=\Ordo((1+n)^N)$ for some $N$. For
$\beta\in\R$ consider the linear representation map
\[
 \Jop_\beta(a_0,a,b)(\tau)
 :=a_0+\sum_{n\ge1}a_n\e^{\imag\pi n\tau}
       +(\tau/\imag)^{-\beta}
          \sum_{n\ge1}b_n\e^{-\imag\pi n/\tau}.
\]
The powers use the holomorphic logarithms fixed in
Subsection~\ref{subsec:negative-cusp-branches}.

The homogeneous representations can be classified explicitly in terms
of the skew-power.

\begin{thm}
\label{thm:power-skewed-kernel}
Let $\beta\in\R$, and set
$k=\max\{0,\lfloor\beta/2\rfloor\}$.
If $\Jop_\beta(a_0,a,b)=0$ and the coefficient sequences have
polynomial growth, then for $\beta<2$ all the coefficients vanish.
For $\beta\ge2$ every homogeneous representation is uniquely
parametrized by a polynomial $P$ with
\[
 P(0)=0,\qquad \deg P\le k.
\]
More precisely, the two periodic Fourier components are
\begin{equation}\label{eq:power-kernel-components}
\begin{split}
 a_0&=-P(1),\\
 \sum_{n\ge1}a_n\e^{\imag\pi n\tau}
   &=\vartheta_{00}(\tau)^{2\beta}
       \bigl[P(\lambda(\tau))-P(1)\bigr]+P(1),\\
 \sum_{n\ge1}b_n\e^{\imag\pi n\tau}
   &=\vartheta_{00}(\tau)^{2\beta}
       \bigl[P(1)-P(1-\lambda(\tau))\bigr].
\end{split}
\end{equation}
Conversely, every such polynomial gives a homogeneous expansion
with $|a_n|+|b_n|=\Ordo((1+n)^\beta)$.
Consequently,
\begin{equation}\label{eq:power-kernel-dimension}
 \dim\ker \Jop_\beta=
 \begin{cases}
  0,&\beta<2,\\
  \lfloor\beta/2\rfloor,&\beta\ge2.
 \end{cases}
\end{equation}
\end{thm}

\begin{proof}
Denote the two periodic sums by $A(\tau)$ and $B(\tau)$. We use the fixed holomorphic logarithm
of $\vartheta_{00}$, for which
\[
 \vartheta_{00}(-1/\tau)^{2\beta}
       =(\tau/\imag)^\beta\vartheta_{00}(\tau)^{2\beta},
 \qquad \vartheta_{00}(\tau+2)^{2\beta}=\vartheta_{00}(\tau)^{2\beta}.
\]
Put $S\tau=-1/\tau$, $T\tau=\tau+1$, and define
\[
 U(\tau)=\vartheta_{00}(\tau)^{-2\beta}[a_0+A(\tau)],
 \qquad V(\tau)=\vartheta_{00}(\tau)^{-2\beta}B(\tau).
\]
The homogeneous identity becomes
\begin{equation}\label{eq:power-kernel-functional}
 U(\tau)+V(S\tau)=0.
\end{equation}
Both $U$ and $V$ are holomorphic and $T^2$-periodic.
By \eqref{eq:power-kernel-functional},
\[
 U(ST^2S\tau)=-V(T^2S\tau)=-V(S\tau)=U(\tau).
\]
Since $T^2$ and $ST^2S$ generate $\Gamma(2)$ modulo its center,
$U$ is a holomorphic modular function for $\Gamma(2)$.
The Hauptmodul property of $\lambda$ therefore gives
\[
 U(\tau)=Q(\lambda(\tau)),\qquad
 V(\tau)=-Q(1-\lambda(\tau)),
\]
for a holomorphic function $Q$ on $\C\setminus\{0,1\}$.

The polynomial coefficient hypotheses imply that $A$ and $B$
are bounded as $\im\tau\to+\infty$. In fact both tend to zero
uniformly in a period strip. Since $\vartheta_{00}\to1$ and
$\lambda\to0$, it follows that $Q$ has a removable singularity
at $0$, with $Q(0)=a_0$. Moreover, $V(\sigma)\to0$ uniformly as
$\im\sigma\to+\infty$ in a period strip. Since
\[
 Q(1-\lambda(\sigma))=U(S\sigma)=-V(\sigma),
\]
and $\lambda(\sigma)$ parametrizes a punctured neighborhood
of $0$, the singularity of $Q$ at $1$ is removable, with $Q(1)=0$.
Thus $Q$ extends to an entire function.

It remains to control $Q$ at infinity, corresponding to the
odd cusp $\tau=1$. We use the cusp coordinate
$\sigma=-1/(\tau-1)$, with $Y=\im\sigma\to\infty$
and $\re\sigma$ restricted to a bounded interval of length $2$.
Uniformly in this interval, the modular transformations and
the standard theta expansions give
\[
 \im\tau\asymp Y^{-1},\qquad
 |\lambda(\tau)|\asymp\e^{\pi Y},\qquad
 |\vartheta_{00}(\tau)|\asymp Y^{1/2}\e^{-\pi Y/4}.
\]
For some $N\ge\max\{0,\beta\}$, polynomial coefficient
growth gives $|a_0+A(\tau)|\le C(\im\tau)^{-N}$
when $0<\im\tau\le1$. Hence
\[
 |Q(\lambda(\tau))|
 \le C Y^{N-\beta}\e^{\pi\beta Y/2}
 \le C'|\lambda(\tau)|^{\beta/2}
          [\log(2+|\lambda(\tau)|)]^{N-\beta}.
\]
The cusp coordinate covers a punctured neighborhood of
$\lambda=\infty$, so this estimate holds uniformly in the
argument of $z=\lambda(\tau)$.
If $\beta<0$, the entire function $Q$ tends to zero at
infinity and hence vanishes. If $\beta\ge0$, Cauchy's
estimates show that $Q$ is a polynomial of degree at most
$\lfloor\beta/2\rfloor$. The condition $Q(1)=0$ makes
$Q=0$ when $\beta<2$.

For $\beta\ge2$ write $P(z)=Q(z)-Q(0)$. Then $P(0)=0$,
$Q(z)=P(z)-P(1)$, and $a_0=-P(1)$. Substitution in the
definitions of $U,V$ yields \eqref{eq:power-kernel-components}.
This proves that every homogeneous representation belongs to
the displayed family.

For the converse, take any such $P$. Each of the two
functions in \eqref{eq:power-kernel-components} is holomorphic
and $2$-periodic and has zero constant Fourier term. The
transformation $\lambda(S\tau)=1-\lambda(\tau)$ and the
power transformation of $\vartheta_{00}$ show that their weighted
hyperbolic Fourier combination is identically zero.
To check polynomial coefficient growth, use
\[
 \vartheta_{00}(\tau)^{2\beta}\lambda(\tau)^j
 =\vartheta_{10}(\tau)^{4j}
       \vartheta_{00}(\tau)^{2\beta-4j},\qquad 0\le j\le k.
\]
All the exponents on the right are nonnegative. The elementary
theta-series bounds
$|\vartheta_{00}(x+\imag y)|+
  |\vartheta_{10}(x+\imag y)|\le C(1+y^{-1/2})$
imply that each term is $\Ordo(1+y^{-\beta})$,
uniformly in $x$ for $0<y\le1$. Applying the Cauchy
Fourier coefficient formula at height $y=(1+n)^{-1}$
therefore gives
$|a_n|+|b_n|=\Ordo((1+n)^\beta)$.
Finally, the space of polynomials $P$ with $P(0)=0$ and
$\deg P\le k$ has dimension $k$, and the correspondence is
injective. This completes the proof.
\end{proof}

The representation map preserves the polynomial-growth condition needed
for the index calculation.

\begin{lem}
\label{lem:power-skewed-map-well-defined}
For every real $\beta$, the map $\Jop_\beta$ defined above sends
$\mathscr S_{\mathrm{pol}}$ into $\mathcal H_{\mathrm{pol}}$.
More precisely, if $|a_n|+|b_n|\le C(1+n)^p$ for $p\ge0$,
then
\[
 |\Jop_\beta(a_0,a,b)(\tau)|
 \le C_{\beta,p,a_0}\,\mathrm{M}(\tau)^{p+1+|\beta|},
 \qquad \tau\in\Hyp.
\]
The two series converge locally uniformly on $\Hyp$.
\end{lem}

\begin{proof}
Write $\tau=x+\imag y$, $r=|\tau|$, and
$\mathrm{M}=\max\{1,r^2\}/y$.  For $t>0$ the elementary
estimate
\[
 \sum_{n\ge1}(1+n)^p\e^{-\pi nt}
 \le C_p(1+t^{-p-1})
\]
gives
\[
 |A(\tau)|\le C_p(1+y^{-p-1}),\qquad
 |B(-1/\tau)|\le C_p\bigl(1+(r^2/y)^{p+1}\bigr).
\]
Since $\mathrm{M}\ge1$, $\mathrm{M}\ge y^{-1}$, and
$\mathrm{M}\ge r^2/y$, both parenthetical factors are
bounded by $C\mathrm{M}^{p+1}$.  Moreover,
$\mathrm{M}\ge r$ and $\mathrm{M}\ge y^{-1}$ imply
$r^{-\beta}\le\mathrm{M}^{|\beta|}$: if $r\ge1$ use
$\mathrm{M}\ge r$, and if $r\le1$ use $r\ge y$.
The asserted bound follows.  Local uniform convergence
follows because $\im\tau>0$ and
$\im(-1/\tau)=y/r^2>0$.
\end{proof}

Combining the range and kernel results yields the algebraic index formula.

\begin{cor}
\label{cor:power-skewed-index}
Let $\mathcal H_{\mathrm{pol}}$ be the space of holomorphic
functions $g$ on $\Hyp$ satisfying
$|g(\tau)|=\Ordo(\mathrm{M}(\tau)^N)$ for some $N$.
For the map $\Jop_\beta:\mathscr S_{\mathrm{pol}}
\longrightarrow\mathcal H_{\mathrm{pol}}$, the kernel is
finite-dimensional and the range has finite codimension. Moreover,
\begin{equation}\label{eq:power-skewed-index}
 \operatorname{ind}_{\mathrm{alg}}\Jop_\beta
 :=\dim\ker \Jop_\beta-\operatorname{codim}\operatorname{Ran}\Jop_\beta
 =\left\lfloor\frac{\beta}{2}\right\rfloor,
 \qquad\beta\in\R.
\end{equation}
\end{cor}

\begin{proof}
By Lemma~\ref{lem:power-skewed-map-well-defined}, the map is well-defined.
For $\beta>0$, the positive-power existence theorems
\ref{thm:power-beta-small} and \ref{thm:power-beta-resonant}
give surjectivity. At $\beta=0$ the classical polynomial-growth
HFS existence theorem \cite{BHM} applies. For $\beta=-2s<0$,
Theorem~\ref{thm:negative-general-range} gives range codimension
$\lceil s\rceil$. Combine these statements with
Theorem~\ref{thm:power-skewed-kernel} and use
$-\lceil s\rceil=\lfloor-s\rfloor$.
\end{proof}

\subsection{A Riemann-Roch principle for power-skewed hyperbolic
Fourier series}
\label{subsec:power-riemann-roch}

The algebraic kernel and range theorems, valid also in the
zero-type square-root class, admit a common geometric
formulation on the compactified modular curve $X(2)$, identified
with $\mathbb P^1$ by the modular lambda function. For $\beta\in\R$,
put
\[
 k_\beta=\left\lfloor\frac{\beta}{2}\right\rfloor,
 \qquad D_\beta=k_\beta[\infty]-[1],
 \qquad L_\beta=\mathcal O_{\mathbb P^1}(D_\beta).
\]
The condition at $1$ corresponds to the missing reciprocal
constant Fourier mode, while the coefficient of $[\infty]$ is
the integral pole order selected by the weighted cusp growth.

The period obstruction has a direct Dolbeault realization. The next
lemma makes the geometric construction precise, including its behavior
at the odd cusp of the modular curve.

\begin{lem}\label{lem:weighted-cousin-periods}
Let $s>0$, $m=\lceil s\rceil$, and put
$L_s=\mathcal O_{\mathbb P^1}(-m[\infty]-[1])$.
Suppose that $g\in\mathcal H_{\mathrm M,0}$, so in particular the
polynomial-$\mathrm M$-growth case is included. Write
\[
 F(z)=\bigl(\vartheta_{00}^{4s}g\bigr)(\lambda^{-1}(z)),
 \qquad L=\{z:\re z=\tfrac12\},
\]
and choose a fixed $0<\delta<\tfrac12$ such that $F$ is
holomorphic in the strip
$S_\delta=\{z:|\re z-\tfrac12|<\delta\}$.
Let $\chi\in C^\infty(\R)$ equal $0$ to the left and $1$ to the
right of a closed substrip of $S_\delta$, and assume that
$\chi'$ is supported in that substrip. In the meromorphic
trivialization of $L_s$ away from $1$ and $\infty$, set
\[
 \alpha_g=2F(z)\,\bar\partial\chi(\re z)
\]
on $S_\delta$, extending it by zero outside the support of
$\chi'$. This is a locally integrable $L_s$-valued $(0,1)$-current
on $\mathbb P^1$ and its Dolbeault cohomology class does not depend
on $\chi$. With the Serre pairing normalized by
$(2\pi\imag)^{-1}\int\alpha\wedge\eta$, one has
\[
 \left\langle[\alpha_g],\eta_j\right\rangle
 =\frac1{\pi\imag}\int_L
    \frac{z^{j-1}F(z)}{1-z}\,\mathrm dz
 =\mathcal P_{s,j}(g),\qquad
 \eta_j(z)=\frac{z^{j-1}}{1-z}\,\mathrm dz,
 \quad 1\le j\le m.
\]
\end{lem}

\begin{proof}
The inverse-lambda cusp estimates and the zero-type growth
assumption imply, for each sufficiently small $\epsilon>0$,
\[
 |F(z)|\le C_\epsilon(1+|z|)^{-s+\epsilon},
 \qquad z\in S_\delta.
\]
For polynomial-$\mathrm M$-growth this follows as well from the
sharper estimate with a fixed logarithmic factor.
The support of $\bar\partial\chi$ avoids the finite point $1$.
Near infinity put $w=1/z$ and use the local frame $w^m$ of
$L_s$ in its meromorphic-function realization. In this frame,
$\alpha_g$ has coefficient bounded by
$C_\epsilon|w|^{s-m-\epsilon-2}$ relative to
$\mathrm d\bar w$. Because $\re z$ belongs to a fixed bounded
interval, its support in $|w|=r$ occupies an angular interval
of length $\Ordo(r)$. Its local $L^1$ norm is therefore
controlled by
\[
 C_\epsilon\int_0^{r_0}
  r^{s-m-\epsilon}\,\mathrm dr<+\infty,
 \qquad 0<\epsilon<s-m+1.
\]
This is possible since $m-1<s\le m$. Hence the current extends
across infinity. Being of type $(0,1)$ on a Riemann surface, it is
$\bar\partial$-closed in the sense of currents.

For two admissible cutoffs, the difference of the currents is
$\bar\partial$ of the globally extended $L_s$-valued
locally integrable section $2F(\chi_1-\chi_2)$. The possible
boundary contribution at $w=0$ vanishes: over $|w|=r$ its
absolute value is $\Ordo(r^{s-m-\epsilon+2})$.
Thus the cohomology class is independent of the cutoff.

Finally, each $\eta_j$ is a global section of
$K_{\mathbb P^1}\otimes L_s^{-1}$. Its only allowed poles are
at $1$ and $\infty$, of orders at most $1$ and $m$.
The product $F(z)z^{j-1}/(1-z)$ is integrable along vertical
lines in $S_\delta$, because $j\le m$ and $\epsilon<s-m+1$.
The normalized Dolbeault pairing and
$\bar\partial\chi=(\chi'/2)\,\mathrm d\bar z$ yield
\[
 \frac1{2\pi\imag}\int_{\mathbb P^1}\alpha_g\wedge\eta_j
 =\frac1\pi\int_{\R}\chi'(x)
     \int_{\R}\frac{(x+\imag y)^{j-1}F(x+\imag y)}
                       {1-x-\imag y}\,\mathrm dy\,\mathrm dx.
\]
By holomorphy and decay, the inner vertical integral is
independent of $x$. Since $\int\chi'(x)\,\mathrm dx=1$,
this equals $(\pi\imag)^{-1}\int_L F\eta_j$, which is the
period-moment identity
\eqref{eq:negative-general-period-moment}.
\end{proof}

The classification of the homogeneous solutions and the range
conditions now give a cohomological form of the index theorem.

\begin{cor}\label{cor:power-riemann-roch}
Relative to the modular lambda coordinate, there are linear
isomorphisms
\[
 \ker \Jop_\beta\simeq H^0(\mathbb P^1,L_\beta),
 \qquad
 \operatorname{coker}\Jop_\beta\simeq H^1(\mathbb P^1,L_\beta).
\]
More precisely, there is an exact sequence of complex vector spaces
\[
 \begin{split}
 0\longrightarrow H^0(\mathbb P^1,L_\beta)
 &\longrightarrow\mathscr S_{\mathrm{pol}}
 \xrightarrow{\,\Jop_\beta\,}\mathcal H_{\mathrm{pol}}\\
 &\xrightarrow{\,\delta_\beta\,}H^1(\mathbb P^1,L_\beta)
 \longrightarrow0.
 \end{split}
\]
For $\beta=-2s<0$ and $m=\lceil s\rceil$, the obstruction map
$\delta_\beta$ is characterized by the Serre-duality pairings
\[
 \big\langle\delta_\beta(g),\eta_j\big\rangle
 =\mathcal P_{s,j}(g),\qquad
 \eta_j(z)=\frac{z^{j-1}}{1-z}\,\mathrm dz,
 \quad 1\le j\le m.
\]
In particular, Riemann-Roch yields
\[
 \operatorname{ind}_{\mathrm{alg}}\Jop_\beta
 =\chi(\mathbb P^1,L_\beta)
 =\deg D_\beta+1
 =\left\lfloor\frac{\beta}{2}\right\rfloor.
\]
\end{cor}

\begin{proof}
Suppose first that $k_\beta\ge1$. By
Theorem~\ref{thm:power-skewed-kernel}, a homogeneous expansion
is uniquely represented by a polynomial $Q$ satisfying
$Q(1)=0$ and $\deg Q\le k_\beta$. These are precisely the
meromorphic sections of $L_\beta$: they are holomorphic at
finite points, vanish at $1$, and have a pole of order at most
$k_\beta$ at $\infty$. If $k_\beta\le0$, both the kernel and
$H^0(\mathbb P^1,L_\beta)$ vanish. This identifies the first
term of the sequence with the kernel of $\Jop_\beta$.

For $\beta\ge0$, the power-skewed existence theorem gives
surjectivity of $\Jop_\beta$, while $H^1(\mathbb P^1,L_\beta)=0$
since $\deg L_\beta\ge-1$. We take $\delta_\beta=0$.

Now let $\beta=-2s<0$ and $m=\lceil s\rceil$. Then
$k_\beta=-m$ and $L_\beta=\mathcal O(-m[\infty]-[1])$.
Serre duality identifies the dual of $H^1(\mathbb P^1,L_\beta)$
with $H^0(\mathbb P^1,K_{\mathbb P^1}\otimes L_\beta^{-1})$.
The displayed differentials $\eta_1,\ldots,\eta_m$ form a basis
of the latter space: each has at most a simple pole at $1$,
a pole of order at most $m$ at $\infty$, and no other poles.
Lemma~\ref{lem:weighted-cousin-periods} constructs
$\delta_\beta(g)=[\alpha_g]$ directly as a weighted Cousin
obstruction and identifies its Serre pairings with the $m$
periods in the statement.
Theorem~\ref{thm:negative-general-range} gives
$\ker\delta_\beta=\operatorname{Ran}\Jop_\beta$, and the
independence of the periods implies that $\delta_\beta$ is
surjective. This proves exactness in every case.
Finally, $X(2)$ has genus zero, and
$\deg L_\beta=k_\beta-1$. Riemann-Roch completes the proof.
\end{proof}

\Needspace{12\baselineskip}
The index classification also persists in the zero-type square-root
exponential class. This is the natural borderline class below the
positive exponential type associated with the odd modular cusp.

\begin{cor}\label{cor:power-square-root-zero-type}
For $\beta\in\R$, let $\mathscr S_{\sqrt{\ },0}$ denote the
space of coefficient triples $(a_0,a,b)$ for which, for every
$\varepsilon>0$,
\[
 |a_n|+|b_n|\le C_\varepsilon\exp(\varepsilon\sqrt n),
 \qquad n\ge1,
\]
and let $\mathcal H_{\mathrm M,0}$ denote the holomorphic
functions $g$ in $\Hyp$ satisfying, for every $\varepsilon>0$,
\[
 |g(\tau)|\le C_\varepsilon
 \exp\bigl(\varepsilon\mathrm M(\tau)\bigr),
 \qquad \tau\in\Hyp.
\]
The representation map $\Jop_\beta$ acts from
$\mathscr S_{\sqrt{\ },0}$ to $\mathcal H_{\mathrm M,0}$.
Its kernel is the same finite-dimensional space as in
Theorem~\ref{thm:power-skewed-kernel}. For $\beta\ge0$ the map is
surjective. For $\beta=-2s<0$ its range is characterized by
$\mathcal P_{s,j}(g)=0$, $1\le j\le\lceil s\rceil$, and has
codimension $\lceil s\rceil$. In particular,
\[
 \operatorname{ind}_{\mathrm{alg}}
 \bigl(\Jop_\beta:\mathscr S_{\sqrt{\ },0}
 \longrightarrow\mathcal H_{\mathrm M,0}\bigr)
 =\left\lfloor\frac\beta2\right\rfloor.
\]
The cohomological identifications of
Corollary~\ref{cor:power-riemann-roch} remain valid for these
larger spaces.
\end{cor}

\begin{proof}
We recall the elementary relation between zero-type square-root
coefficient growth and zero-type boundary growth. For a periodic
holomorphic Fourier series $A(\tau)=\sum_{n\ge1}a_n
\e^{\imag\pi n\tau}$, the coefficient condition implies, for
every $\eta>0$,
\[
 |A(x+\imag y)|\le C_\eta\exp(\eta/y),
 \qquad 0<y\le1,
\]
uniformly in $x$. Indeed, for every $\varepsilon>0$,
\[
 \varepsilon\sqrt n-\pi ny
 \le\frac{\varepsilon^2}{4\pi y},
\]
and the remaining summation contributes only a polynomial factor
in $1/y$, which may be absorbed into the exponential. Conversely,
the horizontal Fourier coefficient formula gives
\[
 |a_n|\le C_\eta\exp(\eta/y+\pi ny).
\]
Choosing $y=(\eta/(\pi n))^{1/2}$ and then letting $\eta$ be
arbitrarily small recovers the coefficient condition. The same
argument applies to the reciprocal periodic component.
Consequently, $\Jop_\beta$ maps the stated coefficient class into
$\mathcal H_{\mathrm M,0}$, since its two boundary scales are
$1/\im\tau$ and $|\tau|^2/\im\tau$, and the fixed power
$(\tau/\imag)^{-\beta}$ contributes only polynomial growth in
$\mathrm M$.

We first consider the kernel. The proof of
Theorem~\ref{thm:power-skewed-kernel} again gives an entire
function $Q$ on the lambda sphere with $Q(1)=0$. At the odd cusp,
the preceding boundary estimate and the theta asymptotics show
that, for every $\eta>0$,
\[
 |Q(z)|\le C_\eta(1+|z|)^{\beta/2+\eta},
 \qquad |z|\gg1.
\]
Cauchy's estimates imply that $Q$ is a polynomial of degree at
most $\lfloor\beta/2\rfloor$, or is zero if this integer is
negative. Hence the kernel is unchanged, including at even
integer skew exponents.

For the range, apply the same Cauchy construction used in the
positive- and negative-power existence proofs. If
$f=\vartheta_{00}^{-2\beta}g$ and
$F=f\circ\lambda^{-1}$, the zero-type bound for $g$ and the
uniform cusp estimates imply, for every sufficiently small
$\eta>0$,
\[
 |F(z)|\le C_\eta(1+|z|)^{\beta/2+\eta}
\]
in the fixed line strip of the lambda plane. For
$\beta\ge0$, the cutoff Laurent kernel of
Theorem~\ref{thm:growthcontrol} uses the fixed order
$\lfloor\beta/2\rfloor$, which also regularizes all these
bounds when $\eta>0$ is small enough. Thus its Cauchy branches
are the \emph{same functions} for every $\eta$, and satisfy the
corresponding estimates with an arbitrarily small increase of the
power exponent.

If $\beta=-2s<0$, the period integrals remain convergent,
because their weights have exponential endpoint decay while
$g$ has zero exponential type there. Their vanishing is equivalent
to the cancellation of the same $m-1$ Cauchy moments as in
Lemma~\ref{lem:negative-general-period-equivalence}, with
$m=\lceil s\rceil$. The integral kernels of
Lemma~\ref{lem:negative-general-Cauchy} are again fixed, and
its estimates apply with $s$ replaced in the bounds by
$s-\eta>m-1$. This includes the cases where $s$ is an integer.
It follows that both Cauchy components have power exponent
$\beta/2+\eta$, for every sufficiently small $\eta>0$.

For completeness we record explicitly how the estimates remain
uniform as the small exponent varies.  For each sufficiently small
$\eta>0$, the fixed Cauchy branches satisfy
\[
 |C_\ell(z)|+|C_r(1-\bar z)|
 \le C_\eta(1+|z|)^{\beta/2+\eta}
                   \log(2+|z|),\qquad \re z<\tfrac12.
\]
For nonnegative $\beta$ this is the cutoff Laurent estimate with
$\lfloor\beta/2+\eta\rfloor=\lfloor\beta/2\rfloor$.
For negative $\beta=-2s$ it is the ordinary Cauchy estimate
with the fixed moments through degree $m-2$ and
$s-\eta>m-1$. In both cases the Cauchy functions themselves
are independent of $\eta$. We fix the additive normalization
once and for all. For $\beta<0$, the first period condition
gives $C_r(1)=0$. For $\beta\ge0$, subtract $C_r(1)$ from
both Cauchy branches. This leaves their jump and the initial
harmonic function unchanged. The resulting constant shifts in
the weighted components have the required first-cell bounds:
$|\vartheta_{00}|^{2\beta}$ is bounded on the theta cell,
including its odd cusps. Thus neither the Cauchy kernels nor the
chosen normalization depend on $\eta$.
At each odd cusp of the theta cell, the corresponding theta
weight cancels $|z|^{\beta/2}$, leaving $|z|^\eta$
multiplied by a fixed power of $\log(2+|z|)$. Since
$\log|\lambda(\tau)|\asymp 1/\im\tau$, the same weighted
first-cell components satisfy, for every $\delta>0$,
\begin{equation}\label{eq:zero-type-first-cell}
 |U_+(\tau)|+|U_-(\tau)|
 \le C_\delta\exp\bigl(\delta/\im\tau\bigr),
 \qquad \tau\in\calD_\Theta,\quad 0<\im\tau\le1.
\end{equation}
They are bounded for $\im\tau\ge1$.

We now make the fly-catcher estimate explicit. By $2$-periodicity,
reduce the initial point to $\tau_0=x+\imag y$, $|x|\le1$,
$0<y\le1$. At every active orbit point
$\tau_j=x_j+\imag y_j$, the standard height identities give
\[
 |x_j|\le1,\qquad y\le y_j\le y^{-1},\qquad
 \mathrm M(\tau_j)=\mathrm M(\Strans^*\tau_j)\le C/y.
\]
The first inequality on the heights follows from inversion inside
the unit semicircle. For the upper inequality, the modular height
formula $\im\gamma\tau_0=y/|c\tau_0+d|^2$ gives
$y_j\le1/(c^2y)$ when $c\ne0$, while $c=0$ preserves height.
The number of active steps is $\Ordo(y^{-1})$ by
\cite[Remark~8.4.2]{BHM}.  The exact height identity in the
weighted recurrence yields, for every real $\beta$,
\[
 |J_k^{-2\beta}(\tau_0)|
   =|J_{\ast,k}^{-2\beta}(\tau_0)|
   =\left(\frac{y_k}{y}\right)^{\beta/2}
   \le y^{-\max\{\beta,0\}}.
\]
The equality follows from $y_{j+1}=y_j/|\tau_j|^2$, and
the inequality from $y\le y_k\le y^{-1}$.  The same
bound applies to the cocycles multiplying the forcing terms,
including the odd stopping case.  Since $\mathrm M$ is invariant
under $\Strans^*$ and $\mathrm M(\tau_j)\le C/y$,
zero-type growth of the given function bounds each forcing term
by $C_\delta\exp(C\delta/y)$.  Using at most $C/y$ terms and
the terminal estimate \eqref{eq:zero-type-first-cell} gives
\[
 |U_+(x+\imag y)|+|U_-(x+\imag y)|
 \le C_{\beta,\delta}
 y^{-1-\max\{\beta,0\}}
          \exp(B\delta/y),\qquad 0<y\le1,
\]
where $B$ is independent of $\delta$.
Given $\varepsilon>0$, choose $\delta$ so that
$B_\beta\delta<\varepsilon/2$, and absorb the fixed polynomial
factor into $C_\varepsilon\exp(\varepsilon/(2y))$.
Thus the \emph{same} $2$-periodic components satisfy
$|U_+|+|U_-|\le C_\varepsilon\exp(\varepsilon/y)$ for every
$\varepsilon>0$. By the horizontal Fourier coefficient formula,
choosing $y\asymp\sqrt{\varepsilon/n}$ then gives
$|a_n|+|b_n|=\Ordo\bigl(\exp(\ordo(\sqrt n))\bigr)$.

Necessity of the periods follows from the same contour deformation
as in Theorem~\ref{thm:negative-general-range}: the positive
exponential decay of the period weights dominates the zero-type
growth of the Fourier components. The $m$ functionals are
independent already on the polynomial-growth subspace.
Therefore the range and codimension statements follow. The
kernel and cokernel dimensions are the same as in the
polynomial-growth theory, which proves the index and
cohomological assertions.
\end{proof}

The preceding lemma realizes the period obstruction by an
intrinsic weighted Cousin class, and the corollary identifies its
cohomology group with the algebraic cokernel. The geometric exact
sequence uses the established Fourier-analytic range theorem for
its exactness and does not replace the growth estimates required
to construct the Fourier coefficients.

The index is understood here in the algebraic rather than the
topological sense.

\begin{rem}
The index in Corollary~\ref{cor:power-skewed-index} is an
algebraic index on the union of polynomial-growth classes.
We do not assert Fredholmness on a particular Banach or
Fr\'echet completion. The positive-type square-root exponential growth
problem remains separate, while the zero-type case is treated in
Corollary~\ref{cor:power-square-root-zero-type}. The exceptional polynomials
may be normalized after the fly-catcher construction by any
$k$ independent conditions, as in
Remark~\ref{rem:normalize-power-reciprocal}.
\end{rem}

The Gaussian transformation law for radial Fourier transforms
formally identifies $\beta=d/2$. The negative-power regime
therefore suggests an analytic continuation of the radial Hankel
transform to negative dimension. This observation motivates a
separate interpretation of the algebraic index.

\section{Exponentially skewed hyperbolic Fourier series}
\label{sec:exp-skewed}
\label{subsec:exponentially-skewed}
\subsection{Floquet multipliers and the exponential skewing problem}

The exponential analogue of power skewing is determined by two real
parameters $\omega_1,\omega_2$. In the natural parameter square
\[
 0\le \omega_1<1,\qquad -1<\omega_2\le0,
\]
we seek representations of a holomorphic function $f$ in the form
\begin{equation}\label{eq:exp-skewed-target}
 f(\tau)=a_0\e^{\imag\pi \omega_1\tau}
 +\sum_{n\ge1}a_n\e^{\imag\pi(n+\omega_1)\tau}
 +\sum_{n\ge1}b_n\e^{-\imag\pi(n+\omega_2)/\tau},
 \qquad \tau\in\Hyp.
\end{equation}

The half-open square reflects the indexing of the two frequency
families. The direct series includes the mode $n=0$, whereas the
reciprocal series begins at $n=1$. For boundedness of the individual
exponentials in $\Hyp$, we require
\[
 n+\omega_1\ge0\quad(n\ge0),\qquad
 n+\omega_2>0\quad(n\ge1).
\]
Integer changes of the shifts reindex the frequency lattices,
possibly adding or removing finitely many modes. The fundamental
representatives $0\le\omega_1<1$ and $-1<\omega_2\le0$
are adapted to the unequal starting indices of the two series.
The endpoint conventions distinguish the direct zeroth mode from
the absent reciprocal zeroth mode. They matter also for the
completion to the full harmonic lattice cross. In the interior,
the complementary shifts are $(1-\omega_1,-1-\omega_2)$.

\begin{figure}[htbp]
\centering
\begin{tikzpicture}[x=1cm,y=1cm,scale=0.93]
  \fill[black!12] (0,3.4)--(4.0,3.4)--(4.0,0)--cycle;
  \fill[black!4] (0,3.4)--(0,0)--(4.0,0)--cycle;
  \draw[semithick] (0,0)--(0,3.4)--(4.0,3.4);
  \draw[densely dashed,semithick] (0,0)--(4.0,0)--(4.0,3.4);
  \draw[very thick] (0,3.4)--(4.0,0);
  \fill (0,3.4) circle (2.3pt);
  \draw[thick,fill=white] (0,0) circle (2.3pt);
  \draw[thick,fill=white] (4.0,0) circle (2.3pt);
  \draw[thick,fill=white] (4.0,3.4) circle (2.3pt);
  \node[above] at (0,3.4) {$0$};
  \node[above] at (4.0,3.4) {$1$};
  \node[left] at (0,0) {$-1$};
  \node[left] at (0,3.4) {$0$};
  \node[below] at (2.0,0) {$\omega_1$};
  \node[rotate=90] at (-0.67,1.7) {$\omega_2$};
  \node[align=center] at (2.65,2.47) {one period\\codimension $1$};
  \node[align=center] at (1.30,0.82) {unrestricted\\codimension $0$};
  \node[rotate=-39,fill=white,inner sep=1.5pt] at (2.22,1.53)
  {$\omega_1+\omega_2=0$};
\end{tikzpicture}
\caption{The natural half-open parameter square for exponentially skewed
holomorphic HFS. The upper-right triangle $\omega_1+\omega_2>0$
has one independent period obstruction. The lower-left triangle and
the diagonal have unrestricted range. Solid edges are included and
dashed edges excluded, with the diagonal included except for its
excluded endpoint $(1,-1)$.}
\label{fig:exp-parameter-square}
\end{figure}
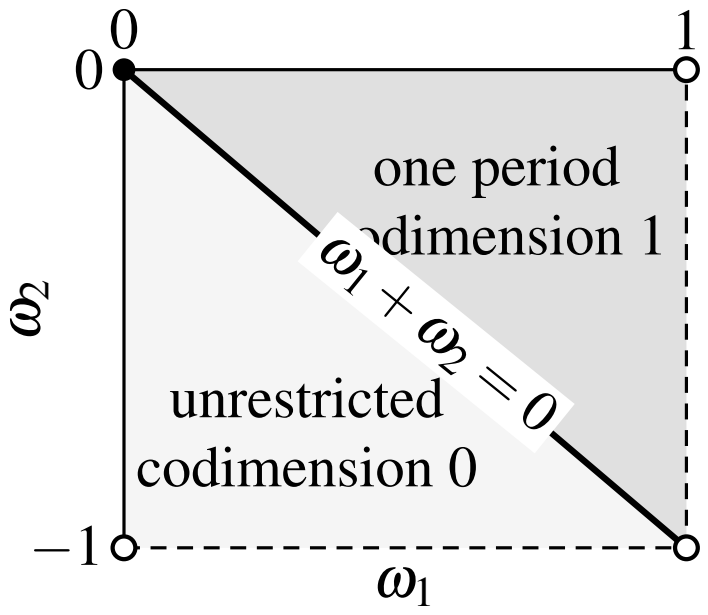

The diagonal $\omega_1+\omega_2=0$ partitions this square into two
regions with different holomorphic range behavior. As shown in
Figure~\ref{fig:exp-parameter-square}, the range is unrestricted on
and below the diagonal, while above it a single period condition is
necessary. The half-open boundary conventions reflect the presence of
the direct zero mode and the absence of the reciprocal zero mode.

The distinction between the growth hypotheses
$|a_n|+|b_n|=\Ordo(n^K)$ for some $K$ and subexponential
growth is important. Existence for arbitrary holomorphic input with
subexponential coefficients follows from the algebraic correspondence
in \cite[Proposition~3.10.1 and Corollary~3.10.3]{BHM}.
The problem here is to retain polynomial coefficient growth when the
input grows polynomially in
$\mathrm{M}(\tau)=\max\{1,|\tau|^2\}/\im\tau$.

Put
\[
 \Phi_{\omega_1,\omega_2}(\tau)
 :=\lambda(\tau)^{\omega_1}(1-\lambda(\tau))^{\omega_2}.
\]
The factors $\lambda$ and $1-\lambda$ are zero-free on $\Hyp$.
The logarithms in the powers are chosen from the convergent Fourier
expansions at $\imag\infty$, with their usual real normalizations.
These choices give
\begin{equation}\label{eq:exp-skewed-multiplier-laws}
 \Phi_{\omega_1,\omega_2}(\tau+2)=\e^{2\pi\imag \omega_1}\Phi_{\omega_1,\omega_2}(\tau),
 \qquad
 \Phi_{\omega_1,\omega_2}(-1/\tau)=\Phi_{\omega_2,\omega_1}(\tau).
\end{equation}
The last formula follows from $\lambda(-1/\tau)=1-\lambda(\tau)$,
with the branches fixed as above. In particular, the inversion
interchanges the two shift parameters, whereas translation preserves
them and changes only their phases.

The next proposition converts ordinary HFS components into exponentially
skewed components.

\begin{prop}
\label{prop:exp-skewed-components}
Suppose $g=\Phi_{\omega_1,\omega_2}^{-1}f$ admits an ordinary holomorphic
hyperbolic Fourier representation
\[
 g(\tau)=c+u(\tau)+v(-1/\tau),
\]
where $u,v$ are $2$-periodic holomorphic functions on $\Hyp$ with
vanishing constant Fourier terms. Set
\[
 A(\tau)=\Phi_{\omega_1,\omega_2}(\tau)[c+u(\tau)],
 \qquad
 B(\tau)=\Phi_{\omega_2,\omega_1}(\tau)v(\tau).
\]
Then
\begin{equation}\label{eq:exp-skewed-component-identity}
 f(\tau)=A(\tau)+B(-1/\tau),
\end{equation}
and
\begin{equation}\label{eq:exp-skewed-floquet}
 A(\tau+2)=\e^{2\pi\imag \omega_1}A(\tau),
 \qquad
 B(\tau+2)=\e^{2\pi\imag \omega_2}B(\tau).
\end{equation}
If $u$ and $v$ have Fourier expansions with subexponential
coefficients, so do the shifted functions in \eqref{eq:exp-skewed-target}.
\end{prop}
\begin{proof}
By \eqref{eq:exp-skewed-multiplier-laws},
$B(-1/\tau)=\Phi_{\omega_1,\omega_2}(\tau)v(-1/\tau)$. Thus
\eqref{eq:exp-skewed-component-identity} follows by multiplication
of the identity for $g$. Periodicity gives
\eqref{eq:exp-skewed-floquet}. At $\imag\infty$,
\[
 \e^{-\imag\pi \omega_1\tau}\Phi_{\omega_1,\omega_2}(\tau)
   =16^{\omega_1}+\Ordo(\e^{\imag\pi\tau}),
\]
with a convergent power series in $\e^{\imag\pi\tau}$.
The same holds with $\omega_1,\omega_2$ interchanged. Multiplication of
convergent power series gives the coefficient correspondence, including the
constant term of $A$ and the vanishing constant term of $B$.
\end{proof}

The same construction has an interpretation in terms of harmonic reflection.

\begin{rem}
\label{rem:exp-skewed-reflection}
In the equivalent harmonic construction, one chooses a harmonic
extension of $g$ agreeing with $g$ on the upper unit semicircle,
then splits it into its holomorphic and conjugate-holomorphic parts.
After multiplying those parts by the respective factors
$\Phi_{\omega_1,\omega_2}$ and $\Phi_{\omega_2,\omega_1}$ (with conjugation for the
latter), the Schwarz reflection relation takes the form
\[
 A(\tau)=f(\tau)-B(-1/\tau).
\]
Its companion follows by inversion. For real $\omega_1,\omega_2$ the phases in
\eqref{eq:exp-skewed-floquet} have modulus one. Thus translation
in a fly-catcher step introduces no growth factor, and inversion
exchanges the weighted components without accumulating independent
powers of $\lambda$. The exact even- and odd-step recurrences must
be used when estimating the forcing terms.
\end{rem}

\subsection{First-cell reduction and polynomial growth}
The construction is naturally organized by the fundamental cell
$\calD_\Theta$. We choose the harmonic extension by transferring
the boundary data of $g$ from the upper unit semicircle under
$\lambda$ to the line $\Re z=\frac12$. The generalized Poisson
integral and cutoff Cauchy transforms then give holomorphic and
conjugate-holomorphic pieces. The necessary estimates concern their
\emph{weighted} versions $A,B$ on $\calD_\Theta$.

By the lambda mapping theorem
\cite[Proposition~7.2.1]{BHM}, the initial theta cell maps
into $\{\re z<\tfrac12\}$, with only a negative-real slit
removed. For $\tau\in\calD_\Theta$, the arguments
$\lambda(\tau)$ and $1-\overline{\lambda(\tau)}$ of the two
Cauchy branches therefore lie in the left and right half-planes,
respectively. Since these branches are holomorphic throughout
their respective half-planes, both slit banks are interior to
their domains of holomorphy. Thus the uniform half-plane Cauchy
bounds already control the entire first cell, including its
approaches to the slit banks. We use the harmonic Schwarz-reflection
algorithm of \cite[Subsection~8.2]{BHM} for continuation beyond
the initial cell. No separate uniform continuation estimate on
the remote slit banks is needed for this first-cell argument.

For reference, near the three cusps the multiplier has algebraic
orders in the associated lambda local coordinates: $\omega_1$ at
$\lambda=0$, $\omega_2$ at $\lambda=1$, and $-(\omega_1+\omega_2)$ at
$\lambda=\infty$ (the latter meaning growth of order
$|\lambda|^{\omega_1+\omega_2}$). These orders are the parameters of the
corresponding generalized Cauchy estimates. They must be applied
to the final weighted components rather than to the quotient $g$
in isolation.

For the exponential theory, we record the growth assumptions required for
propagation.

\begin{prop}
\label{prop:exp-skewed-propagation}
Let $\omega_1,\omega_2\in\R$ and suppose $|f(\tau)|\le C\mathrm{M}(\tau)^N$.
Assume that the chosen harmonic extension yields globally
holomorphic weighted components $A,B$ satisfying the reflection
identity \eqref{eq:exp-skewed-component-identity}, the Floquet laws
\eqref{eq:exp-skewed-floquet}, and a bound
\[
 |A(\tau)|+|B(\tau)|\le C_0
 \bigl(1+(\im\tau)^{-K}\bigr),\qquad \tau\in\calD_\Theta,
\]
for some finite $K$, with the first component bounded and the second
component tending to zero at $\imag\infty$ after removal of the
respective Floquet exponentials. If the weighted even/odd
fly-catcher formulas bound each forcing term by
$C_1(\im\tau)^{-N}$ and have at most
$C_2(1+(\im\tau)^{-1})$ terms, then the two normalized periodic
components have polynomially bounded Fourier coefficients.
\end{prop}
\begin{proof}
The absolute values of the Floquet multipliers are one. Iterating
the assumed weighted formulas therefore bounds $A,B$ by a terminal
term of size $\Ordo(1+y^{-K})$ and at most
$\Ordo(y^{-1})$ forcing terms of size $\Ordo(y^{-N})$,
where $y=\im\tau$. This gives a polynomial bound on the vertical
strip. Removing the Floquet factors makes $A,B$ $2$-periodic.
Fourier coefficient extraction at height $y=(1+n)^{-1}$ gives
polynomial coefficient growth. The conditions at $\imag\infty$
select the required nonnegative modes and remove the reciprocal
zero mode.
\end{proof}

\subsection{The period condition and the range theorem for
$\omega_1+\omega_2>0$}

The unrestricted polynomial-growth existence assertion is false in
part of the natural parameter square. The relevant distinction is the
sign of $\omega_1+\omega_2$. When $\omega_1+\omega_2>0$, the quotient of
the boundary data by $\Phi_{\omega_1,\omega_2}$ decays at the odd cusps,
and the corresponding Cauchy splitting has a compatibility condition.

A period functional obstructs unrestricted exponentially skewed
representations when $\omega_1+\omega_2>0$.

\begin{prop}
\label{prop:exp-skewed-obstruction}
Suppose $0<\omega_1<1$, $-1<\omega_2\le0$, and $\omega_1+\omega_2>0$.
For a holomorphic function $f$ of polynomial growth in $\mathrm{M}$, define
\begin{equation}\label{eq:exp-skewed-period}
 \mathcal L_{\omega_1,\omega_2}(f):=\frac1{\pi\imag}
 \int_{\Te_+}
  \frac{f(\tau)}{\Phi_{\omega_1,\omega_2}(\tau)}
  \frac{\lambda'(\tau)}{1-\lambda(\tau)}
 \,\mathrm{d}\tau,
\end{equation}
where the upper unit semicircle $\Te_+$ is oriented from $-1$ to $1$.
The integral converges absolutely. If $f$ has an exponentially
skewed expansion \eqref{eq:exp-skewed-target} with polynomially
bounded coefficients, then
\[
 \mathcal L_{\omega_1,\omega_2}(f)=0.
\]
The condition is nontrivial. More precisely,
\begin{equation}\label{eq:exp-skewed-constant-period}
 \mathcal L_{\omega_1,\omega_2}(1)
 =\frac{2\Gamma(\omega_1+\omega_2)}{\Gamma(\omega_1)\Gamma(1+\omega_2)}>0.
\end{equation}
Consequently, for these parameters the constant function has no
expansion \eqref{eq:exp-skewed-target} with polynomially bounded
coefficients.
\end{prop}

\begin{proof}
At either endpoint $\tau=\pm1$ of $\Te_+$, put
$y=\im\tau$. The modular cusp estimates give
$|\lambda(\tau)|\asymp\exp(\pi/y)$ up to bounded
multiplicative factors, while
$\lambda'(\tau)/(1-\lambda(\tau))=\Ordo(y^{-2})$.
Consequently,
\[
 |\Phi_{\omega_1,\omega_2}(\tau)|^{-1}
 \le C\exp(-c/y),\qquad c>0,
\]
when $\omega_1+\omega_2>0$. This proves absolute convergence for polynomially
growing $f$.

Consider first a direct mode $\e^{\imag\pi(n+\omega_1)\tau}$, $n\ge0$.
The integrand of \eqref{eq:exp-skewed-period} is holomorphic
and $2$-periodic. Deform the semicircle to the horizontal segment
from $-1+\imag Y$ to $1+\imag Y$. The vertical sides cancel,
and the top integral tends to zero as $Y\to+\infty$, because
\[
 \Phi_{\omega_1,\omega_2}(\tau)\sim16^{\omega_1}\e^{\imag\pi \omega_1\tau},
 \qquad \frac{\lambda'(\tau)}{1-\lambda(\tau)}
 =\Ordo(\e^{\imag\pi\tau}).
\]
For a reciprocal mode $\e^{-\imag\pi(n+\omega_2)/\tau}$, $n\ge1$,
use $\sigma=-1/\tau$. Then
$\lambda(\tau)=1-\lambda(\sigma)$ and
$\Phi_{\omega_1,\omega_2}(\tau)=\Phi_{\omega_2,\omega_1}(\sigma)$. Up to the
orientation
sign, the transformed period integrand becomes
\[
 \frac{\e^{\imag\pi(n+\omega_2)\sigma}}{\Phi_{\omega_2,\omega_1}(\sigma)}
 \frac{\lambda'(\sigma)}{\lambda(\sigma)}
 \,\mathrm{d}\sigma.
\]
It is again holomorphic and $2$-periodic, and at
$\im\sigma\to+\infty$ it decays as
$\Ordo(\e^{-\pi n\im\sigma})$. Its integral therefore vanishes.

For coefficients bounded by a fixed power of $n$, the two Fourier
sums on $\Te_+$ grow at most polynomially in $1/y$. The exponential
decay of $\Phi_{\omega_1,\omega_2}^{-1}$ permits dominated convergence in the
period integral. Hence $\mathcal L_{\omega_1,\omega_2}$ annihilates their sum.

For $f=1$, the lambda coordinate maps the oriented semicircle to
the upward-oriented line $L=\{\re z=\tfrac12\}$, so
\[
 \mathcal L_{\omega_1,\omega_2}(1)=\frac1{\pi\imag}
  \int_L z^{-\omega_1}(1-z)^{-\omega_2-1}\,\mathrm{d}z.
\]
For $-1<\omega_2<0$, deforming $L$ to the two banks of the cut
$[1,+\infty)$ gives the beta integral
\[
 \mathcal L_{\omega_1,\omega_2}(1)
 =\frac{2\sin(\pi(1+\omega_2))}{\pi}
    \mathrm B(\omega_1+\omega_2,-\omega_2)
 =\frac{2\Gamma(\omega_1+\omega_2)}{\Gamma(\omega_1)\Gamma(1+\omega_2)}.
\]
When $\omega_2=0$, the same value follows by the residue at $z=1$,
or by taking $\omega_2\to0^-$. It is strictly positive, proving the
last assertion.
\end{proof}

The obstruction is already visible for the constant function.

\begin{rem}
At $\omega_1=\tfrac12$ and $\omega_2=0$, the necessary condition gives
$\mathcal L_{1/2,0}(f)=0$, whereas
$\mathcal L_{1/2,0}(1)=2$. Thus polynomial-growth existence
for every holomorphic input already fails for the constant
function. This does not contradict the subexponential-coefficient
existence theorem in \cite{BHM}.
\end{rem}

The corresponding existence argument uses a Cauchy splitting for
decaying boundary data.

\begin{lem}
\label{lem:exp-decaying-Cauchy}
Let $0<d<1$ and $N\ge0$. Suppose $F$ is holomorphic in a
fixed open strip about $L=\{\re z=\tfrac12\}$, with
\[
 |F(z)|\le C(1+|z|)^{-d}\log^N(2+|z|)
\]
uniformly in a smaller closed strip. Define the oriented Cauchy
transform
\[
 C(z)=\frac1{2\pi\imag}\int_L\frac{F(t)}{t-z}\,\mathrm dt,
 \qquad z\notin L.
\]
Write $C_\ell$ and $C_r$ for its branches to the left and right
of $L$. Then
\begin{equation}\label{eq:exp-decaying-Cauchy-bound}
 |C_\ell(z)|+|C_r(1-\bar z)|
 \le C'(1+|z|)^{-d}\log^{N+1}(2+|z|),
 \qquad \re z<\tfrac12,
\end{equation}
where each term is evaluated in its own half-plane. The estimate
is uniform up to the line, and both branches extend across compact
subarcs of $L$. Moreover,
\[
 C_\ell(t)-C_r(t)=F(t),\qquad t\in L.
\]
\end{lem}
\begin{proof}
Absolute convergence follows from $d>0$. For $R=2+|z|$ and
$R$ large, split $L$ into $|t|<R/2$, $R/2\le|t|\le2R$,
and $|t|>2R$. The first part is bounded by
\[
 \frac{C}{R}\int_0^{R/2}(1+t)^{-d}\log^N(2+t)\,\mathrm dt
 \le C'R^{-d}\log^N(2+R),
\]
since $d<1$. The last part has the same bound by integrating
$t^{-d-1}\log^N(2+t)$. On the middle part, the kernel is
integrable away from a fixed unit interval around the projection
of $z$ to $L$, with an additional factor $\log(2+R)$.
Within that interval, subtract the value of $F$ at its center.
Holomorphy in a fixed-width strip gives
$|F'(t)|\le CR^{-d}\log^N(2+R)$ there. The difference quotient
is uniformly integrable and the constant term has a uniformly
bounded symmetric Cauchy integral. This proves the bound uniformly
as $z$ approaches $L$. The same argument applies to the right
branch. The jump relation and analytic continuation across $L$
follow from the Cauchy formula and holomorphy of $F$ in the strip.
\end{proof}

We now obtain existence under the single compatibility condition.

\begin{thm}
\label{thm:exp-skewed-one-period-range}
Let
\[
 0<\omega_1<1,\qquad -1<\omega_2\le0,\qquad 0<d:=\omega_1+\omega_2<1,
\]
and let $f\in\operatorname{Hol}(\Hyp)$ satisfy
$|f(\tau)|\le C\mathrm{M}(\tau)^N$ for an integer $N\ge2$.
Then the following are equivalent.
\begin{enumerate}
\item The period $\mathcal L_{\omega_1,\omega_2}(f)$ defined in
\eqref{eq:exp-skewed-period} vanishes.
\item The function $f$ admits an expansion
\eqref{eq:exp-skewed-target} with polynomially bounded coefficients.
\end{enumerate}
If the period vanishes, the coefficients can be chosen with
\begin{equation}\label{eq:exp-one-period-coeff-bound}
 |a_n|+|b_n|=\Ordo\bigl((1+n)^{N+1}\bigr).
\end{equation}
The expansion converges locally uniformly on $\Hyp$.
\end{thm}
\begin{proof}
Necessity was proved in Proposition~\ref{prop:exp-skewed-obstruction}.
We prove sufficiency.

Put $g=f/\Phi_{\omega_1,\omega_2}$, and transfer its boundary values on the
upper unit semicircle $\Te_+$ to the oriented line
$L=\{\re z=\tfrac12\}$ by
\[
 F(z)=g(\lambda^{-1}(z)).
\]
The inverse lambda map is holomorphic in a fixed strip about $L$.
The uniform odd-cusp formulas, as in the proof of
Lemma~\ref{lem:power-positive-first-cell}, imply at both ends of this strip,
\[
 \mathrm{M}(\lambda^{-1}(z))\asymp\log|z|,
 \qquad
 |\Phi_{\omega_1,\omega_2}(\lambda^{-1}(z))|\asymp |z|^{\omega_1+\omega_2}.
\]
Thus
\begin{equation}\label{eq:exp-one-period-F-bound}
 |F(z)|\le C(1+|z|)^{-d}\log^N(2+|z|)
\end{equation}
uniformly in a smaller strip. There are no singularities on its
bounded portion. Let $C_\ell,C_r$ be the ordinary Cauchy branches
from Lemma~\ref{lem:exp-decaying-Cauchy}.
By the lambda differential identity,
\[
 \mathcal L_{\omega_1,\omega_2}(f)
 =\frac1{\pi\imag}\int_L\frac{F(t)}{1-t}\,\mathrm dt
 =-2C_r(1).
\]
Our compatibility condition is therefore exactly $C_r(1)=0$.

On $\calD_\Theta$ take the harmonic initial datum
\begin{equation}\label{eq:exp-one-period-h0}
 h_0(\tau)=C_\ell(\lambda(\tau))
              -C_r(1-\overline{\lambda(\tau)}).
\end{equation}
The jump relation shows that $h_0=g$ on $\Te_+$.
The $2$-periodicity of $\lambda$ provides matching values and
normal derivatives on the vertical sides of $\calD_\Theta$.
The Cauchy branches are holomorphic at $0$ and $1$, so $h_0$
is bounded at $\imag\tau\to+\infty$.
Consequently, the harmonic-extension algorithm of
\cite[Subsection~8.2]{BHM} produces a global $2$-periodic
harmonic function $h=u+v$ on $\Hyp$, with $u$ holomorphic and
$v$ conjugate-holomorphic, such that
\[
 g(\tau)=u(\tau)+v(1/\bar\tau).
\]
Choose the additive decomposition constants so that on
$\calD_\Theta$ the two pieces agree with
$C_\ell\circ\lambda$ and $-C_r(1-\bar\lambda)$.
To see that the components are individually $2$-periodic,
consider first the high half-plane, where $\lambda(\tau)$ is close
to $0$. There the two Cauchy pullbacks are defined on an open
$2$-periodic region and are themselves $2$-periodic, because
$\lambda(\tau+2)=\lambda(\tau)$. They agree with $u,v$ there,
up to the fixed opposite additive constants. The periodicity
differences for $u$ and $v$ therefore vanish on an open set and,
by holomorphic and conjugate-holomorphic continuation, throughout
$\Hyp$. This also fixes the componentwise periodicity that does
not follow merely from periodicity of $h=u+v$.

Define the holomorphic and conjugate-holomorphic weighted pieces
\[
 U(\tau)=\Phi_{\omega_1,\omega_2}(\tau)u(\tau),\qquad
 V(\tau)=\overline{\Phi_{\omega_2,\omega_1}(\tau)}v(\tau).
\]
The fractional-power branches are fixed by the real normalizations
at $\tau=\imag$ and the theta/lambda reflection symmetries.
In particular,
$\overline{\Phi_{\omega_2,\omega_1}(1/\bar\tau)}=\Phi_{\omega_1,\omega_2}(\tau)$.
Writing $S^*\tau=1/\bar\tau$, we obtain
\begin{equation}\label{eq:exp-one-period-reflection}
 f(\tau)=U(\tau)+V(S^*\tau),
 \qquad
 U(\tau+2)=\e^{2\pi\imag \omega_1}U(\tau),
 \qquad
 V(\tau+2)=\e^{-2\pi\imag \omega_2}V(\tau).
\end{equation}
At the odd cusps of $\calD_\Theta$ both
$|\Phi_{\omega_1,\omega_2}|$ and $|\Phi_{\omega_2,\omega_1}|$ are comparable to
$|\lambda|^d$. The Cauchy decay
\eqref{eq:exp-decaying-Cauchy-bound} therefore gives
\begin{equation}\label{eq:exp-one-period-cell-bound}
 |U(\tau)|+|V(\tau)|
 \le C\bigl(1+(\im\tau)^{-N-1}\bigr),
 \qquad \tau\in\calD_\Theta.
\end{equation}
At the cusp $\imag\tau\to+\infty$, we have
$\lambda(\tau)=16\e^{\imag\pi\tau}+\Ordo(\e^{2\imag\pi\tau})$.
The condition $C_r(1)=0$ gives
\[
 U(\imag y)=\Ordo(\e^{-\pi\omega_1 y}),\qquad
 V(\imag y)=\Ordo(\e^{-\pi(1+\omega_2)y}),
 \qquad y\to+\infty.
\]
Indeed, $C_r(1-\bar\lambda(\tau))=\Ordo(\bar\lambda(\tau))$
by holomorphy at $1$, while
$\Phi_{\omega_2,\omega_1}(\tau)=\Ordo(\lambda(\tau)^{\omega_2})$
at the upper cusp. Thus the reciprocal component begins at
frequency $1+\omega_2>0$: its normalized Fourier series has no
zeroth mode.

For completeness, the exact one-step weighted fly-catcher relations
are particularly simple. If $\tau\in\D_+$ and
$G\tau=\Ttrans^{2k}\circ S^*(\tau)$ is the next iterate, then
\begin{equation}\label{eq:exp-one-period-flycatcher}
 \begin{split}
 U(\tau)&=f(\tau)-\e^{2\pi\imag \omega_2 k}V(G\tau),\\
 V(\tau)&=f(S^*\tau)-\e^{-2\pi\imag \omega_1 k}U(G\tau).
 \end{split}
\end{equation}
These follow from \eqref{eq:exp-one-period-reflection} and the
Floquet laws. The phase factors have modulus one.
Along an active orbit $\tau_j=x_j+\imag y_j$ with
$0<y_0\le1$, reduction modulo $2$ gives $|x_j|\le1$.
Whenever the next reflection step occurs in the unit half-disk,
its height satisfies
\[
 y_{j+1}=\frac{y_j}{|\tau_j|^2},
 \qquad y_j\le y_{j+1}\le\frac1{y_j}.
\]
It follows that $y_0\le y_j\le y_0^{-1}$ and hence
\[
 \mathrm{M}(\tau_j)=\mathrm{M}(S^*\tau_j)
 \le 2/y_0.
\]
The stopping time is $\Ordo(1+y_0^{-1})$ by
\cite[Remark~8.4.2]{BHM}. Iterating
\eqref{eq:exp-one-period-flycatcher}, then using
\eqref{eq:exp-one-period-cell-bound} at the terminal point,
gives for $0<y\le1$
\[
 |U(x+\imag y)|+|V(x+\imag y)|
 \le C\bigl(1+y^{-N-1}\bigr).
\]

Finally, the normalized components
$\e^{-\imag\pi \omega_1\tau}U(\tau)$ and
$\e^{\imag\pi \omega_2\bar\tau}V(\tau)$ are $2$-periodic and
bounded at $\imag\tau\to+\infty$. The second tends to zero
there by the preceding cusp estimate. Their Fourier series
therefore contain respectively the modes $n\ge0$ and $n\ge1$.
Cauchy's Fourier coefficient formula on the line
$\im\tau=(1+n)^{-1}$ gives
\eqref{eq:exp-one-period-coeff-bound}.
Taking $B(\tau)=V(-\bar\tau)$ turns its conjugate Fourier
series into a holomorphic series with frequencies $n+\omega_2$.
The identity in \eqref{eq:exp-one-period-reflection}
then becomes the required expansion
\eqref{eq:exp-skewed-target}. Its convergence is locally uniform.
\end{proof}

The resulting range has codimension one and an additional constant mode.

\begin{cor}
\label{cor:exp-skewed-codimension-one}
Under the hypotheses on $\omega_1,\omega_2$ of
Theorem~\ref{thm:exp-skewed-one-period-range}, the range of the
polynomial-coefficient exponential-skewing representation has
codimension one in the polynomial-growth holomorphic class.
Every polynomial-growth $f$ has an expansion
\[
 f(\tau)=c+a_0\e^{\imag\pi \omega_1\tau}
 +\sum_{n\ge1}a_n\e^{\imag\pi(n+\omega_1)\tau}
 +\sum_{n\ge1}b_n\e^{-\imag\pi(n+\omega_2)/\tau}
\]
with polynomially bounded coefficients, where
\[
 c=\frac{\mathcal L_{\omega_1,\omega_2}(f)}{\mathcal L_{\omega_1,\omega_2}(1)}.
\]
In particular, the additional unshifted constant is unnecessary
precisely when the compatibility condition holds.
The shifted series with polynomial coefficients all have polynomial
$\mathrm{M}$-growth, since $n+\omega_1\ge0$ and $n+\omega_2>0$.
\end{cor}
\begin{proof}
Proposition~\ref{prop:exp-skewed-obstruction} gives
$\mathcal L_{\omega_1,\omega_2}(1)\ne0$. Apply
Theorem~\ref{thm:exp-skewed-one-period-range} to $f-c$.
\end{proof}

\subsection{The lower triangle and the diagonal}

For $\omega_1+\omega_2\le0$ a regularized Cauchy transform provides exactly the
freedom to remove the unwanted reciprocal constant. The borderline
case $\omega_1+\omega_2=0$ is included in the same argument, at the
expense of a logarithmic growth allowance.

For $\omega_1+\omega_2\le0$, one subtraction suffices in the Cauchy splitting.

\begin{lem}
\label{lem:exp-one-subtraction}
Let $0\le\alpha<1$, $Q\ge0$, and suppose $F$ is holomorphic
in a fixed open strip containing the oriented line
$L=\{\re z=\tfrac12\}$. Assume that in a smaller closed strip
\[
 |F(z)|\le C(1+|z|)^\alpha\log^Q(2+|z|).
\]
Then the absolutely convergent transform
\begin{equation}\label{eq:exp-subtracted-transform}
 C(z)=\frac1{2\pi\imag}\int_L F(t)
 \left(\frac1{t-z}-\frac1t\right)\,\mathrm dt,
 \qquad z\notin L,
\end{equation}
has left and right branches $C_\ell,C_r$ satisfying
\[
 C_\ell(t)-C_r(t)=F(t),\qquad t\in L,
\]
and
\begin{equation}\label{eq:exp-subtracted-bound}
 |C_\ell(z)|\le C'(1+|z|)^\alpha\log^{Q+1}(2+|z|)
 \quad(\re z<\tfrac12),
\end{equation}
with the analogous estimate for $C_r$ in $\re z>\tfrac12$.
The bounds are uniform up to $L$, and the branches continue
holomorphically through compact subarcs of $L$.
One may simultaneously subtract the same constant from both
branches without changing their jump or their estimates.
\end{lem}
\begin{proof}
The line $L$ stays a positive distance from $0$, and
\[
 \frac1{t-z}-\frac1t=\frac{z}{t(t-z)}.
\]
For fixed $z$, the integrand is
$\Ordo(|t|^{\alpha-2}\log^Q(2+|t|))$ at infinity, which
is integrable because $\alpha<1$. The subtraction term is
holomorphic across $L$, so the usual Cauchy jump is $F$.

For $R=2+|z|$ split $L$ into $|t|<R/2$,
$R/2\le|t|\le2R$, and $|t|>2R$.
The first region contributes at most
\[
 C\int_{L\cap\{|t|<R/2\}}
 \frac{|F(t)|}{|t|}\,|\mathrm dt|
 +\frac C R\int_{L\cap\{|t|<R/2\}}|F(t)|\,|\mathrm dt|
 \le C'R^\alpha\log^{Q+1}(2+R).
\]
For $\alpha=0$ the extra logarithm controls the first integral.
The region $|t|>2R$ contributes at most
\[
 CR\int_{2R}^\infty t^{\alpha-2}\log^Q(2+t)\,\mathrm dt
 \le C'R^\alpha\log^Q(2+R).
\]
In the middle region the subtracted term is controlled by the
same majorant. Outside a fixed-length interval centered at the
projection of $z$ onto $L$, integration of $|t-z|^{-1}$ costs at
most $\Ordo(\log(2+R))$. On that interval, subtract the
value of $F$ at its center. The fixed-strip derivative estimate
$|F'(t)|\le CR^\alpha\log^Q(2+R)$ makes the difference quotient
uniformly integrable, and the Cauchy integral of the constant
term over the symmetric interval is bounded independently of
the distance from $z$ to $L$. The bounded-$z$ region follows
by the same local argument. Analytic continuation across $L$
follows from the jump relation and holomorphy of $F$ in the strip.
The estimates remain valid after subtracting a constant.
\end{proof}

We turn to unrestricted existence in the lower triangle $\omega_1+\omega_2\le0$.

\begin{thm}
\label{thm:exp-skewed-lower-triangle}
Let
\[
 0\le \omega_1<1,\qquad -1<\omega_2\le0,\qquad -1<\omega_1+\omega_2\le0.
\]
Suppose $f\in\operatorname{Hol}(\Hyp)$ satisfies
$|f(\tau)|\le C\mathrm{M}(\tau)^N$, for an integer $N\ge2$.
Then there exist coefficients $a_0,a_n,b_n$ with
\begin{equation}\label{eq:exp-lower-expansion}
 f(\tau)=a_0\e^{\imag\pi \omega_1\tau}
 +\sum_{n\ge1}a_n\e^{\imag\pi(n+\omega_1)\tau}
 +\sum_{n\ge1}b_n\e^{-\imag\pi(n+\omega_2)/\tau},
\end{equation}
locally uniformly on $\Hyp$, and
\begin{equation}\label{eq:exp-lower-coeff-bound}
 |a_n|+|b_n|=\Ordo((1+n)^{N+1}).
\end{equation}
No period condition is required. This includes the diagonal
$\omega_1+\omega_2=0$, including its endpoint $(\omega_1,\omega_2)=(0,0)$.
\end{thm}
\begin{proof}
Put $d=\omega_1+\omega_2$, $\alpha=-d\in[0,1)$, and $g=f/\Phi_{\omega_1,\omega_2}$.
On the upper unit semicircle use the lambda coordinate and set
$F(z)=g(\lambda^{-1}(z))$. The uniform odd-cusp estimates proved in the
same strip
geometry as Lemma~\ref{lem:power-positive-first-cell} show that
\begin{equation}\label{eq:exp-lower-F}
 |F(z)|\le C(1+|z|)^\alpha\log^N(2+|z|).
\end{equation}
Apply Lemma~\ref{lem:exp-one-subtraction} with $Q=N$.
Write $c=C_r(1)$ and replace both Cauchy branches by
\[
 \widetilde C_\ell=C_\ell-c,\qquad
 \widetilde C_r=C_r-c.
\]
Their jump is still $F$ and $\widetilde C_r(1)=0$.
The additional constant is harmless in
\eqref{eq:exp-subtracted-bound}. On the theta fundamental cell
put
\[
 h_0(\tau)=\widetilde C_\ell(\lambda(\tau))
       -\widetilde C_r(1-\overline{\lambda(\tau)}).
\]
The jump gives $h_0=g$ on the upper unit semicircle.
The periodicity of $\lambda$ gives matching values and normal
derivatives on the vertical sides. Both Cauchy branches are
regular at $0$ and $1$, so $h_0$ remains bounded at
$\im\tau\to\infty$. The harmonic extension and Schwarz reflection
of \cite[Subsection~8.2]{BHM} therefore give a global
$2$-periodic harmonic function $h=u+v$ with
\[
 g(\tau)=u(\tau)+v(1/\bar\tau),
\]
where $u$ is holomorphic, $v$ is conjugate-holomorphic, and both
components are individually $2$-periodic. On the initial cell,
$u=\widetilde C_\ell\circ\lambda$ and
$v=-\widetilde C_r(1-\bar\lambda)$. For completeness,
componentwise periodicity follows from the initial Cauchy formulas
on the high half-plane: since $\lambda(\tau+2)=\lambda(\tau)$,
each component has zero period difference there. The identity
theorem then extends this property to all of $\Hyp$; periodicity
of the harmonic sum alone would not suffice.

Fix the fractional-power branches by their values on the imaginary
axis and define
\[
 U=\Phi_{\omega_1,\omega_2}u,\qquad V=\overline{\Phi_{\omega_2,\omega_1}}v.
\]
The inversion-reflection identity for these branches yields
\[
 f(\tau)=U(\tau)+V(1/\bar\tau).
\]
As in \eqref{eq:exp-one-period-reflection}, the two weighted
components are Floquet-periodic with multipliers
$\e^{2\pi\imag \omega_1}$ and $\e^{-2\pi\imag \omega_2}$, respectively.

Near either odd cusp, the multiplier modulus obeys
\[
 |\Phi_{\omega_1,\omega_2}(\tau)|+|\Phi_{\omega_2,\omega_1}(\tau)|
 \asymp |\lambda(\tau)|^d=|\lambda(\tau)|^{-\alpha}.
\]
Multiplication of \eqref{eq:exp-subtracted-bound} by this weight
cancels the algebraic power, leaving at most
$\log^{N+1}(2+|\lambda(\tau)|)$.
Consequently
\begin{equation}\label{eq:exp-lower-first-cell}
 |U(\tau)|+|V(\tau)|
 \le C(1+(\im\tau)^{-N-1}),\qquad \tau\in\calD_\Theta.
\end{equation}
The additive constant does not worsen the estimate because $d\le0$.
At $\im\tau\to\infty$, the condition
$\widetilde C_r(1)=0$ gives
\[
 U(\imag y)=\Ordo(\e^{-\pi\omega_1 y}),\qquad
 V(\imag y)=\Ordo(\e^{-\pi(1+\omega_2)y}).
\]
For $\omega_1=0$ the first expression is understood as boundedness.
Since $1+\omega_2>0$, the normalized reciprocal Floquet component has
zero constant term.

The weighted fly-catcher relations
\eqref{eq:exp-one-period-flycatcher} hold without change.
The translation multipliers have modulus one, each forcing term
is $\Ordo(y^{-N})$, and the stopping time is
$\Ordo(1+y^{-1})$. The terminal term is estimated by
\eqref{eq:exp-lower-first-cell}. This gives
\[
 |U(x+\imag y)|+|V(x+\imag y)|
 \le C(1+y^{-N-1}),\qquad 0<y\le1.
\]
Normalize by the Floquet exponentials
$\e^{-\imag\pi \omega_1\tau}$ and
$\e^{\imag\pi \omega_2\bar\tau}$, respectively.
The resulting periodic holomorphic and conjugate-holomorphic
components have no negative Fourier modes, and the reciprocal one
has no zero mode. Their horizontal Fourier coefficient integrals
at height $y=(1+n)^{-1}$ prove
\eqref{eq:exp-lower-coeff-bound}, while the weighted Schwarz
identity gives \eqref{eq:exp-lower-expansion}.
\end{proof}

The two triangular results determine the range throughout the fundamental
parameter square.

\begin{cor}
\label{cor:exp-fundamental-square-range}
In the natural square $0\le \omega_1<1$, $-1<\omega_2\le0$, the
polynomial-growth range is unrestricted for $\omega_1+\omega_2\le0$.
For $\omega_1+\omega_2>0$ it is the hyperplane annihilated by the period
functional $\mathcal L_{\omega_1,\omega_2}$ of \eqref{eq:exp-skewed-period}.
Hence the range codimension is $0$ on and below the diagonal,
and $1$ above it.
\end{cor}
\begin{proof}
Combine Theorem~\ref{thm:exp-skewed-lower-triangle} with
Theorem~\ref{thm:exp-skewed-one-period-range} and
Proposition~\ref{prop:exp-skewed-obstruction}.
\end{proof}

\begin{figure}[htbp]
\centering
\includegraphics[width=0.91\linewidth]{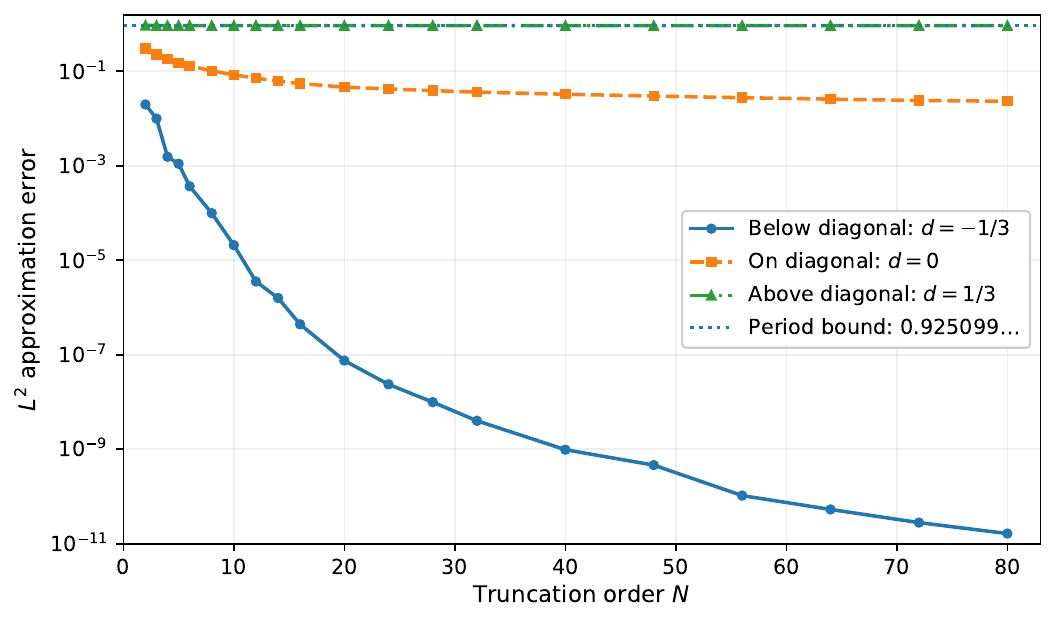}
\caption{Least-squares approximation of $1$ on the upper unit
semicircle by truncated exponentially skewed holomorphic HFS.
The parameters are $(\frac13,-\frac23)$ (below the diagonal),
$(\frac12,-\frac12)$ (on the diagonal), and
$(\frac23,-\frac13)$ (above the diagonal).
The dotted line is the period-functional $L^2$ lower bound
$0.925099\ldots$ for the last pair. Errors were checked using an
independent quadrature grid.}
\label{fig:exp-obstruction-numerics}
\end{figure}

The one-period obstruction has a direct numerical manifestation. We
approximate $f=1$ by truncating \eqref{eq:exp-skewed-target} to
$0\le n\le N$ in the direct family and $1\le n\le N$ in the
reciprocal family. The least-squares error is measured on
$\Te_+=\{\e^{\imag\theta}:0<\theta<\pi\}$ in
$L^2(\mathrm d\theta/\pi)$. Figure~\ref{fig:exp-obstruction-numerics}
compares three parameter pairs with $\omega_1+\omega_2<0$, $=0$,
and $>0$, respectively. For the upper-triangle example
$(\omega_1,\omega_2)=(\tfrac23,-\tfrac13)$, every finite
sum $p_N$ has $\mathcal L_{\omega_1,\omega_2}(p_N)=0$.
The Cauchy-Schwarz inequality and \eqref{eq:exp-skewed-constant-period}
therefore give the rigorous bound
\[
 \|1-p_N\|_{L^2(\Te_+,\mathrm d\theta/\pi)}
 \ge
 \frac{|\mathcal L_{\frac23,-\frac13}(1)|}
 {\|\mathcal L_{\frac23,-\frac13}\|_{(L^2)^*}}
 \approx 0.92510.
\]
The truncated least-squares error approaches this bound. For the two
other parameter pairs the computed errors decrease, more slowly on
the diagonal than below it. These are finite-dimensional $L^2$
computations, not estimates of polynomial coefficient growth.
In particular, the very small errors for large $N$ should not be
interpreted as asymptotic rates without further conditioning analysis.

\subsection{Holomorphic uniqueness and the full harmonic lattice cross}

The two missing semi-axes may be adjoined to the holomorphic
exponentially skewed series. In the interior of the natural square,
the complementary shifts are
\[
 (\omega_1^*,\omega_2^*)=(1-\omega_1,-1-\omega_2),\qquad
 \omega_1^*+\omega_2^*=-(\omega_1+\omega_2).
\]
We first establish uniqueness for the holomorphic half without
relying on the exceptional-polynomial classification.

The holomorphic representation is unique throughout the natural
half-open parameter square.

\begin{thm}
\label{thm:exp-holomorphic-kernel}
Let $0\le\omega_1<1$ and $-1<\omega_2\le0$. Suppose
\[
 A(\tau)=\sum_{n\ge0}a_n\e^{\pi\imag(n+\omega_1)\tau},
 \qquad
 B(\tau)=\sum_{n\ge1}b_n\e^{\pi\imag(n+\omega_2)\tau}
\]
have polynomially bounded coefficients. If
\[
 A(\tau)+B(-1/\tau)=0,\qquad \tau\in\Hyp,
\]
then $A=B=0$. Thus the polynomial-growth holomorphic
exponentially skewed representation has a trivial kernel
throughout the half-open square.
\end{thm}
\begin{proof}
Let $\Phi_{\omega_1,\omega_2}=\lambda^{\omega_1}(1-\lambda)^{\omega_2}$, with the
branches fixed by \eqref{eq:exp-skewed-multiplier-laws}, and put
\[
 Q(\lambda(\tau))=\frac{A(\tau)}{\Phi_{\omega_1,\omega_2}(\tau)}.
\]
The quotient on the right is invariant under $\tau\mapsto\tau+2$.
The homogeneous identity and the inversion law give
\[
 Q(\lambda(-1/\tau))
 =-\frac{B(\tau)}{\Phi_{\omega_2,\omega_1}(\tau)},
\]
which is also $2$-periodic in $\tau$. The function on $\Hyp$
therefore is invariant under both $T^2$ and $ST^2S$, hence under
$\Gamma(2)$. Since $\lambda$ uniformizes
$\Hyp/\Gamma(2)\simeq\C\setminus\{0,1\}$, this defines a
single-valued holomorphic function $Q$ on the twice-punctured plane.

Write $q=\e^{\pi\imag\tau}$. At $\tau=\imag\infty$,
\[
 \lambda(\tau)=16q+\Ordo(q^2),\qquad
 \Phi_{\omega_1,\omega_2}(\tau)=16^{\omega_1} q^{\omega_1}(1+\Ordo(q)).
\]
The Fourier expansion of $A$ shows that $Q$ extends
holomorphically across $\lambda=0$. Similarly,
\[
 -\frac{B(\tau)}{\Phi_{\omega_2,\omega_1}(\tau)}=\Ordo(q)
 \quad(\im\tau\to+\infty),
\]
so $Q$ extends across $\lambda=1$ and $Q(1)=0$.

It remains to control the cusp $\lambda=\infty$.
Set $d=\omega_1+\omega_2\in(-1,1)$. Polynomial coefficient bounds imply
$|A(\tau)|\le C(\im\tau)^{-M}$ for $0<\im\tau\le1$,
with some finite $M$. Near the odd cusp, choose the standard
$\Gamma(2)$ cusp representative
\[
 \tau=1-\frac1w,\qquad |\re w|\le1,\qquad
 Y=\im w\to+\infty.
\]
The modular transformations give
\[
 \lambda(1-1/w)=1-\frac1{\lambda(w)},\qquad
 \im\tau=\frac{Y}{(\re w)^2+Y^2}.
\]
Since $\lambda(w)=16\e^{\pi\imag w}
(1+\Ordo(\e^{-\pi Y}))$ uniformly for $|\re w|\le1$,
we obtain $\im\tau\asymp Y^{-1}$,
$|\lambda(\tau)|\asymp\e^{\pi Y}$, and
$|\Phi_{\omega_1,\omega_2}(\tau)|\asymp|\lambda(\tau)|^d$.
By $\Gamma(2)$ invariance, the resulting estimate holds
uniformly around the puncture at infinity:
\[
 |Q(z)|\le C|z|^{-d}(\log|z|)^M,
 \qquad |z|\gg1.
\]
Since $-d<1$, Cauchy's integral estimate implies that the
entire function $Q$ has vanishing derivative. Hence $Q$ is a
constant, and $Q(1)=0$ makes it identically zero. The two
Fourier expansions are then zero, proving the assertion.
\end{proof}

For the full lattice cross, write
\begin{equation}\label{eq:exp-full-cross}
\begin{split}
 H(\tau)={}&\sum_{n\ge0}a_n\e^{\pi\imag(n+\omega_1)\tau}
 +\sum_{n\ge1}b_n\e^{-\pi\imag(n+\omega_2)/\tau}\\
&+\sum_{n\le-1}a_n\e^{\pi\imag(n+\omega_1)\bar\tau}
 +\sum_{n\le0}b_n\e^{-\pi\imag(n+\omega_2)/\bar\tau}.
\end{split}
\end{equation}
The last two sums are the complex conjugate of a holomorphic
exponentially skewed series with shifts $(\omega_1^*,\omega_2^*)$.
Indeed, the reindexings $n\mapsto-n-1$ in the direct series
and $n\mapsto1-n$ in the reciprocal series give precisely
$1-\omega_1$ and $-1-\omega_2$.

The complementary holomorphic and antiholomorphic halves yield the
full-cross classification.

\begin{cor}
\label{cor:exp-harmonic-full-cross}
Let $0<\omega_1<1$ and $-1<\omega_2<0$.
Every complex-valued harmonic function on $\Hyp$ whose
holomorphic and conjugate-holomorphic components have polynomial
$\mathrm{M}$-growth admits a full-cross representation
\eqref{eq:exp-full-cross} with polynomially bounded coefficients.
The space of homogeneous full-cross representations has complex
dimension
\[
 \dim\ker T^{\mathrm{harm}}_{\omega_1,\omega_2}=
 \begin{cases}
  0,&\omega_1+\omega_2\ne0,\\
  1,&\omega_1+\omega_2=0.
 \end{cases}
\]
In particular, there is no exceptional diagonal for existence.
On the diagonal, fixing the value of the holomorphic summand
at $\tau=\imag$ removes the one-dimensional nonuniqueness.
\end{cor}
\begin{proof}
Write $H=f+\overline g$ with $f,g$ holomorphic of
polynomial growth. Their respective shift parameters are
$(\omega_1,\omega_2)$ and $(\omega_1^*,\omega_2^*)$, whose sums are opposite.
If $d=\omega_1+\omega_2>0$, the first range theorem permits $f-c$ when
\[
 c=\frac{\mathcal L_{\omega_1,\omega_2}(f)}{\mathcal L_{\omega_1,\omega_2}(1)}.
\]
The companion function $g+\bar c$ lies in the unrestricted
lower-triangle range. The case $d<0$ is symmetric, and on the
diagonal both holomorphic ranges are unrestricted. This proves
existence.

If a full-cross representation is zero, its holomorphic and
antiholomorphic sums must be opposite constants, say
$f=c$ and $g=-\bar c$. By
Theorem~\ref{thm:exp-holomorphic-kernel}, the coefficients of
each constant, whenever representable, are unique.
For $d>0$, the first period obstruction satisfies
$\mathcal L_{\omega_1,\omega_2}(1)\ne0$, hence $c=0$.
For $d<0$, the dual parameter sum is positive, giving the same
conclusion. For $d=0$, both holomorphic ranges contain the
constant function by the lower-triangle theorem, and their
unique constant representations can be subtracted to obtain a
nonzero one-dimensional family of homogeneous full-cross
expansions. This proves the kernel formula.
\end{proof}

Boundary parameter values require a separate algebraic completion of the
full cross.

\begin{prop}
\label{prop:exp-full-cross-boundary}
Corollary~\ref{cor:exp-harmonic-full-cross}
extends to the boundary parameters $\omega_1=0$ and $\omega_2=0$ of the
half-open square
\[
 0\le \omega_1<1,\qquad -1<\omega_2\le0,
\]
using exactly the indexing in \eqref{eq:exp-full-cross}.
Every harmonic function with polynomial-growth holomorphic and
conjugate-holomorphic parts has a full-cross expansion with
polynomially bounded coefficients. Its homogeneous coefficient
space has dimension
\[
 \dim\ker T^{\mathrm{harm}}_{\omega_1,\omega_2}
 =\begin{cases}
 1,&\omega_1+\omega_2=0,\\
 0,&\omega_1+\omega_2\ne0.
 \end{cases}
\]
In particular, the boundary point $(0,0)$ carries the ordinary
one-dimensional constant ambiguity.
\end{prop}
\begin{proof}
Holomorphic uniqueness on these boundary edges follows from
Theorem~\ref{thm:exp-holomorphic-kernel}. We explain the
frequency bookkeeping specific to the full cross. Conjugation
of the two negative semi-axis series gives direct frequencies $k+1-\omega_1$
and reciprocal frequencies $k-\omega_2$, for $k\ge0$.  In the
interior these are the complementary shifts
$(\omega_1^*,\omega_2^*)=(1-\omega_1,-1-\omega_2)$ with their standard indices.

Suppose first that $\omega_1=0$ and $-1<\omega_2<0$.  The positive
holomorphic half is the unrestricted and unique space with
parameters $(0,\omega_2)$.  After conjugation, the negative half is the
standard holomorphic family with parameters $(0,-1-\omega_2)$,
\emph{except} that the direct zeroth coefficient is required to
vanish: its direct frequencies are $1,2,\ldots$, rather than
$0,1,\ldots$.  By the lower-triangle existence theorem this
standard family represents every polynomial-growth holomorphic
function, and by homogeneous uniqueness its coefficients are
unique.  Deleting the direct zeroth mode thus gives a codimension-one
subspace: the obstruction is the zeroth direct Fourier coefficient
in the unique standard representation. The constant function $1$
has that coefficient equal to $1$ and all others zero, so the
obstruction does not annihilate constants.  The freedom to
move a constant between the two harmonic summands therefore ensures
full-cross existence and forces homogeneous uniqueness.

Next, suppose $0<\omega_1<1$ and $\omega_2=0$.  The positive half has
parameters $(\omega_1,0)$ and codimension one.  The conjugate of the
negative half consists of the standard family with parameters
$(1-\omega_1,0)$, together with an \emph{additional reciprocal zeroth
mode}, namely the constant function $1$.  The standard family
has codimension one, and the constant has nonzero period
$\mathcal L_{1-\omega_1,0}(1)$. Hence adjoining that reciprocal
zeroth mode makes the negative half surjective. It also preserves
uniqueness: a relation involving this mode, followed by application
of the period functional, forces its coefficient to vanish.
Again the constant ambiguity in harmonic decomposition enforces the
one condition on the positive half, and the homogeneous full-cross
kernel is trivial.

Finally, at $(\omega_1,\omega_2)=(0,0)$ the positive half is the ordinary
holomorphic HFS, including its direct zeroth mode.  Its complement
is the same uniquely representing ordinary HFS, with the direct
zeroth mode transferred to the reciprocal zeroth position.  Both
halves represent constants, and homogeneous uniqueness within
each half shows that their cancellation produces exactly one
complex dimension of homogeneous full-cross expansions.
\end{proof}

The boundary completion relies on the previously established analytic inputs.

\begin{rem}
The boundary argument is algebraic once the two triangular
holomorphic range theorems and homogeneous uniqueness are available.
It does not independently prove the analytic Cauchy-splitting
estimates or the global harmonic-reflection construction used by
those range theorems.
\end{rem}

\subsection{Dual coefficient functionals and Klein-Gordon interpolation}
\label{subsec:dual-interpolation-kg}

The range and kernel classifications have a direct consequence
for the interpolation functions $A_n$ and $B_n$ of
\cite[Subsections~3.3 and~4.2]{BHM}. The distinction between
compatibility conditions and nonuniqueness is particularly
transparent when the representation map is transposed.

The following is an algebraic consequence of the power-skewed
classification. We write $\Jop_\beta^\vee$ for the transpose on
full algebraic dual spaces, with no topology asserted.

\begin{cor}\label{cor:dual-power-interpolation}
On the polynomial-growth spaces, or on the corresponding
zero-type square-root growth spaces, the power-skewed map
$\Jop_\beta$ has transpose $\Jop_\beta^\vee$ satisfying
\[
 \dim\ker \Jop_\beta^\vee
    =\max\!\left\{0,-\left\lfloor\frac\beta2\right\rfloor\right\},
 \qquad
 \dim\operatorname{coker}\Jop_\beta^\vee
    =\max\!\left\{0,\left\lfloor\frac\beta2\right\rfloor\right\}.
\]
For $\beta<0$, the coefficient functionals are uniquely
determined on $\operatorname{Ran}\Jop_\beta$. Each admits linear
extensions to the whole target space, and any two extensions
differ by a linear combination of the period functionals
$\mathcal P_{s,j}$, $1\le j\le\lceil-\beta/2\rceil$.
For exponential skewing in the holomorphic system, the analogous
extension ambiguity is one-dimensional above
$\omega_1+\omega_2=0$ and vanishes on and below the diagonal.
\end{cor}

\begin{proof}
For a linear map $T$ between complex vector spaces, its
algebraic transpose satisfies
$\ker T^\vee=(\operatorname{Ran}T)^\perp$ and
$\operatorname{coker}T^\vee\simeq(\ker T)^\vee$.
Apply the power-skewed kernel and range theorems, and
Corollary~\ref{cor:power-square-root-zero-type} for the larger
class. If $\beta<0$, injectivity gives a coefficient functional
on the range. Linear extension is possible, and the difference
of any two extensions annihilates that range. The annihilator
is precisely the span of the independent periods. The
exponential assertion follows in the same fashion from
Corollary~\ref{cor:exp-fundamental-square-range} and
holomorphic uniqueness.
\end{proof}

To see the connection with the Klein-Gordon equation, recall
the spectral representation
\[
 u(x,y)=\int_\R\e^{\imag xt+\imag y/t}\varphi(t)\,\mathrm dt,
 \qquad u''_{xy}+u=0,
\]
whenever the integral and the indicated derivatives make sense.
For a positive integer $k$, sampling $u$ on one characteristic
axis and $\partial_x^k u$ on the other corresponds, up to a
constant factor and a choice of orientation, to power skewing
with $\beta=-k$. Exponential skewing corresponds instead to
displacing the sampling lattices along the two axes.
Thus the kernel of the HFS representation map gives linear
compatibility relations among prescribed samples, while its
cokernel describes sampling-invisible elements in the full
algebraic spectral dual. In particular, for $\beta=-k$ the
latter space has dimension $\lceil k/2\rceil$.
To realize these elements as regular Klein-Gordon solutions,
or the extended coefficient functionals as smooth cardinal
functions analogous to $A_n,B_n$, requires additional spectral
regularity estimates. The algebraic corollary does not assert
those stronger properties.

\begin{figure}[!htbp]
\centering
\includegraphics[width=0.72\linewidth]{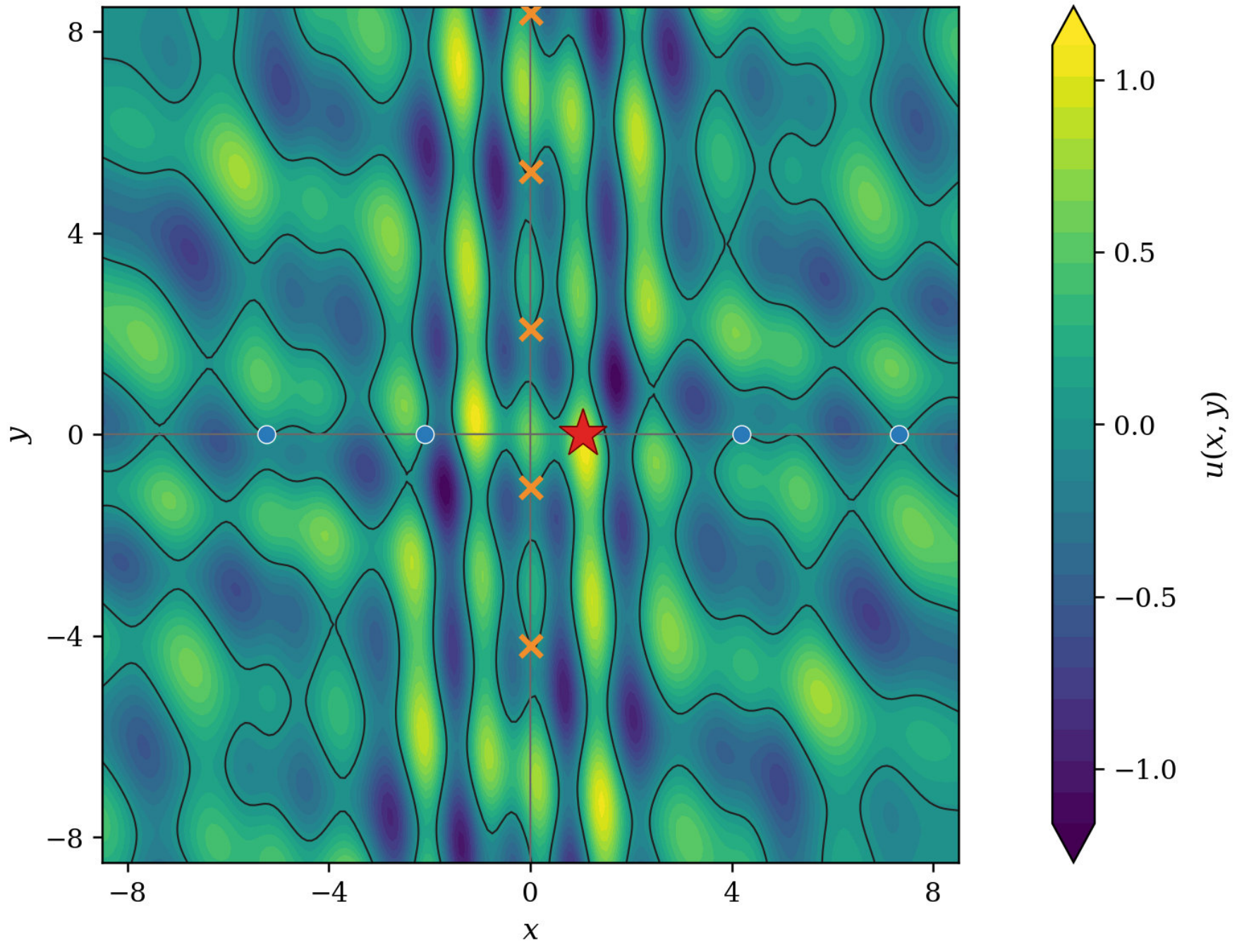}
\caption{Finite-window sampling for $u''_{xy}+u=0$ with
$(\omega_1,\omega_2)=(\frac13,-\frac23)$. Blue disks mark
$(\pi(n+\omega_1),0)$ and orange crosses mark
$(0,-\pi(n+\omega_2))$, for $-2\le n\le2$. The red star
marks the prescribed value $u(\pi/3,0)=1$. At the other nine
nodes, $u=0$. The color scale gives $u(x,y)$, and the dark curves
are the zero level set. The construction satisfies only these
ten finite interpolation conditions.}
\label{fig:exp-kg-finite}
\end{figure}

Figure~\ref{fig:exp-kg-finite} gives a finite-dimensional illustration
of the displaced characteristic lattices. For
$(\omega_1,\omega_2)=(\tfrac13,-\tfrac23)$, prescribe the values of
$u$ at five points on each coordinate axis, using the indices
$n=-2,\ldots,2$. We construct a real solution of $u''_{xy}+u=0$ in
the form
\[
 u(x,y)=2\int_0^{+\infty}\rho(t)\cos(xt+y/t)\,\mathrm{d}t
\]
with a smooth, rapidly decaying spectral density $\rho$. A finite
Gram system determines $\rho$ so that $u(\pi/3,0)=1$ and the
other nine sampled values vanish. The colors display the resulting
solution between the sampling points. Unlike
Figure~\ref{fig:exp-obstruction-numerics}, this experiment concerns
a real Klein-Gordon solution and the two characteristic axes.
Finite interpolation does not establish an infinite-lattice
cardinal interpolation formula.

\FloatBarrier

\appendix
\section{Analytic tools for skewed hyperbolic Fourier series}
\label{app:analytic-tools}
\subsection{Slit geometry and complementary continuation in the lambda
coordinate}
\label{app:slit-gluing}

We record the exact analytic continuation mechanism needed in the
power-skewed construction.  This statement is independent of any
quantitative log-log estimate.

\begin{lem}\label{lem:complementary-slits}
Put
\[
 \Omega=\mathbb C\setminus
       \bigl(({-\infty},0]\cup[1,{+\infty})\bigr).
\]
Suppose $F\in\operatorname{Hol}(\Omega)$ and
$F=F_++F_-$ in $\Omega$, where
\[
 F_+\in\operatorname{Hol}(\mathbb C\setminus[1,{+\infty})),
 \qquad
 F_-\in\operatorname{Hol}(\mathbb C\setminus({-\infty},0]).
\]
At points of either slit where the indicated one-sided limits exist,
\[
 F_-(x+i0)-F_-(x-i0)=F(x+i0)-F(x-i0),\quad x<0,
\]
and
\[
 F_+(x+i0)-F_+(x-i0)=F(x+i0)-F(x-i0),\quad x>1.
\]
Moreover, on the intersection of their domains the identities
$F_+=F-F_-$ and $F_-=F-F_+$ determine the compatible
continuations whenever the right-hand sides extend holomorphically.
\end{lem}
\begin{proof}
For $x<0$, the function $F_+$ is holomorphic in a neighborhood of
$x$, so its two boundary values agree.  Subtract the two boundary
identities $F=F_++F_-$ to obtain the first formula.  At $x>1$,
the function $F_-$ is holomorphic across the line, which gives the
second formula.  The final assertion is the identity theorem on an
overlap.\end{proof}

In the modular coordinate the antiholomorphic circle reflection
$S^*\tau=1/\overline\tau$ corresponds to
\[
 \lambda(S^*\tau)=1-\overline{\lambda(\tau)}.
\]
It interchanges the two half-plane realizations, and exchanges the
negative and positive slit geometries.  The lemma does \emph{not}
assert analytic continuation through a nonzero jump.  It distinguishes
an identified fundamental-domain edge from a genuine obstruction.

We next record a logarithmic majorant that is uniform across scales.

\begin{lem}
\label{lem:loglog-majorant}
Fix $p\geq0$ and $C>0$.  The majorant
\[
 M(s)=C\bigl(1+\log^+(1/s)\bigr)^p,\qquad 0<s<1,
\]
satisfies
\[
 \int_0^1\log^+\log^+\bigl(e^e+M(s)\bigr)\,\mathrm ds<+\infty.
\]
The same integral applies after rescaling a square of side $r$ by
$z=z_0+rw$, provided its preliminary bound takes the form
$C(1+\log^+(r/\delta(z)))^p$, where $\delta$ is the relevant
distance to the boundary.
\end{lem}
\begin{proof}
Near zero the integrand is bounded by a constant plus
$\log(1+\log(1+\log(1/s)))$, which is integrable.  The
substitution $z=z_0+rw$ identifies $\delta(z)/r$ with the
normalized distance, removing the scale $r$ from the majorant.
\end{proof}

\subsubsection{Logarithmic straightening and a separated majorant}
\label{app:logarithmic-strip}

The endpoint estimates are particularly natural in logarithmic
coordinates.  Near $\zeta=0$ and $\zeta=1$, respectively, put
\[
 w=\log\zeta,\qquad w=\log(1-\zeta),
 \qquad |\im w|<\pi.
\]
In either coordinate the corresponding slit banks are the lines
$\im w=\pm\pi$, while the endpoint corresponds to
$\re w\to-\infty$.  In particular, a power of
$\log(1/|\zeta-\zeta_0|)$ becomes a polynomial weight in
$|\re w|$.

The normalization can also be made uniform on translated squares.

\begin{lem}
\label{lem:separated-strip-majorant}
Let $G$ be holomorphic on the strip $|\im w|<\pi$, and suppose
that, for $x\leq-2$,
\[
 \log^+|G(x+iy)|\leq A(x)+B(\pi-|y|),
 \qquad A(x)=a+q\log(2+|x|),
\]
where $a,q\geq0$ and $B:(0,\pi)\to[0,+\infty)$ is
nonincreasing.  Assume
\[
 \int_0^1\log^+\!\bigl(e+B(t)\bigr)\,\mathrm dt<+\infty.
\]
For $R\geq4$, define
\[
 H_R(z)=\frac{G(-R+z)}{(2+R)^q},
 \qquad |\re z|\leq1,\quad |\im z|<\pi.
\]
Then, with a constant $C$ independent of $R$,
\[
 \log^+|H_R(z)|\leq C+B(\pi-|\im z|).
\]
In particular, the right-hand majorant has the same logarithmic
integrability on every translated rectangle.  For example,
$B(t)=p\log(1+\log^+(1/t))$ satisfies the hypothesis for
any $p\geq0$.
\end{lem}
\begin{proof}
For $|\re z|\leq1$ the ratio
$(2+|-R+\re z|)/(2+R)$ is bounded above and below by
absolute constants.  Subtracting $q\log(2+R)$ from the
assumed bound gives the claimed estimate.  The assertion about
integrability follows directly from the hypothesis on $B$.
\end{proof}

The lemma isolates the longitudinally uniform input for a
quantitative log-log theorem.  The corresponding conclusion
requires the additional normalization or boundary control in the
specific version of that theorem being used.  In the present
application these data must be obtained from the Cauchy splitting
and the complementary continuation formulas.  The slit-jump
identities alone do not supply that control.  Once these
hypotheses are verified, the same fixed-scale estimate applies
at every translated position along the strip.

The separated bound has a precise limitation near the slit banks.

\begin{rem}
The separated majorant gives uniform bounds on every fixed closed
substrip $|\im w|\leq\pi-\delta$, after longitudinal normalization.
By itself, it does not give boundedness up to a slit bank.  Indeed,
choose the branch on $|\im w|<\pi$ of
\[
 G(w)=\log\bigl(w+R-\imag\pi\bigr),\qquad R>4,
\]
On each fixed left half-strip $\re w<-2$, this function has at most
logarithmic growth in $|\re w|$. Near the boundary point
$w=-R+\imag\pi$ it diverges, while the bound
$|G(w)|\leq C_R+\log^+(1/|w+R-\imag\pi|)$
has an integrable iterated-logarithm majorant.  Thus the log-log
condition must be accompanied by the additional continuation and
normalization hypotheses in the particular theorem being applied.
The example also shows why a jump identity alone cannot supply an
absolute bound for either component.
\end{rem}

The classical theta transformation provides an independent check
on the odd-cusp exponent used above.

\begin{rem}
Along $\tau=1+\imag y$, $y\downarrow0$, the Jacobi
transformation gives
\[
 \vartheta_{00}(1+\imag y)=\vartheta_{01}(\imag y)
 \sim 2y^{-1/2}\e^{-\pi/(4y)},
 \qquad |\lambda(1+\imag y)|\asymp\e^{\pi/y}.
\]
Consequently,
\[
 |\vartheta_{00}(1+\imag y)|^{-2\beta}
 \asymp |\lambda(1+\imag y)|^{\beta/2}
       (\log|\lambda(1+\imag y)|)^{-\beta}.
\]
This agrees with the power $\beta/2$ appearing in the
lambda-coordinate bound \eqref{eq:power-positive-F}.
The uniform odd-cusp estimate used there is obtained in the
proof of Lemma~\ref{lem:power-positive-first-cell}.
\end{rem}

The two lemmas identify the analytic gluing and verify the log-log
integrability uniformly in the dyadic scale.  A quantitative
log-log conclusion additionally requires control on the remaining
sides of each rescaled square for the \emph{same continued holomorphic
function}.  Such boundary control is not a consequence of the jump
identity alone and must be verified from the precise fly-catcher
continuation formulas before asserting the desired endpoint bound.

\subsection{Cutoff Laurent kernels and growth-controlled splitting}
\label{app:modified-Cauchy}

We summarize the scope of the analytic estimates used in the main text.

\begin{rem}
The principal result concerns growth-controlled harmonic Dirichlet
extensions in a half-plane, constructed by cutoff Laurent kernels and
generalized Poisson/Cauchy integrals. Its pure-power version
distinguishes nonintegral exponents from positive integral exponents,
where a logarithmic factor appears in the stated bound.
The subsequent bounds allow boundary data of size
$(1+|t|)^\alpha\log^\gamma(2+|t|)$ for real $\gamma$ and record
the borderline moment at integral $\alpha$. The estimate needed for
the power-skewed construction concerns the individual analytic
components after theta weighting. That application also requires
control of the slit-bank uniformity and the precise weighted
recurrence.
\end{rem}

We give a direct proof of Theorem~\ref{thm:growthcontrol}. The
cutoff is supported inside $[-1,1]$. This makes the compactly
supported contribution holomorphic on $\C\setminus[-1,1]$, while
the Laurent subtractions are applied only outside a neighborhood
of the origin.

\begin{proof}[Proof of Theorem~\ref{thm:growthcontrol}]
Choose $\chi\in C_c^\infty((-1,1))$ such that
$\chi=1$ on $[-\tfrac12,\tfrac12]$, and put
$m=\lfloor\alpha\rfloor$. For $\im z\ne0$ define
\[
 \begin{split}
C_{\mathrm{loc}}(z)&=\frac1{2\pi i}\int_\R
              \frac{\chi(t)F(t)}{t-z}\,\mathrm{d}t,\\
 C_{\mathrm{ext}}(z)&=\frac1{2\pi i}\int_\R
   (1-\chi(t))F(t)
   \left(\frac1{t-z}-\sum_{j=0}^m\frac{z^j}{t^{j+1}}\right)
   \,\mathrm{d}t,
 \end{split}
\]
with the second integrand interpreted as zero where $1-\chi=0$.
The first transform is holomorphic on $\C\setminus[-1,1]$.
The subtraction terms have no singularities on the support of
$1-\chi$. Moreover, for $|t|>2|z|+2$,
\[
 \frac1{t-z}-\sum_{j=0}^m\frac{z^j}{t^{j+1}}
       =\frac{z^{m+1}}{t^{m+1}(t-z)},
\]
which ensures absolute convergence at infinity since
$m+1>\alpha$.

Put $C=C_{\mathrm{loc}}+C_{\mathrm{ext}}$ and denote its upper
and lower branches by $C^+$ and $C^-$. The regularizing terms are
entire in $z$, so the Sokhotski-Plemelj jump relation reads
\[
 C^+(x)-C^-(x)=F(x),\qquad x\in\R.
\]
Since $F$ is holomorphic on $\calS_\epsilon$, the upper branch
continues to $\im z>-\delta$ by $C^-(z)+F(z)$ immediately below the
axis, and the lower branch continues analogously to $\im z<\delta$.
Contour deformation in the strip proves that these locally defined
continuations agree on overlaps. Set
\[
 F_+(z)=C^+(z),\qquad F_-(z)=-C^-(\bar z),
\]
where the right-hand sides refer to the continued branches. The
second function is conjugate-holomorphic, and the required
boundary splitting follows.

We next prove the growth bound, uniformly for $z=x+iy$ with
$y>0$. Set $R=2+|z|$ and $L(R)=\log(2+R)$. We estimate the combined
kernel
\[
 K_m(z,t)=\frac1{t-z}-(1-\chi(t))
          \sum_{j=0}^m\frac{z^j}{t^{j+1}}.
\]
For $|t|>2R$, the Laurent remainder gives
\[
 \int_{|t|>2R}|F(t)K_m(z,t)|\,\mathrm{d}t
 \le C R^{m+1}\int_{2R}^\infty
       t^{\alpha-m-2}\log^\gamma(2+t)\,\mathrm{d}t
 \le C'R^\alpha L(R)^\gamma.
\]
On $|t|\le2R$ with $|t-x|>1$, the ordinary kernel contributes
at most $CR^\alpha L(R)^{\gamma+1}$, using
$\int_{1<|t-x|<3R}|t-x|^{-1}\,\mathrm{d}t=\Ordo(\log R)$.
The subtraction terms contribute at most
\[
 C\sum_{j=0}^m R^j\int_{1/2}^{2R}
  t^{\alpha-j-1}\log^\gamma(2+t)\,\mathrm{d}t
 \le C'R^\alpha L(R)^{\gamma+1}.
\]
Indeed the exponent $\alpha-j$ is positive unless $j=\alpha$
is an integer, when one extra logarithm suffices.

Finally, for $|t-x|\le1$, write
$F(t)=F(x)+[F(t)-F(x)]$ in the unmodified Cauchy term.
Cauchy's estimate in any fixed smaller strip gives
\[
 |F'(t)|\le C_\delta R^\alpha L(R)^\gamma
\]
for these real $t$. Since $|t-x|/|t-z|\le1$, its difference
quotient has a uniformly bounded integral. The constant term
has a uniformly bounded symmetric principal Cauchy integral:
\[
 \left|\int_{x-1}^{x+1}\frac{\mathrm{d}t}{t-x-iy}\right|
 \le\pi.
\]
Any subtraction term is supported where $|t|\ge1/2$ and is
bounded by $CR^\alpha L(R)^{\gamma+1}$ on this unit interval.
Combining the estimates yields
\[
 |C^+(z)|\le C R^\alpha L(R)^{\gamma+1}.
\]
The identical argument gives the bound for $C^-$ in the lower
half-plane, and hence for $F_-(z)=-C^-(\bar z)$ when $\im z>0$.
This proves the theorem.
\end{proof}

The preceding growth estimate can in principle be sharpened, although
that refinement is not needed here.

\begin{rem}
The logarithm in the estimate above is not claimed to be optimal.
In particular, removing it for noninteger $\alpha$ would require a
further argument, potentially using analytic continuation together
with a log-log theorem and sectorial Phragm\'en-Lindel\"of.
We do not use that unproved refinement in the present proof.
\end{rem}

\subsubsection{Sharp pure-power growth for the harmonic Dirichlet problem}
\label{app:harmonic-pure-power}

The harmonic extension problem needs only a boundary growth assumption. In
particular, no holomorphic continuation of the boundary datum is required.

\begin{thm}\label{thm:harmonic-pure-power}
Let $\alpha>0$, and let $\varphi:\R\to\C$ be continuous with
$|\varphi(t)|\le C(1+|t|)^\alpha$. There is a harmonic function
$u:\Hyp\to\C$, continuous on $\Hyp\cup\R$, with $u(t)=\varphi(t)$
for $t\in\R$, such that, uniformly for $z\in\Hyp$,
\[
 |u(z)|\le C_{\alpha}C
 \begin{cases}
 (1+|z|)^\alpha,&\alpha\notin\Z,\\
 (1+|z|)^\alpha\log(2+|z|),&\alpha\in\Z_{>0}.
 \end{cases}
\]
The constant $C_\alpha$ also depends on a fixed choice of cutoff.
\end{thm}

\begin{proof}
By linearity, consider real-valued $\varphi$. Choose
$\chi\in C_c^\infty((-1,1))$ with $\chi=1$ on a neighborhood of zero,
and split $\varphi=\varphi_0+\psi$, where
$\varphi_0=\chi\varphi$ and $\psi=(1-\chi)\varphi$. The ordinary
Poisson extension $u_0$ of the compactly supported continuous function
$\varphi_0$ is bounded and continuous up to the real line.

Set $m=\lfloor\alpha\rfloor$ and define, for $z\in\Hyp$,
\[
 G(z)=\frac1\pi\int_\R \psi(t)
 \left(\frac1{t-z}-\sum_{j=0}^m\frac{z^j}{t^{j+1}}\right)\,\mathrm{d}t.
\]
Here the integrand is declared zero near $t=0$, where $\psi=0$.
For $|t|>2|z|$ the parenthesis equals
$z^{m+1}/[t^{m+1}(t-z)]$, so the integral converges absolutely,
since $\alpha<m+1$. It defines a holomorphic function.
The Laurent subtraction is real when $z$ is real. Thus
$u_1=\im G$ is harmonic with boundary values $\psi$, by the local
Poisson-kernel approximation. The convergence to $\psi$ is locally
uniform along the boundary because the subtraction integrals
converge locally uniformly and their imaginary parts tend to zero.
It remains to estimate $u_1$.

Let $R=\max\{2,|z|\}$ and write $z=x+iy$. Divide the integral into
$|t|\le 2R$ and $|t|>2R$. On the first part, the imaginary part of
the unsubtracted Cauchy kernel is the Poisson kernel, so positivity
and its total mass give
\[
 \left|\frac1\pi\int_{|t|\le2R}
 \psi(t)\im\frac1{t-z}\,\mathrm{d}t\right|
 \le \sup_{|t|\le2R}|\psi(t)|\le C_1 C R^\alpha.
\]
For the subtraction terms, the $j=0$ term is real, and for
$1\le j\le m$, the cutoff ensures that, for some fixed $\delta>0$,
\[
 \left|\im z^j\int_{|t|\le2R}\frac{\psi(t)}{t^{j+1}}\,\mathrm{d}t\right|
 \le C_2 C R^j\int_\delta^{2R}t^{\alpha-j-1}\,\mathrm{d}t.
\]
If $j<\alpha$, this is $\Ordo(CR^\alpha)$. The only other
possibility is $j=\alpha=m\in\Z_{>0}$, when it is
$\Ordo(CR^\alpha\log(2+R))$. On $|t|>2R$, the exact remainder
identity and $|t-z|\ge|t|/2$ yield
\[
 \left|\int_{|t|>2R}\psi(t)
 \frac{z^{m+1}}{t^{m+1}(t-z)}\,\mathrm{d}t\right|
 \le C_3 C R^{m+1}\int_{2R}^\infty t^{\alpha-m-2}\,\mathrm{d}t
 \le C_4 C R^\alpha.
\]
The three bounds give the asserted estimate for $u_1=\im G$.
Adding $u_0$ completes the proof.
\end{proof}

\begin{rem}
When $\alpha=0$, the ordinary Poisson extension is bounded, so there
is no logarithmic loss. The example in the following subsection
illustrates the resonance for positive integer powers, but does not,
by itself, establish optimality among all possible extensions.
\end{rem}

\subsubsection{Polynomial-logarithmic boundary majorants}
\label{app:harmonic-polylog}

The same construction also handles logarithmic factors, including negative
powers of the logarithm. We use $L(r):=\log(e+r)$ for $r\geq0$.

\begin{thm}\label{thm:harmonic-polylog}
Let $\alpha>0$ and $\gamma\in\R$. Suppose that
$\varphi:\R\to\C$ is continuous and
\[
 |\varphi(t)|\leq C(1+|t|)^\alpha L(|t|)^\gamma,
 \qquad t\in\R.
\]
Then there exists a harmonic function $u$ on $\Hyp$, continuous on
$\Hyp\cup\R$ with boundary values $u(t)=\varphi(t)$, such that,
uniformly for $z\in\Hyp$, with $R=2+|z|$,
\[
 |u(z)|\leq C_{\alpha,\gamma}C R^\alpha
 \begin{cases}
  L(R)^\gamma,&\alpha\notin\Z,\\
  L(R)^{\gamma+1},&\alpha\in\Z_{>0},\ \gamma>-1,\\
  \log(e+L(R)),&\alpha\in\Z_{>0},\ \gamma=-1,\\
  1,&\alpha\in\Z_{>0},\ \gamma<-1.
 \end{cases}
\]
The constant also depends on a fixed smooth cutoff. In particular, the
power exponent $\alpha$ is preserved for all real $\gamma$.
\end{thm}

\begin{proof}
It suffices to consider real-valued $\varphi$ and then apply the
construction to its real and imaginary parts. Fix a real smooth cutoff
$\chi\in C_c^\infty((-1,1))$ that equals $1$ near the origin. Put
$\varphi_0=\chi\varphi$ and $\psi=(1-\chi)\varphi$. The Poisson
extension of $\varphi_0$ is bounded and has the required boundary
values. As $\alpha>0$, each of the stated majorants is bounded below
by a positive constant for $R\geq2$, so this contribution is harmless.

Put $m=\lfloor\alpha\rfloor$ and define
\[
G(z)=\frac1\pi\int_\R\psi(t)
 \left(\frac1{t-z}-\sum_{j=0}^{m}\frac{z^j}{t^{j+1}}\right)
 \,\mathrm{d}t,\qquad z\in\Hyp.
\]
The integrand vanishes near $t=0$. For $|t|>2|z|$ the kernel is
$z^{m+1}/[t^{m+1}(t-z)]$. Since $m+1>\alpha$, the integral
converges absolutely and locally uniformly in $z$, and therefore
$G$ is holomorphic. All subtraction terms are real at real $z$.
The ordinary Poisson-kernel boundary limit, together with local
uniform convergence of the subtracted terms, shows that
$u_1=\im G$ extends continuously to $\R$ with boundary value $\psi$.

Let $R=2+|z|$ and $z=x+iy$. On $|t|\leq2R$, the imaginary part
of the unsubtracted Cauchy kernel is the positive Poisson kernel.
For $\alpha>0$ and any real $\gamma$, the function
$(1+s)^\alpha L(s)^\gamma$ is eventually increasing and is bounded
by a constant times $R^\alpha L(R)^\gamma$ for $0\leq s\leq2R$.
Consequently, the near-region Poisson contribution is
\[
 \Ordo\bigl(CR^\alpha L(R)^\gamma\bigr).
\]
The subtraction with $j=0$ is real. For $1\leq j\leq m$, using
$\psi=0$ on $(-\delta,\delta)$ for some $\delta>0$, the contribution
is bounded by a constant times
\[
 C R^j\int_\delta^{2R}
 t^{\alpha-j-1}L(t)^\gamma\,\mathrm{d}t.
\]
If $j<\alpha$, comparison on dyadic intervals, or an elementary
integration estimate, gives
\[
 \int_\delta^{2R}t^{\alpha-j-1}L(t)^\gamma\,\mathrm{d}t
 =\Ordo\bigl(R^{\alpha-j}L(R)^\gamma\bigr).
\]
The only remaining index is $j=m=\alpha$ when $\alpha$ is a positive
integer. Its integral equals, up to bounded terms,
\[
 \int_1^{2R}\frac{L(t)^\gamma}{t}\,\mathrm{d}t
 =\begin{cases}
  \Ordo(L(R)^{\gamma+1}),&\gamma>-1,\\
  \Ordo(\log(e+L(R))),&\gamma=-1,\\
  \Ordo(1),&\gamma<-1.
 \end{cases}
\]

Finally, on $|t|>2R$ the exact Laurent remainder and
$|t-z|\geq|t|/2$ yield
\[
 \begin{aligned}
 &\left|\int_{|t|>2R}\psi(t)
       \frac{z^{m+1}}{t^{m+1}(t-z)}\,\mathrm{d}t\right|\\
 &\qquad\leq C' C R^{m+1}
      \int_{2R}^\infty t^{\alpha-m-2}L(t)^\gamma\,\mathrm{d}t
   =\Ordo\bigl(CR^\alpha L(R)^\gamma\bigr).
 \end{aligned}
\]
Here $\alpha-m-2<-1$, so the final estimate holds for every
real $\gamma$. Combining the near, subtraction, and tail
contributions proves the stated bound for $u_1$. Adding the
bounded Poisson extension of $\varphi_0$ completes the proof.
\end{proof}

\begin{rem}
For the power-skewed application discussed in the text, the boundary
majorant in the modular lambda coordinate suggests the parameters
$\alpha=\beta/2$ and $\gamma=N-\beta$ when $\beta>0$.
The theorem controls the harmonic extension itself. Estimating its
individual holomorphic and conjugate-holomorphic components after
theta multiplication is a separate step.
\end{rem}

\subsubsection{A model logarithmic resonance at integer growth}
\label{app:integer-log-example}

The logarithmic loss at integer powers already appears in an
explicit harmonic example. For an integer $N\ge1$, let
$G_N(z)=z^N\log(z/\imag)$ in $\Hyp$, with the logarithm real
on the positive imaginary axis, and put $u_N=\im G_N$.
For real $x\ne0$ its boundary values are
\[
 u_N(x)=-\tfrac12\pi x^N\operatorname{sgn}(x),
\]
whereas on any ray $z=r\e^{\imag\theta}$ with
$\sin(N\theta)\ne0$ we have
\[
 u_N(r\e^{\imag\theta})=
 r^N\sin(N\theta)\log r+\Ordo(r^N).
\]
Thus this particular harmonic extension exhibits an extra
logarithm despite boundary data of order $|x|^N$. This does
not assert that every extension must have that loss. When $N$
is replaced by a noninteger $\alpha$, the same construction
already has logarithmic growth in its boundary data on the
negative half-axis.

\section*{Acknowledgements}
This work is supported by Vetenskapsr\aa{}det grant 2020-03733 (Sections 1-3)
and by grant 075-15-2025-013 of the Government of the Russian Federation for
the state support of scientific research, carried out under the supervision of
leading scientists (Sections 4-5). We also thank Aron Wennman for sharing
generously his ideas on the growth controlled splitting tools used in the
appendix. We acknowledge the assistance of OpenAI's ChatGPT in expository
preparation and preliminary checks. The author takes full responsibility for
the mathematical statements and their verification.

\end{document}